\documentclass[a4paper,11pt]{ltdartcl}
\makeatletter
\def\rodrigo{\textcolor{black}}
\def\michael{\textcolor{black}}
\def\michaelz{\textcolor{black}}
\def\sigch{\textcolor{black}}
\newcommand{\newL}{\tilde{\mathcal{L}}}

\usepackage{wrapfig}

\usepackage{amsmath}
\usepackage{mathtools}
\usepackage{amsthm}
\usepackage{amsfonts}  
\usepackage{amssymb}
\usepackage{mathrsfs}
\usepackage{upgreek}
\makeatother
\usepackage{leftidx}
\usepackage[utf8]{inputenc}
\DeclareMathOperator*\ext{ext}
\usepackage{graphicx}

\usepackage{hyperref}
\usepackage[backend=biber,
			style=numeric,
                sorting=nyt,
                sortcites=true,
			isbn=false,
			url=false,
			eprint=false,
                maxbibnames=5,
                giveninits=true,
                autopunct=true,
                autolang=hyphen,
                hyperref=true,
                abbreviate=true,
                backref=true,
                citestyle=ieee,backref=false]{biblatex}
\usepackage{circuitikz}
\AtBeginBibliography{\footnotesize}
\DeclareNameAlias{default}{family-given}

\allowdisplaybreaks

\let\textquotedbl="
\usepackage{tikz-cd}
\usepackage{tikz} 
\tikzstyle{every pin}=[
					   pin edge = black,					   
					   font=\footnotesize]
\tikzstyle{block} = [draw, fill=blue!20, rectangle, minimum height=3em, minimum width=6em]
\tikzstyle{sum} = [draw, fill=blue!20, circle, node distance=1cm]
\tikzstyle{input} = [coordinate]
\tikzstyle{output} = [coordinate]
\tikzstyle{pinstyle} = [pin edge={to-,thin,black}]

\usepackage{caption} 
\usepackage{subcaption} 
\usepackage{tabularx} 
\usepackage[font=small]{caption}
\usepackage[utf8]{inputenc}
\usepackage[shortlabels]{enumitem}
\setlist[enumerate,1]{label={\roman*)}}

\newtheorem{theorem}{Theorem}[section]
\newtheorem{definition}[theorem]{Definition}
\newtheorem{lemma}[theorem]{Lemma}
\newtheorem{proposition}[theorem]{Proposition}

\newtheorem{remark}[theorem]{Remark}
\newtheorem{corollary}[theorem]{Corollary}

\newtheorem{assumption}[theorem]{Assumption}

\title{
On the equivalence between direct and indirect approaches for unconstrained optimal control problems of second order systems
}
\date{\today}

\author
{Michael Konopik\footnote{\textit{First author}, \textit{corresponding author}, Friedrich-Alexander-Universität Erlangen-Nürnberg (FAU), Institute of Applied Dynamics (LTD), Immerwahrstrasse 1, 91058 Erlangen, Germany. Email: \href{mailto:michael.konopik@fau.de}{michael.konopik@fau.de}}\ \thanks{The work of this author has been supported by Deutsche Forschungsgemeinschaft (DFG), Grant No. LE 1841/12-1, AOBJ: 692092.}
\qquad
Sigrid Leyendecker\footnote{Friedrich-Alexander-Universität Erlangen-Nürnberg (FAU), Institute of Applied Dynamics (LTD), Immerwahrstrasse 1, 91058 Erlangen, Germany. Email: \href{mailto:sigrid.leyendecker@fau.de}{sigrid.leyendecker@fau.de}}\ 
\qquad 
 Sofya Maslovskaya\footnote{ Universität Paderborn (UPB), Numerical Mathematics and Control (NMC), Warburger Straße 100, 33098 Paderborn, Germany. Email: \href{mailto:sofya.maslovskaya@upb.de}{sofya.maslovskaya@upb.de}}\ \thanks{The work of this author has been supported by Deutsche Forschungsgemeinschaft (DFG), Grant No. OB 368/5-1, AOBJ: 692093}
\\
Sina Ober-Bl\"obaum\footnote{  Universität Paderborn (UPB), Numerical Mathematics and Control (NMC), Warburger Straße 100, 33098 Paderborn, Germany. Email: \href{mailto:sinaober@math.uni-paderborn.de}{sinaober@math.uni-paderborn.de}}\
\qquad
Rodrigo T.~Sato Mart{\'\i}n de Almagro\footnote{\textit{First author}, Friedrich-Alexander-Universität Erlangen-Nürnberg (FAU), Institute of Applied Dynamics (LTD), Immerwahrstrasse 1, 91058 Erlangen, Germany. Email: \href{mailto:rodrigo.t.sato@fau.de}{rodrigo.t.sato@fau.de}}\
}

\def\sofya{\textcolor{black}}

\begin{document}
\maketitle


\vspace{-1cm}
\section*{Abstract}
\michaelz{This work proves the equivalence 
between direct and indirect approaches, by utilising the geometric structure underlying optimal control problems (OCP)s. More precisely,} 
the class\sigch{es} of \michael{all pairs of} equivalent direct \michael{and} indirect approaches \michael{are derived,} for unconstrained OCPs with dynamics described by either general second order ordinary differential equations \michael{(SODE)} or \michael{more specifically} force-controlled Euler-Lagrange equations \michael{(FCEL)}. The \sigch{derivation} is performed \michael{by reformulating the OCPs} into a control Lagrangian framework for optimal control problems\sigch{, enabling} the use of the theory of discrete mechanics in the OCP context. This allows to \michael{straightforwardly} construct the class of \michael{symplectic indirect approaches and further the class of} direct approaches \michael{via the introduction of a so-called 'costate linearisation' of discrete control Lagrangians}
facilitating the definition  of them being 
'reconstructible'. 
Further, for the class of direct approaches, a general covector mapping principle (CMP) is defined. 
It is proven that the class of direct approaches is \sigch{a proper subset of the}
class of symplectic indirect approaches \sigch{which preserve} the symplectic form of the state-adjoint flow. \michaelz{
This analysis is based on a presentation of the geometrical framework \sigch{of OCPs} and the corresponding numerical approaches.
Further,} example constructions 
of 
equivalent direct/indirect approaches are performed \michael{that explicitly compute the introduced concepts, which in particular consist} of a general family of $s$-stage Runge-Kutta (RK) approximations\sigch{.} 

    \vspace{2mm}

    \textbf{\bfseries \sffamily Keywords: \sigch{Optimal control, geometric formulation, numerical approaches, direct approach, indirect approach, }} 

    \vspace{2mm}
    


\textbf{\bfseries \sffamily Mathematics Subject Classification:} 49M05, 49M25, 49K15

\section{Introduction}
Optimal control problems (OCPs) are mathematical programs involving controlled dynamical systems whose state needs to be guided optimally according to some optimality criterion provided by 
a cost function.
The necessary conditions for optimality that the system's state and controls need to obey are given by Pontryagin's maximum 
principle (PMP) (\cite{pontryagin1964}). These necessary \sigch{optimality} conditions require the introduction of {so-called} costates or adjoint variables, effectively enlarging the phase space of the problem to the cotangent bundle of the state space. 
In this larger state-adjoint space in conjunction with the control space, PMP then provides 
necessary \sigch{optimality} conditions in the form of a set of differential-algebraic equations (DAEs). 

Owing to their 
complexity, \rodrigo{generally} 
these necessary optimality conditions cannot be solved analytically. \rodrigo{Therefore, numerical methods are frequently needed in order to} 
find approximate solutions \rodrigo{to} 
OCPs. 
Two paradigms are generally followed when pursuing the derivation of such numerical approaches (\cite{formalskii10,betts2010}): 
\emph{indirect (transcription) methods}, a.k.a.~`\emph{optimise-then-discretise}', and \emph{direct (transcription) methods}, a.k.a.~`\emph{discretise-then-optimise}'.
In indirect methods (\cite{gerdts2023optimal,pontryagin1964,BrysonHo75}), one first applies PMP to derive the necessary optimality conditions of the OCP at hand (optimise) and then solves them using numerical techniques (discretise). Direct approaches (\cite{betts2010,campos15,betsch2017conservation,bottasso2004optimal,ober2011discrete}) reformulate the OCP into a finite-dimensional mathematical program, i.e.~a constrained optimisation problem, 
by discretising the state equations and cost function (discretise), then derive their corresponding necessary optimality conditions (optimise), taking the form of Karush-Kuhn-Tucker (KKT) conditions, which are finally solved to find the approximate solution.

How these two paradigms relate to one another 
has been a much debated topic in 
the field of optimal control (see e.g.~\cite{ross2005historical} and references therein for a historical review), \michael{which culminated in the \michael{so-called} covector mapping principle (CMP) (\cite{MICHAELROSS2008}), \michaelz{e.g.~explicitly proven in \cite{hager00} for symplectic RK schemes.}}
\sigch{The} CMP defines 
an explicit relation between the solutions obtained from KKT and those from 
the PMP equations 
\michaelz{by giving a proper interpretation for the discrete Lagrange multipliers of the direct approach.} 

Other works also focus on unification of these paradigms by e.g.~explicitly deriving equivalent schemes for certain algorithms (\cite{cloutier1992unification}) or, in particular, extending the CMP to further numerical schemes, e.g.~pseudospectral methods, see \cite{fahroo2008advances,gong2008connections} and citations therein. Whether a given family of approaches possesses a CMP is also \sigch{phrased} as the methods being `complete' or not, following notation in \cite{ross2002perspective,busi2024analysis}.
\sigch{Besides the study of theoretical differences of direct and indirect approaches, there also has been done much work on investigating advantages and disadvantages in their practical implementation (see e.g.~\cite{rao2009survey,betts2002direct,biral2016notes,miranda2014systems} and citations therein).}
\sofya{These approaches have also been investigated in the context of machine learning, where both can be applied within the framework of neural ordinary differential equations (neural ODEs) \cite{NEURIPS2018,Benning2021}.}

In this work, we focus on specific classes of OCPs whose state equations, with an initial state constraint, 
can be 
described \sigch{by} second-order differential equations (SODE) or force-controlled Euler-Lagrange equations (FCEL), \sigch{where the state variables take the form of position and velocity $(q,v)$} and which are not subject to \sigch{further} state or control constraints. For these types of OCPs, we focus on the theoretical side of the direct and indirect relation and construct \michael{the} class\sigch{es} of \michael{all pairs of} equivalent  direct/indirect approaches.
The equivalence relation in this case is defined via a covector mapping that we explicitly identify.

 In particular, \michael{these} class\sigch{es} of \michael{pairs of} 
 equivalent direct/indirect approaches are constituted by a subset of the class of symplectic integrators for the state-adjoint flow, preserving the symplectic form of the cotangent bundle\sigch{, being the state-adjoint space,} by virtue of generating functions \sigch{yielding} symplectic flows (see Poincare's lemma in e.g.~\cite{marsden2001discrete,leok2011variational}).
We construct \michael{these class\sigch{es} of}
\michael{pairs of} equivalent direct and indirect approaches utilising a recently developed control Lagrangian framework (\cite{leyendecker2024new,sato2025}) for such OCPs.
\begin{figure}
\centering
    \includegraphics[width=0.99\textwidth]{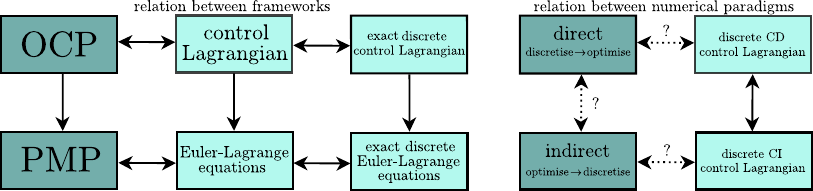}
    \caption{Left: Equivalence diagram between the different OCP formulations (top) and their necessary optimality conditions (bottom). Right: numerical relations between the standard approaches and control Lagrangians we investigate and answer in this work.}
\label{fig:fig0}
\end{figure}
This control Lagrangian framework rephrases the OCP into another, isomorphic state-adjoint space where the state space consists of the configuration variable $q$ and a costate $\kappa$ instead of position and velocity for standard PMP.         
This framework allows for the straightforward application of discrete Lagrangian theory \cite{marsden2001discrete} in the OCP context, including variational error analysis and (discrete) Noether's theorem (\cite{kono2025,konopik2026variational}). \sigch{The relations between the different formulations are highlighted in Fig.\ \ref{fig:fig0}.}
Further, the \sigch{(exact)} discrete Hamiltonian flow induced by the corresponding \sigch{(exact)} discrete control Lagrangian 
is symplectic by construction and thus allows for the construction of \michael{this class of equivalent pairs of} direct and indirect schemes by virtue of the equivalence of the class of variational integrators and symplectic schemes  (\cite{kono2025,konopik2026variational,marsden2001discrete,leok2011variational}). In addition, this framework naturally allows us to identify the relation between the new approaches based on the control Lagrangians and the classical direct/indirect approaches. 
\sigch{By construction, the class of standard direct approaches obtained from the discrete control Lagrangians and the CMP  defines complete methods. } 


    The structure of the paper is the following: In Section \ref{sec:OCP_properties}, we reiterate main \michael{geometric} properties of the OCPs considered and their solutions essential for the following proofs. 
    \rodrigo{In Section \ref{sec:num_paradigms} we define what we call \emph{standard} direct and indirect approaches. These approaches and their relations will be considered throughout the rest of the work.}
    \michael{The concepts \michael{introduced} are then explicitly \sigch{illustrated by} a family of RK schemes derived in \cite{hager00}.}
    \rodrigo{In} Section \michael{\ref{sec:main_section},} 
    we define \michael{ what \rodrigo{is meant by} equivalence between two numerical approaches.}
    Section \ref{sec:construction_topic_SODE} first summarises the control Lagrangian theory (\cite{leyendecker2024new,sato2025}) and its relation to the standard PMP formulation of these OCPs. For this theory, the exact discrete formulation is given, including the definition of so-called  `control-dependent' (CD) or `control-independent' (CI) exact discrete control Lagrangians and their corresponding augmented objectives. For these objects and their consistent approximations\sigch{,} a number of geometric properties are investigated.
      \michael{Sections \ref{sec:indirect_SODE}-\ref{sec:dir_indir_SODE_relation} use} the control Lagrangian formulation to construct \michael{corresponding} equivalent standard direct and indirect approaches. The discussion culminates in the proof of the full class of equivalent standard direct/indirect pairs \michaelz{in Theorem \ref{equivalence_direct_indirect_theorem}}, where it is proven that their equivalent schemes are given by \sigch{a} subset of the class of symplectic schemes.
      Section \ref{sec:construction_topic_FCEL} then shifts the focus to the FCEL treatment of the OCP. There it is noted that the OCP possesses two symplectic forms, on the OCP level and for the state dynamics, resulting in the possibility of 'doubly symplectic' numerical schemes. Both SODE and FCEL formulations are capable of creating such schemes. However, we note that it is more natural to obtain them from the FCEL formulation. For this formulation,  results for the equivalences between the standard approaches  \sigch{again are} stated.
    \michael{In Section \ref{sec:example}, 
    examples of the SODE discrete control Lagrangians are given that elucidate the concepts introduced and derive the equivalent standard approaches using a family of $s$-stage RK schemes and the midpoint rule.  
    For the FCEL case the same schemes are employed and compared with the SODE version to show that the FCEL version does produce doubly symplectic schemes more easily.
    }



\subsection*{List of used abbreviations}
\begin{tabular}{@{}p{.55\linewidth}@{}p{.45\linewidth}}
\begin{tabular}{rl}
    CD: &Control-dependent\\
    CI: &Control-independent\\
    CMP: &Covector mapping principle\\
    FCEL: &Force-controlled Euler-Lagrange equation\\
    FCHE: & Force-controlled Hamilton's equations\\
\end{tabular}
&
\begin{tabular}{rl}
    KKT: &Karush-Kuhn-Tucker \\
    OCP:& Optimal control problem\\
    PMP: &Pontryagin's maximum
    principle\\
    \rodrigo{RK:} &\rodrigo{Runge-Kutta}\\
    SODE:& Second-order differential equation
\end{tabular}
\end{tabular}
\section{Optimal control problems and their analytical properties}
\label{sec:OCP_properties}
We consider a controlled dynamical system on the state space $\mathcal{M}$, whose evolution is codified by an ordinary differential equation (ODE) of the form $\dot{x}(t) = f(x(t),u(t))$. Here the map $f: \mathcal{E} \to T \mathcal{M}$ along $\mathcal{M}$ plays the role of a controlled vector field where the fibre bundle $(\mathcal{E},\pi^{\mathcal{E}},\mathcal{M})$ is our control bundle. We assume $\mathcal{E}$ is a vector bundle for simplicity, but more exotic cases can be considered. Its typical fibre will be a vector space $\mathcal{N}$, \sigch{with} $n = \dim \mathcal{N} \leq \dim \mathcal{M}$. \rodrigo{Thus, a point in $\mathcal{E}$ admits a local decomposition $(x,u)$ with $x \in \mathcal{M}$ and $u \in (\pi^{\mathcal{E}})^{-1}(x) \cong \mathcal{N}$, so that $\pi^{\mathcal{E}}(x,u) = x$.} \sigch{For such a system,} an optimal control problem with fixed terminal times takes the form:
\begin{subequations}
    \label{eq:OCP_ODE}
	\begin{alignat}{2}
		     \min_{(x,u)} \quad &&      {J}[x,u] &= K(x(T)) + \int_0^{T} \,C(x(t),u(t))~dt \label{eq:OCP_ODE_cost}\\
		\text{subject to} \quad &&       \phi(x(0)) &=0,\label{eq:OCP_ODE_initial_cond}\\
                                && \dot{x}(t) &= f(x(t),u(t)).\label{eq:OCP_ODE_dynamics}
	\end{alignat}
\end{subequations}

The functions $K: \mathcal{M} \to \mathbb{R}$ and $C: \mathcal{E} \to \mathbb{R}$ receive the names of terminal and running costs, respectively, and \sigch{$J$} is called the cost function, while $\phi:\mathcal{M}\rightarrow \mathbb{R}^{\dim \mathcal{M}}$ is the initial state constraint, assumed to be a local diffeomorphism.\\

For such an OCP, PMP defines Pontryagin's Hamiltonian $\mathcal{H}_{\lambda_0}: T^*\mathcal{M} \oplus_{\mathcal{M}} \mathcal{E} \to \mathbb{R}$ as
\begin{equation*}
    \mathcal{H}_{\lambda_0}(x,\lambda,u) = \left\langle \lambda, f(x,u)\right\rangle_{\mathcal{M}} + \lambda_0\, C(x,u).
\end{equation*}
Here, $(T^*\mathcal{M},\pi_{\mathcal{M}},\mathcal{M})$ is the cotangent bundle of $\mathcal{M}$, and $(x,\lambda) \in T^*\mathcal{M}$.\\

For simplicity, we \sigch{use the following}
\sigch{\begin{assumption}
The considered continuous OCPs possess solely normal solutions, i.e.\ $\lambda_0=-1$ and these OCPs are algebraically regular (\cite{sato2025}).
    \label{as:normality}
\end{assumption}}
\sigch{Algebraic regularity means that} the matrix \rodrigo{function} defined by the coefficients
\begin{equation*}
    \frac{\partial^2 \mathcal{H}_{\sigch{-1}}}{\partial u^i \partial u^j}, \qquad i,j = 1,\dots,n
\end{equation*}
is non-singular \rodrigo{for all $(x,\lambda,u) \in T^*\mathcal{M}\oplus_{\mathcal{M}}\mathcal{E}$}, which excludes the case of singular arcs. Assuming $\mathcal{H}_{\sigch{-1}}$ is $C^1$, PMP states that the necessary conditions for optimality of a curve $(x(t),u(t)) \in \mathcal{E}$ for $t \in [0,T]$, are the existence of a curve $\lambda(t) \in T^*_{x(t)} \mathcal{M}$ for all $t \in [0,T]$, such that
  \begin{subequations}
  \label{eq:PMP_ODE}
  \begin{alignat}{2}
        \text{state dynamics}\quad && \dot{x}(t) &= \hphantom{-}\frac{\partial \mathcal{H}_{-1}}{\partial \lambda} = f(x(t),u(t))\label{eq:PMP_state_dyn_ODE}\\
        \text{adjoint dynamics} \quad&& \michael{\dot{\lambda}(t)^{\top}} &= -\frac{\partial \mathcal{H}_{-1}}{\partial x} = D_1 C(x(t),u(t)) - \rodrigo{\lambda(t)^{\top}} D_1 f(x(t),u(t)),\label{eq:PMP_adjoint_dyn_ODE}\\
        \text{stationarity}\quad && 0 &= -\frac{\partial \mathcal{H}_{-1}}{\partial u} = D_2 C(x(t),u(t)) - \rodrigo{\lambda(t)^{\top}} D_2 f(x(t),u(t)) ,\label{eq:PMP_stationarity_ODE}\\
         \text{transversality}\quad && \michael{\lambda(T)^{\top}} &= -D K(x(T)),\label{eq:PMP_transversality_ODE_T}\\
         && \michael{\lambda(0)^{\top}} &= \nu^{\top} D \phi(x(0)),\label{eq:PMP_transversality_ODE_0}\\
         \text{initial state}\quad &&0 &=  \phi(x(0)),\label{eq:PMP_initial_constraint_ODE}
    \end{alignat}
    \end{subequations}
where $D_j$ denotes the derivative with respect to the $j$-th argument.
\rodrigo{Note that throughout the paper we mostly employ matrix notation, wherein any non-scalar variable (e.g.~$x$ or $\lambda$) is assumed to be represented by a column array, while derivatives with respect to such variables appear as row arrays.}
\rodrigo{Algebraic regularity implies that there exists a function $\hat{u}(x(t),\lambda(t))$ which we can substitute in place of $u(t)$ satisfying the stationarity condition \eqref{eq:PMP_stationarity_ODE}.} Under the assumption of sufficient smoothness, these necessary conditions can be obtained variationally, by augmenting \eqref{eq:OCP_ODE_cost} with the constraints \eqref{eq:OCP_ODE_initial_cond} and \eqref{eq:OCP_ODE_dynamics} multiplied by Lagrange multipliers,
\begin{equation}
    \tilde{J}[x,\lambda,u,\nu] = K(x(T)) + \nu^{\top} \phi(x(0))  + \int_0^{T} \,\left[ C(x(t),u(t)) + \left\langle \lambda(t), \dot{x}(t) - f(x(t),u(t))\right\rangle_{\mathcal{M}} \right]~dt. \label{eq:OCP_ODE_augmented_cost}
\end{equation}
\sigch{Thus,} if the curves $(\bar{x},\bar{\lambda},\bar{u})$ \rodrigo{together with the Lagrange multiplier $\bar{\nu}$} satisfy \eqref{eq:PMP_ODE}, 
then they are an extremal of \eqref{eq:OCP_ODE_augmented_cost}
\begin{equation}
    d\tilde{J}_{[\bar{x},\bar{\lambda},\bar{u},\bar{\nu}]}[\delta x,\delta \lambda,\delta u,\delta \nu] = 0, \quad \forall \delta x,\delta \lambda,\delta u,\delta \nu.\label{eq:PMP_ODE_augmented_ext}
\end{equation}

\subsection{Generating functions in the context of OCPs}
\label{sec:generating_funcs}

As made evident from the introduction of Pontryagin's Hamiltonian, OCP problems in general, and PMP in particular, require the introduction of costates or adjoint variables to the states of the dynamical system under consideration. 
Thus, disregarding the controls, the natural setting of OCPs is the cotangent bundle $T^*\mathcal{M}$ of the state space $\mathcal{M}$.
Every cotangent bundle is a symplectic manifold, since they are naturally equipped with a canonical 1-form $\theta$, locally $\theta = - \lambda_i \,dx^i$ using Einstein's summation convention of repeated indices \cite{AbrahamMarsden,deLeRoMethods}. The 2-form $\omega = - d\theta = dx^i \wedge d\lambda_i$ provides the symplectic structure of the cotangent bundle.

Since at \rodrigo{local} optima the OCP system reduces to a Hamiltonian system, the flow $F: T^*\mathcal{M} \to T^*\mathcal{M}$ defined by \rodrigo{said optima} 
is a symplectomorphism, meaning it preserves the symplectic form $F^*\omega = \omega$ \cite{AbrahamMarsden}. 
A crucial result in this context is the fact that any symplectomorphism can be locally generated by a \emph{generating function} \cite{AbrahamMarsden,ArnoldMethods,goldstein02}. These generating functions form the foundations of the main results in this work. Thus, we recall some basic results and definitions.

\begin{theorem}
\label{thm:generating_function_theorem} \cite[Section VI.5.1]{hairergeometric}
A mapping $F: (x,\lambda) \mapsto (X,\Lambda)$ is a symplectomorphism if and only if there exists a local function $S: \Gamma_F \to \mathbb{R}$, where $\Gamma_F$ is the graph of $F$, such that
\begin{equation}
    \Lambda_i d X^i - \lambda_i d x^i = dS. \label{eq:generating_function}
\end{equation}
\end{theorem}
A more geometric version of this can be found in \cite[Section 5.2]{AbrahamMarsden}. In both cases, the result follows from the application of Poincare's lemma.
%

These local functions are called generating functions. They are usually classified according to their dependence on the different variables involved. \michael{The relevant definitions for this work are}

\begin{definition}
    A generating function $S$ is called of
    \begin{itemize}
        \item first kind, if $S = S^1(x,X)$, thus,
        \begin{equation}
            dS^1(x,X) = \frac{\partial S^1}{\partial x^i} dx^i + \frac{\partial S^1}{\partial X^i} dX^i = - \lambda_i dx^i + \Lambda_i dX^i\,;
            \label{eq:generating_first_kind}
        \end{equation}
        \item fourth kind, if $S = \Lambda_i X^i - \lambda_i x^i - \rodrigo{S^4(\lambda,\Lambda)}$, thus,
        \begin{equation}
            dS^4(\lambda,\Lambda) = \frac{\partial S^4}{\partial \lambda_i} d\lambda_i + \frac{\partial S^4}{\partial \Lambda_i} d\Lambda_i = - x^i d\lambda_i + X^i d\Lambda_i\,.
            \label{eq:generating_fourth_kind}
        \end{equation}
    \end{itemize}
\end{definition}

Generating functions of first kind are a key component of discrete Lagrangian mechanics \cite{marsden2001discrete}, while in the discretisation of the control Lagrangian formalism of \cite{sato2025,leyendecker2024new}, one obtains generating functions of mixed first and fourth kind, as will be made clear in the sequel. 
\michael{In particular, these functions} 
will provide us with the correct CMP 
for the SODE and FCEL direct approaches constructed from the control Lagrangian framework.

It is important to note that 
generating functions and their associated symplectic flows 
are quite general objects and are not necessarily related to the solution of an OCP. However, as mentioned earlier, solutions of the OCPs under consideration are symplectomorphisms and thus, it is possible to construct appropriate generating functions and approximations thereof. We do this
by using the theory of discrete Lagrangians \cite{marsden2001discrete} in the OCP context via the control Lagrangian framework which defines exact discrete Lagrangians, thus allowing for the construction of symplectic schemes that are approximations of the OCP solution.

\rodrigo{The variation of the integral part of \eqref{eq:OCP_ODE_augmented_cost} leads to an integral term and a boundary term. The integral term contains the state and adjoint dynamics and the stationarity condition, so evaluation over a solution of the OCP, $(x(t),\lambda(t),u(t))$, makes the contribution vanish. The boundary term is
\begin{equation}
    \left\langle \lambda(T), \delta x(T)\right\rangle_{\mathcal{M}} - \left\langle \lambda(0), \delta x(0)\right\rangle_{\mathcal{M}},\label{eq:adjoint_conservation}
\end{equation}
\rodrigo{whose vanishing} implies that \cite{sanz-serna2015,leok_tran22}
}
\begin{equation*}
    \left\langle \lambda(t), \delta x(t)\right\rangle_{\mathcal{M}},
\end{equation*}
is a conserved quantity for all $t \in [0,T]$. Here, $\left\langle \cdot, \cdot \right\rangle_{\mathcal{M}}: T^*\mathcal{M} \times T\mathcal{M} \to \mathbb{R}$ denotes the natural pairing of vectors and covectors on $\mathcal{M}$ and $\delta x(t)$ is any solution of the variational equation associated to $x$.


\rodrigo{Eq.~\eqref{eq:adjoint_conservation}} is a type of quadratic first integral and its preservation implies preservation of symplecticity \cite{hairergeometric}.

\begin{theorem}
\label{thm:adjoint_method}
Assume $\Phi_h: \mathcal{M} \to \mathcal{M}$ and $\Psi_h: T^*\mathcal{M} \to T^*\mathcal{M}$ are one-step methods such that $\Phi_h = \pi_{\mathcal{M}}\circ \Psi_h$. The previous first integral is preserved if and only if
\begin{equation*}
    (x_{k+1},\lambda_{k+1}) = \Psi_h(x_{k},\lambda_{k}) = (\Phi_h(x_k), (D\Phi_h^*(x_k))^{-1} \, \lambda_{k}).
\end{equation*}
\end{theorem}
\begin{proof}
    By variation, one obtains that
\begin{equation*}
     \delta x_{k+1} = D \Phi_h(x_k) \, \delta x_{k}.
\end{equation*}
Then, \rodrigo{the vanishing of} \eqref{eq:adjoint_conservation} implies that in order for this first integral to be preserved,
\begin{equation*}
    \left\langle \lambda_{k+1}, \delta x_{k+1}\right\rangle_{\mathcal{M}} = \left\langle \lambda_{k+1}, D \Phi_h(x_k) \, \delta x_{k} \right\rangle_{\mathcal{M}} = \left\langle D \Phi^*_h(x_k)\, \lambda_{k+1}, \, \delta x_{k} \right\rangle_{\mathcal{M}} = \left\langle \lambda_k, \delta x_k\right\rangle_{\mathcal{M}},
\end{equation*}
from which the result follows.
\end{proof}
Note, that $D \Phi^*_h$ denotes the adjoint map of $D \Phi_h$ with respect to the natural pairing, which unfortunately does not generally coincide with the commonly defined notion of adjoint method\footnote{In fact, \cite{sanz-serna2015} advocated for the adoption of the nomenclature \emph{reflected} (or \emph{reflection of a}) method for what is commonly known as the adjoint of a method and instead reserve the name \emph{adjoint} for $(D\Phi_h^*)^{-1}$, with $D\Phi_h^*$ as the \emph{transposed}.} \cite{hairer_solving_2009,hairergeometric}.
In particular, the relation from Theorem \ref{thm:adjoint_method} implies method $\Psi_h$ is symplectic and uniquely defined by $\Phi_h$ for the given pairing. 

%
%

\subsection{Optimal control of SODE systems}
\label{sec:OCP_SODE_definition}
Throughout the paper, we will \sigch{make the following}
\begin{assumption}
    The dynamics of the considered OCPs are governed by SODE.
    \label{as:sode}
\end{assumption}
In this case, the state space becomes $\mathcal{M} = T\mathcal{Q}$ of some smooth manifold $\mathcal{Q}$. Throughout, we assume trivialisations $x = (q,v)$ induced by a chart on $\mathcal{Q}$. Then, a controlled SODE is a particular kind of ODE where the vector field $f(x(t),u(t))$ locally splits into $(v(t),\tilde{f}(q(t),v(t),u(t)))$. For the remainder of the text we will simply denote this second component $\tilde{f}$ as $f$ to simplify the notation. It should be clear from context to which we refer.
Then, the OCP takes the form
    \begin{subequations}
	\label{eq:OCP_SODE}
	\begin{alignat}{2}
		     \min_{(q,v,u)} \quad &&      {J}[q,v,u] &= K(q(T), v(T)) + \int_0^{T} \,C(q(t),v(t),u(t))~dt \label{eq:OCP_SODE_cost}\\
		\text{subject to} \quad &&       0&=\phi(q(0),v(0)),\label{eq:OCP_SODE_initial_cond}\\
                                && \dot{q}(t) &= v(t),\label{eq:OCP_SODE_dynamics_q}\\
		                        && \dot v(t)  &= f(q(t),v(t),u(t)).\label{eq:OCP_SODE_dynamics_v}
	\end{alignat}
\end{subequations}
In this case, we assume $C\in C^1(\mathcal{E},\mathbb{R})$, $K\in C^1(T\mathcal{Q},\mathbb{R})$, $\phi\in C^1(T\mathcal{Q},\mathbb{R}^{2\dim \mathcal{Q}})$, $f\in C^1(\mathcal{E},TT\mathcal{Q})$, $(q,v)\in C^2([0,T],T\mathcal{Q})$, $u\in C^1([0,T],\rodrigo{\mathcal{N})}$. 
Thus, Pontryagin's Hamiltonian $\mathcal{H}_{\lambda_0} \in C^1(T^*T\mathcal{Q} \oplus_{T\mathcal{Q}} \mathcal{E},\mathbb{R})$, takes the form
\begin{equation}
\mathcal{H}_{\lambda_0}(q,v,\lambda_q,\lambda_v,u) = \lambda_q^\top v + \lambda_v^\top f(q,v,u) + \lambda_0\, C(q,v,u),
\label{Pontry_H_SODE}
\end{equation}
and the necessary conditions for optimality of a normal solution of the OCP are given by 
  \begin{subequations}
  \label{PMP_SODE}
  \begin{alignat}{2}
        \text{adjoint dynamics} \quad&& \dot{\lambda}_q(t)^{\top} &= D_1 C(q(t),v(t),u(t)) - \lambda_v(t)^{\top}\, D_1 f(q(t),v(t),u(t)),\label{eq:PMP_adjoint_dyn_SODE_lq}\\
        && \dot{\lambda}_v(t)^{\top} &= D_2 C(q(t),v(t),u(t)) - \lambda_v(t)^{\top} \, D_2 f(q(t),v(t),u(t)) - \lambda_q(t)^{\top},\label{eq:PMP_adjoint_dyn_SODE_lv}\\
        \text{stationarity}\quad && 0 &= D_3 C(q(t),v(t),u(t)) - \lambda_v(t)^{\top} \, D_3 f(q(t),v(t),u(t)),\label{eq:PMP_stationarity_SODE}\\
         \text{transversality}\quad &&\lambda_q(T)^{\top} &= -D_1 K(q(T),v(T)),\label{eq:PMP_transversality_SODE_T_lq}\\
	 &&\lambda_v(T)^{\top} &= -D_2 K(q(T),v(T)),\label{eq:PMP_transversality_SODE_T_lv}\\
              &&\lambda_q(0)^{\top} &= \nu^{\top} D_1\phi(q(0),v(0)),\label{eq:PMP_transversality_SODE_0_q}\\
              &&\lambda_v(0)^{\top} &= \nu^{\top} D_2\phi(q(0),v(0)),\label{eq:PMP_transversality_SODE_0_v}
    \end{alignat}
    \end{subequations}
together with the initial condition for the states \eqref{eq:OCP_SODE_initial_cond} and the state dynamics (\ref{eq:OCP_SODE_dynamics_q}-\ref{eq:OCP_SODE_dynamics_v}).

\section{Numerical paradigms in OCPs}
\label{sec:num_paradigms}

\rodrigo{Since our goal is to investigate direct and indirect approaches, some definitions are \sigch{required}. In the following, we introduce the notion of \emph{standard} approaches for the numerical treatment of \michael{general ODE} OCPs informed by what appears in \cite{biral2016notes} and \cite{hager00}. As we focus on numerical methods for OCPs with fixed terminal times, for the remainder of this work we will assume that in the process of discretisation the temporal domain of the OCP, $[0,T]$, is divided into $N \in \mathbb{N}$ sub-intervals defined by an ordered set of distinct temporal nodes $0 = t_0 <  \dots < t_k < \dots < t_N = T$. \sigch{Here,} $h_k = t_{k+1} - t_k$ is said to be the time-step of the $k$-th interval. A numerical method is assumed to provide a set of \emph{nodal values} that can be interpreted as approximations of the corresponding continuous variable evaluated at the temporal node with the same sub-index, e.g.~$x_k \approx x(t_k)$. The method is said to be consistent if its resulting flows match those of the continuous problem at least to first order in $h_k$.}
    \begin{definition}[Standard approaches]
    \label{Standard_definition}
    A \textbf{standard indirect approach} for the solution of an OCP  \michael{\eqref{eq:OCP_ODE}} is constructed with the paradigm `optimise-then-discretise' in three steps:
        \begin{enumerate}
            \item Derive the necessary optimality conditions \michael{\eqref{eq:PMP_ODE}} via  PMP. (optimise)
            \item \label{itm:std_indirect_2} Remove the explicit control-dependence of the state-adjoint equations \michael{\textup{(\ref{eq:PMP_state_dyn_ODE})}} and \michael{\textup{(\ref{eq:PMP_adjoint_dyn_ODE})}} by substituting $u$ by \rodrigo{$\hat{u}(x,\lambda)$ satisfying the} stationarity condition \eqref{eq:PMP_stationarity_ODE}.
            \item Obtain an approximate solution of the OCP by \sigch{consistently} discretising the resulting control-independent state-adjoint equations \rodrigo{on each sub-interval $[t_k, t_{k+1}]$} according to some chosen one-step integration scheme and solving the resulting set of equations together with the transversality conditions \textup{(\ref{eq:PMP_transversality_ODE_T})} \sigch{\eqref{eq:PMP_transversality_ODE_0} and initial state constraint \eqref{eq:PMP_initial_constraint_ODE}}. (discretise)
        \end{enumerate}
          
        A \textbf{standard direct approach} for an OCP \sigch{\eqref{eq:OCP_ODE}} is constructed with the paradigm `discretise-then-optimise' in four steps:
        \begin{enumerate}
            \item \label{itm:std_direct_1} Choose a finite-dimensional control approximation on each sub-interval \rodrigo{$[t_k,t_{k+1}]$}.
            \item Discretise both the objective function $J_\text{dir}\approx J$ \michael{in} \michael{\eqref{eq:OCP_ODE_cost}} and state equations \textup{(\ref{eq:OCP_ODE_dynamics})} on each interval \rodrigo{consistently}. \rodrigo{These, together with} the initial state constraint \eqref{eq:OCP_ODE_initial_cond} 
            \rodrigo{result in} a finite-dimensional constrained optimisation problem. 
            (discretise)
            \item \label{itm:std_direct_3} Derive the necessary optimality conditions in the form of Karush-Kuhn-Tucker (KKT) conditions by augmenting the discrete state equations via discrete Lagrange multipliers and solve the resulting set of algebraic equations. (optimise)
            \item \label{itm:std_indirect_4} Compute nodal costate values from the solution \rodrigo{of the previous step via} CMP. \rodrigo{Use these to derive nodal controls} 
            via the continuous stationarity condition \eqref{eq:PMP_stationarity_ODE}.
        \end{enumerate}
    \end{definition}

\rodrigo{In step \ref{itm:std_direct_1} of standard direct approaches\sigch{,} one introduces a finite-dimensional approximation of the space of controls on each sub-interval. For simplicity, we assume that every interval is treated identically. Moreover, we will assume throughout that said finite-dimensional approximation is parametrised by $\left\{ U_k^i \in \mathcal{A}_i\right\}_{i = 1}^{s}$ where $\mathcal{A}_i$ is a suitable family of parameter spaces and each $U_k^i$ is referred to as a \emph{control parameter}. Frequently, $\mathcal{A}_i = \mathcal{N}$, \michael{$\forall i$}, with the coefficients $U_k^i$ representing particular values of the controls, \rodrigo{i.e. there exist $c_i \in [0,1]$ such that $U_k^i \approx u(t_k + c_i h)$}, as in Hager's example in \eqref{RK_example_direct}. \rodrigo{We refer to these as stage controls.}}

\begin{remark}
    \label{more_general_indirect_remark}
 \michael{In the application of standard approaches, alteration of}
 the corresponding steps given in \sigch{Definition} \ref{Standard_definition} or the skipping of certain steps \michael{are possible}. Note the following consequences.
    \begin{itemize}
        \item 
        \michael{In some \sigch{standard indirect} cases, step \ref{itm:std_indirect_2} is not performed, resulting in an explicit treatment of the controls also for the indirect approach, i.e.~necessitating the discretisation of the DAEs \eqref{eq:PMP_ODE}. }
               \michael{ Such  explicit treatment is often done} in higher dimensional OCPs \sofya{such as discretised infinite dimensional problems or in case of machine learning, when the final condition on the state is not fixed, but rather appears as a soft constraint. For such problems, the forward-backward sweep methods or Krotov-type methods can be \sigch{preferrable} for the implementation. One iteration of such methods is  computationally \sigch{less} expensive than solving of the full set of equations obtained from the discretisation (\cite{Krotov1993,McAsey2012}). }
                
        Since the nodal control values can be computed via \michael{\eqref{eq:PMP_stationarity_ODE}} from the nodal solution of state and costate, the discrete controls may either be of the same \sigch{accuracy} order or lower, thus making it preferable to substitute the controls (see also \cite{biral2016notes}).
        \item \michael{The implications for the obtained results, when skipping step \ref{itm:std_indirect_2}, will be given as Remark \ref{general_indirect_conclusions_remark}.}
         \item For a standard direct approach, step \ref{itm:std_direct_3} \rodrigo{implies a direct application of} 
         the Lagrange multiplier theorem \rodrigo{resulting in a particular augmented cost function. This can be regarded as a specific choice of pairing between between multipliers and equations or between states and costates. Modifications to those pairings e.g.~introducing state dependence, lead to modifications to the adjoint dynamics and thus, different stationarity conditions. We regard these as non-standard and they} 
         will not be investigated further in this work.
         
        \item \michael{Often,}
        steps \ref{itm:std_direct_1}-\ref{itm:std_direct_3} for the standard direct approach \michael{are considered} as the end point, \rodrigo{resulting in a solution \sigch{of the KKT conditions} composed of nodal state values, Lagrange multipliers and control parameters}. This is, however, incomplete and leads to common misconceptions about direct approaches. \michael{E.g.~naively interpreting the Lagrange multipliers as nodal values of the costate may cause order reduction in the numerical solution of the adjoint\sigch{s} and control\sigch{s} (see also Remark \michael{\ref{orderreduction_remark}})}.\\
        It is necessary to perform the final step \ref{itm:std_indirect_4} \rodrigo{in order to recuperate the proper nodal values of the costates and the controls}. \sigch{This may be regarded as the canonical way of obtaining the adjoints and controls.}
        \end{itemize}
\end{remark}

In order to elucidate the differences between these direct and indirect approaches \sigch{of Definition} \ref{Standard_definition}, it is illustrative 
to consider an example application of them. Consider Hager's example \cite{hager00} of an $s$-stage 
\rodrigo{RK} scheme of a system \sigch{not explicitly depending on time,} defined by the parameters $(a_{ij},b_j)$. 
For ease of comparison, note that \cite{hager00} considers $\dot{x} = f(x,u)$ and $C=0$. 
For a standard direct approach, the time-interval is subdivided into $N$ intervals with $[t_k,t_{k+1}]$, fixed step-size $t_{k+1}-t_k = h> 0,$ and $ t_0=0, t_N=T$. Following the steps outlined in Definition \ref{Standard_definition} for a direct approach, the controls will be approximated here by introducing stage controls $U_k^i\in \mathcal{N},i=1,\dots,s$. Then the cost and state equation are fully discretised in 
the following form 
\begin{subequations}
    \label{RK_example_direct}
    \begin{align}
        \min_{(x_d,\{U_d^i\}_{i=1}^s)} \quad& J_\text{dir} [x_d,\{U_d^i\}_{i=1}^s]=K(x_N) +h \sum_{k=0}^{N-1}\sum_{i=1}^s b_i C(X_k^i,U_k^i)&&\\
        \text{subject to}\quad& 0=\phi(x_0)&&\\
        & x_{k+1} = x_k + h \sum_{i=1}^s b_i f(X_k^i, U_k^i),\quad X_{k}^i = x_k + h \sum_{j=1}^s a_{ij} f(X_k^j, U_k^j),\quad i=1,\dots,s,\label{RK_direct_state}
    \end{align}
\end{subequations}
with \sigch{$x_d= \{x_0,x_1,\dots,x_N\}$,}  and \sigch{$U_d^i=\{U_0^i,\dots,U_{N-1}^i\}$}.
 Following Hager (\cite{hager00}), KKT can be derived and the resulting set of algebraic equations rewritten using the CMP via 
(see in particular Eqs.~(32) and (33) \michael{in \cite{hager00}}) to obtain \michael{for} $k=0,\dots, N-1$, 
\begin{subequations}
    \begin{alignat}{3}
        \text{state}&\quad& x_{k+1} &= x_{k} \sigch{+} h\sum_{i=1}^s b_i f_{k}^i,\quad  X_{k}^i = x_{k} + h\sum_{j=1}^s a_{ij} f_{k}^j &\qquad \michael{i=1,\dots,s}\label{state_RK}\\
        \text{adjoint}&\quad& \lambda_{k+1}^{\michael{\top}}&= \lambda_{k} ^{\michael{\top}}+h \sum_{i=1}^s \tilde{b}_i \left[ D_1 C_k^i- (\Lambda_{k}^{i})^{\top} D_1 f_k^i\right] \nonumber\\
        &\quad& (\Lambda_{k}^{i})^{\top} &=\lambda_{k}^\top + h\sum_{j=1}^s \tilde{a}_{ij} \left[ D_1 C_k^j - (\Lambda_{k}^{j})^{\top} D_1 f_k^j \right] &\qquad \michael{i=1,\dots,s}\label{costate_RK}\\
        \text{stationarity}&\quad& 0 &= D_2 C_k^i - (\Lambda_{k}^{i})^{\top} D_2 f_k^i, &\qquad \michael{i=1,\dots,s}\label{stationary_RK}\\
        \text{transversality}&\quad& \lambda_{N}^\top &= -D K(x_N).
    \end{alignat}
    \label{direct_PMP_RK_example}
\end{subequations}
where \rodrigo{the shorthands $C_k^i = C(X_k^i,U_k^i)$ and $f_k^i = f(X_k^i,U_k^i)$ have been introduced, and} $(\tilde{a}_{ij},\tilde{b}_i)\in [0,1], ~i,j=1,\dots,s$ is a new set of RK 
coefficients satisfying that
\begin{align*}
    \tilde{a}_{ij}b_i + \tilde{b}_j a_{ji} &= b_i \tilde{b}_j, \quad \;\forall i, j = 1,\dots,s\\
    \tilde{b}_i &= b_i,\quad \quad \forall i = 1,\dots,s,
\end{align*}
\rodrigo{which define the adjoint map described in Theorem \ref{thm:adjoint_method},}
and $\Lambda_{k}^{i}$ \sigch{represent} the stage values of the costates $\lambda_{k}$. 
Thus, Eqs.~\eqref{direct_PMP_RK_example} are precisely a symplectic partitioned \rodrigo{RK} 
scheme applied to the state-adjoint dynamics.
Obtaining this form,  \eqref{direct_PMP_RK_example}, for the KKT of \eqref{RK_example_direct} is \emph{a priori} a non-trivial endeavour \michael{and demands a CMP}. \michael{In \cite{hager00} the initial state is fixed, \sigch{thus} $\delta x_0=0$, \sigch{and} the augmented objective is (see discussion before Eq.~(15) in \cite{hager00})
\begin{align*}
\tilde{J}_\text{dir} &= J_\text{dir} + \sum_{k=0}^{N-1}\rodrigo{\mu}_{k+1}^\top \left( x_{k+1}-x_k - h\sum_{i=1}^s b_i f_k^i\right)+\sum_{k=0}^{N-1}\sum_{i=1}^s \rodrigo{\text{M}}_{k}^{i,\top} \left(X_k^i- x_k - h\sum_{j=1}^s a_{ij} f_k^j\right),
\end{align*}
\michael{with discrete nodal and stage Lagrange multipliers $\rodrigo{\mu}_{k+1}$, $\rodrigo{\text{M}}_{k}^i$}.
\michael{\sigch{The} CMP is obtained in \cite{hager00} by a priori postulating that the discrete Lagrange multipliers associated to the nodal equations \eqref{RK_direct_state}} are precisely the nodal values of the costate, $\rodrigo{\mu}_{k+1}=\lambda_{k+1}$ \michael{and further postulating the \rodrigo{extension} of the adjoint equations obtained,~$\Delta \lambda_{k} =\sum_{i=1}^s\rodrigo{\text{M}}_{k}^i/h$\sigch{, with $\Delta \lambda_k := (\lambda_{k+1}-\lambda_k)/h$}, to $k=0$}. The KKT of $\tilde{J}_\text{dir}$ then yield the same solution as \eqref{direct_PMP_RK_example} for the nodal values of state and costate. \rodrigo{Additionally}
, the standard form of the costate equations \eqref{costate_RK} may be obtained 
by \rodrigo{relating the Lagrange multipliers $\rodrigo{\text{M}}_{k}^{i}$ with stage evaluations of the costates} 
 $$ (\rodrigo{\text{M}}_{k}^{\michael{i}})^{\top} := h b_i  (\Lambda_{k}^{i})^{\top} f_k^i, \qquad \text{for } i = 1, \dots, s, \; k = 0, \dots, N-1,$$
and 
rewriting the corresponding costate equations of the KKT.}

Given how the control approximation is defined, the stationarity condition \eqref{stationary_RK} reduces to a stage evaluation of \eqref{eq:PMP_stationarity_ODE}.
This, in turn, means that, under the regularity assumptions on the OCP, the values of these stage controls can be determined as stage evaluations of the continuous relation, i.e.~$U_k^i = \michael{\rodrigo{\hat{u}}(X_k^i,\Lambda_{k}^i)}$. 
Consequently, removing the dependence on $U_k^i$ altogether in \eqref{RK_example_direct} using Eq.~\eqref{eq:PMP_stationarity_ODE}, the approach 
takes the precise 
form of a symplectic \rodrigo{standard} indirect approach as defined in \sigch{Definition} \ref{Standard_definition}. 
\rodrigo{Thus,} \eqref{RK_example_direct} \michael{naturally} defines a family of equivalent standard direct/indirect symplectic RK approaches. \michael{\rodrigo{In the following section}
, we \rodrigo{make this} 
equivalence \sigch{precise} in the context of OCPs \sigch{by giving a canonical definition for the CMP}.}

\rodrigo{To conclude this section, and in order to highlight the importance of a correct CMP, let us briefly consider the particular case of the 1-stage Gauss method, i.e.~the midpoint rule, with $b_1 = 1$, $a_{1 1} = 1/2$. In this case, the state equations read
\begin{align*}
    x_{k+1} &= x_{k} + h f(X_k,U_k)\\
    X_k &= x_k + \frac{h}{2} f(X_k,U_k).
\end{align*}
However, these can be simplified realising that $X_k = (x_{k+1} + x_k)/2$ (hence the name midpoint rule), so one may equivalently write
\begin{equation*}
    x_{k+1} = x_{k} + h f\left(\frac{x_{k+1}\sigch{+}x_k}{2},U_k\right).
\end{equation*}
\sigch{By virtue of Theorem \ref{thm:adjoint_method}, these midpoint prescriptions have to yield the same state-adjoint flow.}
One may assume that writing either
\begin{equation*}
    K(x_N) + \sum_{k = 0}^{N-1} \left[ h C(X_k,U_k) + \mu_{k+1}^{\top} (x_{k+1} - x_{k} - h f(X_k,U_k)) + (\text{M}_k)^{\top} \left( X_k - x_k - \frac{h}{2} f(X_k,U_k) \right)\right]
\end{equation*}
or the seemingly innocuous modification
\begin{equation*}
    K(x_N) + \sum_{k = 0}^{N-1} \left[ h C\left(\frac{x_{k+1} + x_k}{2},U_k\right) + \tilde{\mu}_{k+1}^{\top} \left(x_{k+1} - x_{k} - h f\left(\frac{x_{k+1} + x_k}{2},U_k\right)\right)\right]
\end{equation*}
is equivalent if we assume $\tilde{\mu} = \mu$. However, this identification is incorrect and in fact, invoking Theorem~\ref{thm:CMP_direct_SODE}, one can see that
\begin{equation*}
    \tilde{\mu}_{k+1} = \mu_{k+1} + \frac{1}{2} \text{M}_k.
\end{equation*}
\michael{While one obtains $\mu_{k+1}=\lambda_{k+1}$,} $\tilde{\mu}_{k+1}$ is not a pure nodal value since it contains the stage value $\text{M}_k$, and thus converges generally at a lower rate than $\mu_{k+1}$.
}
\sigch{Note that while the CMPs defined above might take rather simple forms, in general this relation can be highly non-trivial. E.g.~for the SODE formulation for the RK schemes given in \eqref{eq:CMP_SODE_example} takes a more complex form for the chosen shape of the state equations.}

\begin{remark}\label{orderreduction_remark}
\sigch{
There are certain misconceptions about OCPs,
regarding the accuracy of direct vs.~indirect approaches. In particular, direct methods are generally regarded as less accurate than indirect methods. Part of it stems from the conflation of several phenomena that can result in a lower convergence rate for the solution of an OCP than the expected one given 
the \rodrigo{choice of} discretisation 
\rodrigo{used} for the state dynamics and cost function. 
\rodrigo{For instance, whenever control constraints are considered, non-smoothness can appear in the problem, e.g. in the form of bang-bang controls, and not adapting the discretisation to the corresponding switching structure can lead to decreased
accuracy.}
While indirect \rodrigo{methods are} typically 
built \rodrigo{with said} 
switching structure \rodrigo{in mind}, direct approaches \rodrigo{frequently are not.} 
As reported in \cite{hager00} and references therein, order reduction can also occur where the 
order \rodrigo{of the chosen method} for the state equations and cost function of the direct approach differs from the order of \rodrigo{the resulting partitioned scheme (the pair $(\Phi_h,D (\Phi_h^*)^{-1})$ in Theorem \ref{thm:adjoint_method}).} 
\rodrigo{Another source of order reduction stems from the application of an incorrect CMP, i.e. misinterpreting the role of the discrete KKT Lagrange multipliers. Theorem \ref{thm:CMP_direct_SODE} shows the correct CMP based on the notion of generating function.} 
}
\end{remark}

\section{Equivalences between numerical approaches}
\label{sec:main_section}

As mentioned in the introduction, the focus of this work lies in the theoretical properties, \sigch{in particular for SODE or FCEL OCPs,} and the relation of the standard approaches given in Definition \ref{Standard_definition}, not \michael{on} how to solve the resulting set of algebraic equations in an efficient way. 
In particular, we want to devise \textit{equivalent} direct and indirect approaches. For that goal, it is important 
to define what is meant by equivalence of numerical approaches in this context.

Under Definition \ref{Standard_definition}, the numerical solution provided by any of these approaches is a triple $(x_d,\lambda_d,u_d)$, where each element is a discrete curve, i.e.~an ordered set of nodal values $x_d = \{x_k \in \mathcal{M}\}_{k = 0}^N$, and analogously for $\lambda_d$ and $u_d$. For each $k = 0,\dots,N$, the triple $(x_k,\lambda_k,u_k)$ is a point on $T^{\michael{*}} \mathcal{M} \oplus_{\mathcal{M}}\mathcal{E}$, and, in particular $u_k = \rodrigo{\hat{u}}(x_k,\lambda_k)$ using the stationarity condition \eqref{eq:PMP_stationarity_SODE}.
\michael{\begin{definition}[Equivalence of numerical approaches]
\label{def:weak_strong_equivalence}
    Consider two numerical methods for the OCP \eqref{eq:OCP_SODE} \rodrigo{providing} 
    corresponding solutions $(x_d,\lambda_d,u_d)$ and $(\tilde{x}_d,\tilde{\lambda}_d,\tilde{u}_d)$.
    The methods are said to be \rodrigo{strongly equivalent (or simply equivalent)} in the OCP sense if the\rodrigo{ir} solutions coincide up to a coordinate transformation, i.e.~if \rodrigo{there exists a local} diffeomorphism $F$ \rodrigo{on $T^*\mathcal{M} \oplus_{\mathcal{M}} \mathcal{E}$} such that $(\tilde{x}_d,\tilde{\lambda}_d\rodrigo{,\tilde{u}_d}) = F(x_d,\lambda_d\rodrigo{,u_d})$. 
\end{definition}}
\rodrigo{\begin{remark}
    The reason to introduce the qualifying `strongly' comes from the different but related concept of weakly and strongly equivalent methods in discrete Lagrangian mechanics \michael{(see Remark \ref{remark:on_equivalence_notions}) and discussion before Proposition \ref{prop:equivalence_CD_CI}}.
    For the purpose of the current work\sigch{,} we will \michael{solely focus on such strong equivalence and}  simply refer to strongly equivalent methods in the OCP sense as equivalent.
\end{remark}}

In the following, the class of all pairs of equivalent standard direct/indirect approaches is 
constructed. This is accomplished via 
an alternative, yet equivalent, formulation of PMP in the form of the control Lagrangian framework in \cite{leyendecker2024new,sato2025,maslovskaya2026}. This alternative framework allows for the theory of discrete Lagrangians \cite{marsden2001discrete} to be applied in the (SODE) OCP context \cite{kono2025,konopik2026variational}. This framework defines both so-called control-dependent (CD) and control-independent (CI) control Lagrangians, which allow for the construction of equivalent methods to 
either kind of standard approach.

\subsection{Equivalences in the SODE OCP case}
\label{sec:construction_topic_SODE}
This part of the paper focusses on SODE OCPs and derives the equivalences between standard approaches and approaches derived from the control Lagrangian framework.
For the purpose of constructing equivalent standard direct and indirect approaches using the control Lagrangian framework, first some of its key results are summarised.
The control Lagrangian approach, developed in \cite{sato2025,leyendecker2024new}, for general SODEs rephrases the state equation in its equivalent second order form and derives variationally the necessary optimality conditions. For that, one \sigch{augments the SODE via}  the Lagrange multiplier $\kappa \in T^*\mathcal{Q}$, which will eventually coincide with \sigch{the costate }$\lambda_v$ \sigch{defined in \eqref{Pontry_H_SODE}}, leading to the augmented objective
\begin{align}
            \tilde{J}_2[y,u,\nu] &= K(q(T),\dot{q}(T)) + \nu^\top \phi(q(0),\dot q(0))  \label{eq:functional_J2}\\
            &+ \int_{0}^T \left[ C(q(t),\dot{q}(t),u(t)) + \kappa(t)^{\top} (\ddot{q}(t) - f(q(t),\dot{q}(t),u(t)))\right] dt\,.\nonumber
    \end{align}
    Here, $y = (q,\kappa)$ represents a curve on $T^*\mathcal{Q}$.
    Performing integration by parts, one obtains the alternative augmented objective function
        \begin{align}
		\tilde{J}_3^\mathcal{E}[y,u,\nu] &= K(q(T),\dot{q}(T)) + \nu^\top \phi(q(0),\dot q(0)) + \kappa(T)^{\top} \dot{q}(T) - \kappa(0)^{\top} \dot{q}(0) \label{eq:functional_J3}\\
		&+ \int_{0}^T \left[ C(q(t),\dot{q}(t),u(t)) - \dot{\kappa}(t)^{\top} \dot{q}(t) - \kappa(t)^{\top} f(q(t),\dot{q}(t),u(t)))\right] dt\,,\nonumber
    \end{align}
    \sigch{where we identify the control Lagrangian}
          \begin{equation}
    \tilde{\mathcal{L}}^\mathcal{E}:TT^*\mathcal{Q}\oplus_{T\mathcal{Q}}^\alpha \mathcal{E}\rightarrow \mathbb{R},\quad\tilde{\mathcal{L}}^\mathcal{E}(y,\dot y,u) = \dot{\kappa}^{\top} \dot{q} + \kappa^{\top} f(q,\dot{q},u) - C(q,\dot{q},u)\,
            \label{control_lagrangian}
        \end{equation}
with $\oplus_{T\mathcal{Q}}^\alpha$ a $\alpha_\mathcal{Q}$-twisted sum (see details in \cite{sato2025}) between the state tangent bundle $(y,\dot y)=(q,\kappa,\dot q,\dot\kappa)\in TT^*\mathcal{Q}$ and control space $\mathcal{E}$.  
For specific computations later on, it will be helpful to further introduce an abnormal multiplier $\psi\in \mathbb{R}$ for the running cost in the control Lagrangians, defining a generalised control Lagrangian
\begin{equation}
\newL^{\mathcal{E},\psi}: TT^*\oplus_{T\mathcal{Q}}^\alpha \mathcal{E} \times \mathbb{R},\quad \newL^{\mathcal{E},\psi}(y,\dot y, u, \psi)= \dot{\kappa}^\top \dot q + \kappa^\top f(q,\dot q, u) + \psi \, C(q,\dot q, u),
\label{eq:abnormal_control_L}
\end{equation}
so that $\newL^{\mathcal{E}}=\left.\newL^{\mathcal{E},\psi}\right|_{\psi=-1}$. Obviously, this multiplier can be related to the abnormal multiplier of PMP.
Vanishing variations of $\tilde{J}_3^\mathcal{E}$ yield necessary optimality conditions in the form of Euler-Lagrange equations of $\newL^\mathcal{E}$, 
     \begin{subequations}
    \begin{align}
             \text{adjoint dynamics} \quad & D_1 \tilde{\mathcal{L}}^\mathcal{E}(q(t),\kappa(t),\dot{q}(t),\dot{\kappa}(t),u(t)) = \frac{d}{dt}\left( D_3 \tilde{\mathcal{L}}^\mathcal{E}(q(t),\kappa(t),\dot{q}(t),\dot{\kappa}(t),u(t)) \right)\label{cont_costate}\\
            \text{state dynamics} \quad & D_2 \tilde{\mathcal{L}}^\mathcal{E}(q(t),\kappa(t),\dot{q}(t),\dot{\kappa}(t),u(t)) = \frac{d}{dt}\left( D_4 \tilde{\mathcal{L}}^\mathcal{E}(q(t),\kappa(t),\dot{q}(t),\dot{\kappa}(t),u(t)) \right) \label{cont_state}\\
        \text{stationarity}\quad& 0 = D_5 \tilde{\mathcal{L}}^\mathcal{E}(q(t),\kappa(t),\dot{q}(t),\dot{\kappa}(t),u(t))\label{cont_control}\\
        \text{transversality}\quad & \kappa(T)^\top= -D_2 K(q(T),\dot q(T))\label{controlLtransvers_k_T}\\
        &\dot \kappa(T)^\top = D_1 K(q(T),\dot q(T)) \nonumber\\
        &\hphantom{\dot \kappa(T)^\top}+ D_2 C(q(T),\dot{q}(T),u(T))+ D_2 K(q(T),\dot{q}(T)) D_2 f(q(T),\dot{q}(T),u(T))\label{controlLtransvers_vk_T}\\
         &\kappa(0)^\top= \nu^\top D_2 \phi(q(0), \dot q(0)) \label{controlLtransvers_k_0}\\
         & \dot \kappa(0)^\top = -\nu^\top D_1 \phi(q(0),\dot q(0))\nonumber\\ 
         &\hphantom{ \dot \kappa(0)^\top } +D_2 C(q(0), \dot q(0),u(0))   - \nu^\top D_2 \phi(q(0),\dot q(0)) D_2 f(q(0),\dot q(0), u(0)) 
         \label{controlLtransvers_vk_0}\\
        \text{initial state}\quad & \phi(q(0),\dot q(0))=0.
    \end{align}
    \label{control_PMP}
    \end{subequations}

Under the condition of algebraic regularity, \rodrigo{i.e.~regularity of the matrix $D_{5,5} \newL^{\mathcal{E}}(q,\kappa,\dot{q},\dot{\kappa},u)$,} 
the stationarity condition \eqref{cont_control} 
locally defines 
a relation between the controls and the state-adjoint variables $u = \rodrigo{\hat{u}}(y,\dot y)$. Thus, an alternative formulation emerges by 
eliminating the controls. This allows us to rewrite the CD control Lagrangian $\newL^\mathcal{E}$ into the CI control Lagrangian
    \begin{equation}
        \label{eq:CI_control_Lag}
        \newL (y,\dot y ) = \newL^\mathcal{E}(y,\dot y, \rodrigo{\hat{u}}(y,\dot y))
    \end{equation}
    which has the same structure as a standard  mechanical Lagrangian. 
    Further, the CI formulation of the augmented objective function,
    \begin{equation}
        \tilde{J}_3 [y,\nu] = K(q(T),\dot q(T)) + \nu^\top \phi(q(0), \dot q(0)) + \kappa(T)^\top \dot q(T)-\kappa(0)^\top \dot q(0) 
        - \int_0^T \newL(y,\dot y)\,\text{d}t,
        \label{u_indep_obj}
    \end{equation}
    can be defined.
    Vanishing variations of $\tilde{J}_3$ yield necessary optimality conditions.

    Importantly, the necessary optimality conditions derived variationally from $\tilde{J}_3^\mathcal{E},\tilde{J}_3$ are equivalent to PMP in this setting \cite{sato2025}. \rodrigo{It is important to highlight,} \michael{however,} \rodrigo{that while} 
    \rodrigo{the corresponding} Pontryagin's Hamiltonian $\mathcal{H}$ \michael{
    is singular \rodrigo{in the Hamiltonian sense}
    , since $\partial_{\lambda} \partial_\lambda\mathcal{H}=0$,}
    the CD and CI control Lagrangians $\newL^\mathcal{{E}},\newL$ \rodrigo{so defined} are hyperregular
    \rodrigo{. This means that the fibre derivative}
    \begin{equation}
    (q,\kappa,p_{\sigch{q}}, p_{\sigch{\kappa}})\mapsto (q,\kappa,\dot q,\dot \kappa): \quad\dot q \equiv p_\kappa,\; p_q^{\michael{\top}}\equiv\dot \kappa^\top + \kappa^\top D_2 f(q,\dot q,u)-D_2 C(q,\dot q,u),
    \label{Legendre_trafo}
    \end{equation}
    \rodrigo{is a diffeomorphism, which defines}
    a control Hamiltonian $\tilde{\mathcal{H}}^\mathcal{E}: T^*T^*\mathcal{Q}\oplus_{T\mathcal{Q}}^{\beta}\mathcal{E}\rightarrow \mathbb{R}$, $$\tilde{\mathcal{H}}^\mathcal{E}(y,p_y)= \sigch{p_q^\top p_\kappa} - \kappa^\top f(q,p_\kappa,u)-C(q,p_\kappa,u),$$ \rodrigo{via Legendre transform,} and analogously for the CI formulation, $\tilde{\mathcal{H}}:T^*T^*\mathcal{Q}\rightarrow \mathbb{R}$.
    The variables of PMP and $\tilde{J}_{3}^\mathcal{E},\tilde{J}_3$ can 
    be 
    related (see also \cite{sato2025}) 
        \begin{align}
        (q,\kappa, p_q,p_\kappa) \mapsto (q,v,\lambda_q,\lambda_v):&\quad \kappa\equiv\lambda_v,\; p_\kappa \equiv v,\; \lambda_q \equiv - p_q, \label{momenta_relation}
        \end{align}
      which may be used to relate the resulting numerical schemes from the control Lagrangian approach to the standard approaches.
      
      The control Lagrangian formulation lets us apply the theory of discrete Lagrangians \cite{marsden2001discrete} to derive numerical schemes with proven convergence according to variational error analysis, which will be utilised to construct the class of equivalent direct and indirect approaches.

       In order to discretise the formulation 
       (see \cite{kono2025},\cite{konopik2026variational}), 
       \michael{once more $N$ time-intervals are considered with fixed step-size $h$ for simplicity.}
       The objective functions \eqref{eq:functional_J3},\eqref{u_indep_obj} admit an interval decomposition
    \begin{subequations}
    \label{exact_disc_definition}
    \begin{align}
            \tilde{J}_3^\mathcal{E}&[\{y_{k,k+1},u_{k,k+1}\}_{k=0}^{N-1},\nu] = K(q_{N-1,N}(h),\dot{q}_{N-1,N}(h)) + \nu^\top\phi(q_{0,1}(0), \dot{q}_{0,1}(0) )\nonumber\\
            &+ \kappa_{N-1,N}(h)^\top \dot{q}_{N-1,N}(h) - \kappa_{0,1}(0)^\top \dot{q}_{0,1}(0) - \sum_{k=0}^{N-1}  \int_{0}^{h} \newL^\mathcal{E}(y_{k,k+1}(t),\dot{y}_{k,k+1}(t),u_{k,k+1}(t))\,dt \label{exact_disc_CD_definition}\\
        \tilde{J}_3&[\{y_{k,k+1}\}_{k=0}^{N-1},\nu] = K(q_{N-1,N}(h),\dot{q}_{N-1,N}(h)) + \nu^\top\phi(q_{0,1}(0), \dot{q}_{0,1}(0) )\nonumber\\
            &+ \kappa_{N-1,N}(h)^\top \dot{q}_{N-1,N}(h) - \kappa_{0,1}(0)^\top \dot{q}_{0,1}(0) - \sum_{k=0}^{N-1} \int_{0}^{h} \newL(y_{k,k+1}(t),\dot{y}_{k,k+1}(t))\,dt\label{exact_disc_CI_definition}
    \end{align}
    \label{exact_SODE_Lagrangians_definition}
    \end{subequations}
    where, now $y_{k,k+1}, u_{k,k+1}$ are defined on the interval $[0,h]$ and satisfy the continuity condition $y_{k-1,k}(h) = y_{k,k+1}(0)$ for $k = 1,\dots,N-1$. 
    
    Let us now introduce the exact discrete CD and CI control Lagrangians
    \begin{subequations}
    \label{eq:exact_disc_SODE_Lagrangians_definition}
    \begin{align}
        \newL_{d}^{\mathcal{E},e}(y_k, y_{k+1}, u_{k,k+1},h) &= \int_{0}^{h}\newL^\mathcal{E}(y_{k,k+1}(t), \dot{y}_{k,k+1}(t), u_{k,k+1}(t)) \,dt,\label{exact_disc_CD_SODE_Lagrangian_definition}\\
        \newL_{d}^{e}(y_k, y_{k+1},h) &= \int_{0}^{h}\newL(y_{k,k+1}(t), \dot{y}_{k,k+1}(t)) \,dt\,.\label{exact_disc_CI_SODE_Lagrangian_definition}
    \end{align}
    \end{subequations}
    In the CD case, $y_{k,k+1}$ and $u_{k,k+1}$ are a pair of curves simultaneously satisfying \eqref{cont_costate} and \eqref{cont_state} on the interval $[0,h]$ with $y_{k} = y_{k,k+1}(0)$, $y_{k+1} = y_{k,k+1}(h)$. In the CI case, $y_{k,k+1}$ denotes the unique solution of the same equations with $u_{k,k+1}$ satisfying \eqref{cont_control} on the same interval. The definition of $\newL_{d}^{\mathcal{E},e}$ extends trivially to the generalised CD control Lagrangian 
    $\newL^{\mathcal{E},\psi}$ 
    \eqref{eq:abnormal_control_L},     defining 
    a generalised 
    exact discrete CD control Lagrangian $\newL_{d,k}^{\mathcal{E},\psi,e}$.
    Obviously, $\newL_{d,k}^{\mathcal{E},e}=\left.\newL_{d,k}^{\mathcal{E},\psi,e}\right|_{\psi = -1}$. Assuming sufficiently small $h$ and sufficiently close $y_k$ and $y_{k+1}$ these objects are well-defined.  
    
    \rodrigo{We can compute the discrete fibre derivatives,
    \begin{subequations}
        \begin{alignat}{2}
        \lambda_{q,k}^{\michael{\top}} = -p_{q,k}^{\michael{\top}} &= -\partial_{q_k} \newL^{\mathcal{E},e}_{d,k}, \qquad &\lambda_{q,k+1}^{\michael{\top}}=-p_{q,k+1}^{\michael{\top}} &= \partial_{q_{k+1}} \newL^{\mathcal{E},e}_{d,k},\\
        \dot{q}_{k} = p_{\kappa,k} &= -\partial_{\kappa_k} \newL^{\mathcal{E},e}_{d,k}, \qquad & \dot{q}_{k+1} = p_{\kappa,k+1} &=\partial_{\kappa_{k+1}} \newL^{\mathcal{E},e}_{d,k}, \label{eq:discrete_velocities}
        \end{alignat}
        \label{eq:discrete_fibre_derivatives}
    \end{subequations}
    and similarly for $\newL^{e}_{d,k}$ \cite{kono2025,konopik2026variational}, with the obvious shorthands $\newL^{\mathcal{E},e}_{d,k} = \newL^{\mathcal{E},e}_{d}(y_k,y_{k+1},u_{k,k+1},h)$, $\newL^e_{d,k} = \newL_{d}(y_k,y_{k+1},h)$. The fibre derivatives of these two discrete Lagrangians induce discrete flows $\Phi_h^{u_{k,k+1}}, \Phi_h$ on $T^*T^*\mathcal{Q}$, \sigch{$(q_{k},\kappa_k,$ $ p_{q,k},p_{\kappa,k}) \mapsto (q_{k+1},\kappa_{k+1},p_{q,k+1},p_{\kappa,k+1})$}, respectively. There are several things to keep in mind here. Notice that if prior to differentiating we substitute $u_{k,k+1}$, a priori a function of time, by a control in \emph{feedback form}, i.e. a state or even state-adjoint dependent function of the form $\tilde{u}(y_{k,k+1},\dot{y}_{k,k+1})$, the resulting fibre derivatives get modified. More explicitly, if we denote $\tilde{u}_d^e(y_{k},y_{k+1},h) = \tilde{u}(y_{k,k+1},\dot{y}_{k,k+1})$, then the function $S(y_{k},y_{k+1},h) = \newL_{d}^{\mathcal{E},e}(y_{k},y_{k+1},\tilde{u}_d^e(y_{k},y_{k+1},h),h)$ has fibre derivatives
    \begin{align*}
        D_i S_k = \left.D_i \newL_{d,k}^{\mathcal{E},e}\right\vert_{u_{k,k+1} = \tilde{u}_d^e} + \left.D_3 \newL_{d,k}^{\mathcal{E},e}\right\vert_{u_{k,k+1} = \tilde{u}_d^e} D_1 \tilde{u}_{d}^e, \qquad i = 1,2.
    \end{align*}
    If one interprets these as momenta $(p_{q},p_{\kappa})$ as in \eqref{eq:discrete_fibre_derivatives}, it is easy to check that generally the induced discrete flow has little to do with our original system. However, from the definition of $\newL$, \eqref{eq:CI_control_Lag}, and denoting the discrete control law $\hat{u}_d^e(y_k,y_{k+1},h) = \hat{u}(y_{k,k+1},\dot{y}_{k,k+1})$ which satisfies the stationarity condition, $D_3 \newL_{d}^{\mathcal{E},e}(y_{k},y_{k+1},\hat{u}_d^e(y_k,y_{k+1},h),h) = 0$, we see that    
    \begin{align*}
        D_i \newL_{d,k}^{e} &= \left.D_i \newL_{d,k}^{\mathcal{E},e}\right\vert_{u_{k,k+1} = \hat{u}_d^e} + \left.D_3 \newL_{d,k}^{\mathcal{E},e}\right\vert_{u_{k,k+1} = \hat{u}_d^e} D_i \hat{u}_{d}^e\\
        &= \left.D_i \newL_{d,k}^{\mathcal{E},e} \right\vert_{u_{k,k+1} = \hat{u}_d^e}, \qquad i = 1,2.
    \end{align*}
    Thus, from all of the above, we can state} \michael{the following}
    \begin{lemma}\label{lem:discrete_CD_CI_Lag_as_gen_fun}\hphantom{.}
        \begin{itemize}
            \item $\newL^{e}_{d,k}$ is a generating function of the first kind for a symplectomorphism on $T^*T^*\mathcal{Q}$, $\Phi_{h}$.
            \item For each $u_{k,k+1}$, $\newL^{\mathcal{E},e}_{d,k}$ \rodrigo{acts as} a generating function of the first kind for a diffeomorphism on $T^*T^*\mathcal{Q}$, $\Phi_{h}^{u_{k,k+1}}$. If $u_{k,k+1}$ is locally optimal on the interval $[t_k,t_{k+1}]$, then the diffeomorphism is a symplectomorphism. 
        \end{itemize}
    \end{lemma}
    \sigch{The above allows us now to rewrite \sigch{$\tilde{J}_3^\mathcal{E}$ and  $\tilde{J}_3^\mathcal{E}$, \eqref{exact_disc_definition},} as a function of the discrete curve $y_d$.}
    Assuming that $(y,u)$ \michael{are} optimal on $[0,T]$, and that the $\{y_{k,k+1},u_{k,k+1}\}_{k=0}^{N-1}$ are their restriction over each subinterval reparametrised to $[0,h]$, then, clearly the value\sigch{s} of \sigch{$\tilde{J}_3^\mathcal{E}$ and  $\tilde{J}_3^\mathcal{E}$} coincide, respectively, with that of
    \begin{subequations}
    \begin{align}
            \tilde{J}_{3,d}^\mathcal{E}[y_{d},\{u_{k,k+1}\}_{k=0}^{N-1},\nu] &= K(q_{N},\dot{q}_{N}) + \nu^{\top} \phi(q_0,\dot q_0)+ \kappa_{N}^\top \dot{q}_{N} - \kappa_{0}^\top \dot{q}_{0} - \!\sum_{k=0}^{N-1} \newL_{d}^{\mathcal{E},e}(y_k, y_{k+1}, u_{k,k+1}, h)\label{eq:augmented_SODE_exact_CD_obj}\\
        \tilde{J}_{3,d}[y_d,\nu] &= K(q_{N},\dot{q}_{N}) + \nu^{\top}\phi(q_0,\dot q_0) + \kappa_{N}^\top \dot{q}_{N} - \kappa_{0}^\top \dot{q}_{0} - \!\sum_{k=0}^{N-1} \newL_{d}^{e}(y_k, y_{k+1},h).\label{eq:augmented_SODE_exact_CI_obj}
    \end{align}
    \label{exact_SODE_Objectives_definition}%
    \end{subequations}
    Here, the boundary velocities $\dot{q}_0$ and $\dot{q}_N$ are defined by \eqref{eq:discrete_velocities}. 
    %
    
    Numerical schemes can be obtained from the\rodrigo{se} augmented objective \rodrigo{functions as follows.}
    \rodrigo{First, one can} 
    approximate
    the exact discrete control Lagrangians $\newL_{d,k}^\mathcal{E}\approx \newL_{d,k}^{\mathcal{E},e}$ and $ \newL_{d,k}\approx \newL_{d,k}^{e}$ in each time-interval. Note that since $\newL^{\mathcal{E},e}_{d,k}$ is a continuous functional dependent on $u_{k,k+1}$, an approximation of this object will involve some finite-dimensional parametrisation of this control curve. 
    We will assume that the explicit dependence on $u_{k,k+1}$ is substituted by corresponding parameters $\left\{ U_k^i \in \mathcal{A}_i\right\}_{i = 1}^{s}$ where \rodrigo{the parameter spaces} $\mathcal{A}_i$ \rodrigo{are defined by the particular 
    choice of approximation}. 

    \rodrigo{Second, one inserts the previous approximations into \eqref{exact_SODE_Objectives_definition} and computes their associated discrete necessary conditions for optimality}. 
    \michael{\rodrigo{These} 
    are constituted by the initial state constraint, transversality, discrete state-adjoint equations in form of discrete Euler-Lagrange equations}
    \rodrigo{
    \begin{subequations}
    \begin{align}
        D_2 \newL_{d}^{\mathcal{E}}(y_{k-1},y_{k},\left\{U_k^i\right\}_i) + D_{1} \newL_{d}^{\mathcal{E}}(y_{k},y_{k+1},\left\{U_k^i\right\}_i) &= 0, && k=1,\dots, N-1 \\
        D_2 \newL_{d}(y_{k-1},y_{k}) + D_{1} \newL_{d}(y_{k},y_{k+1}) &= 0, && k=1,\dots, N-1
    \end{align}
    \label{eq:discrete_DEL_SODE}%
    \end{subequations}
    for the CD and CI case, respectively,
    as well as discrete stationarity conditions in the CD case,
    \begin{align*}
        \partial_{U_k^i} \newL_{d}^{\mathcal{E}}(y_{k},y_{k+1},\left\{U_k^i\right\}_i) = 0, && i=1,\dots,s.
    \end{align*}}%
    \rodrigo{If we approximate the exact discrete control Lagrangians consistently, meaning \michaelz{that, under variational error analysis, the discrete control Lagrangians approximate the\rodrigo{ir} exact discrete \rodrigo{counterparts} 
    at least to first order}, then the discrete necessary conditions for optimality derived from $\newL_{d,k}^\mathcal{E}$ and $\newL_{d,k}$ will also be consistent with the OCP modelled by the exact objects.}
    \rodrigo{\begin{remark}
    \sigch{W}e have tacitly chosen not to show here any explicit dependence of $\newL_{d}^\mathcal{E}$ and $\newL_{d}$ on $h$. This is because in general these objects need not be related to an exact discrete one and can possibly model purely discrete systems. Moreover, once the exact discrete objects \sigch{in \eqref{eq:augmented_SODE_exact_CD_obj} and \eqref{eq:augmented_SODE_exact_CI_obj}} are substituted by these, the resulting discrete augmented cost functions also stand on their own as augmented cost functions for said purely discrete systems. Nevertheless, whenever these objects are assumed to be approximations of the corresponding exact objects, $\newL_{d}^{\mathcal{E},e}$ and $\newL_{d}^e$, there will obviously be a dependence and it will be made explicit where necessary.
\end{remark}}
    \rodrigo{As previously mentioned, a particularly important kind of control parameters will be that of stage controls. These are very useful in computations related to convergence rates. Indeed, denoting by $\mathcal{F}([0,h],\mathcal{N})$ the functional space to which the admissible control curves for the exact discrete CD control Lagrangian $\newL_d^{\mathcal{E},e}$ belong, one can consider a finite dimensional subspace, $\mathcal{F}_d \subset \mathcal{F}$ and constrain admissible control curves to live on it.
    In particular, assuming $\mathcal{F}_d$ is a polynomial space, one can parametrise it using a set of unique ordered coefficients $(c_1,\dots,c_s)$, with each $c_i \in [0,1]$, and its associated Lagrange polynomial basis. Thus, any curve $u_{0,1} \in \mathcal{F}_d$ can be parametrised by a set of stage values $\{U^i \in \mathcal{N}\}_{i=1}^s$, so that $u_{0,1}(c_i h) = U^i$. Consequently, we can define the exact discrete CD control Lagrangian constrained to $\mathcal{F}_d$,
    \begin{equation}
        \newL_{d,\mathcal{F}_d}^{\mathcal{E},e}(y_0,y_1,\left\{U^i\right\}_{i = 1}^s,h) = \left.\newL_{d}^{\mathcal{E},e}(y_0,y_1,u_{0,1},h)\right\vert_{u_{0,1} \in \mathcal{F}_d}, \label{eq:exact_CD_constrained}
    \end{equation}
    and defer any convergence consideration to it. With this, checking that a particular discrete CD control Lagrangian $\newL_d^{\mathcal{E}}$ with stage controls is consistent to order $r$ means that one can first check that $ \newL_{d,\mathcal{F}_d}^{\mathcal{E},e}$ is consistent to order $r$ with $\newL_{d}^{\mathcal{E},e}$ and then simply check that $\newL_{d}^{\mathcal{E}}$ is consistent to the same order with $\newL_{d,\mathcal{F}_d}^{\mathcal{E},e}$.}
\michaelz{
\begin{remark}
\rodrigo{In the context of variational integrators, two discrete Lagrangians, $L_d, L'_d: \mathcal{Q} \times \mathcal{Q} \to \mathbb{R}$ are said to be strongly equivalent if they induce the same discrete Hamiltonian flow on $T^*\mathcal{Q}$ \cite{marsden2001discrete}. Not\sigch{e that} in our current context, either $\newL_{d}^\mathcal{E}$ at local optima or $\newL_{d}$ produce discrete Hamiltonian flows on $T^*T^*\mathcal{Q}$. Applying Tulczyjew's isomorphisms \cite{sato2025} one can transform this flow into another on $T^*T\mathcal{Q}$. Locally, this leads to solution curves $(y_d,p_{y,d})$ \sigch{on $T^*T^* \mathcal{Q}$} and $(x_d,\lambda_d)$ \sigch{on $T^*T \mathcal{Q}$} respectively. Thus, according to Definition \ref{def:weak_strong_equivalence}, two strongly equivalent discrete control Lagrangians necessarily provide equivalent methods in the OCP sense.
}
\label{remark:on_equivalence_notions}
\end{remark}
}
    

Structurally, this framework differs from standard approaches in how discretisations \sigch{of OCPs} are \sigch{usually} performed. On the one hand, standard direct approaches require a choice of 
    discretisation of the state \sigch{equations}, while standard indirect approaches require a discretisation of 
    both state and costate \sigch{equations}. 
    Control Lagrangian approaches, on the other hand, require 
    a discretisation of the configuration and velocity costate \sigch{in the variational principle}. From Theorem \ref{thm:adjoint_method}, it follows that choosing a discretisation for the corresponding variables 
    uniquely defines the scheme for the adjoint variables.
    These differences are collated in Table \ref{tab:SODE_OCP}.
\begin{table}[h]
    \centering
    \begin{tabular}{c|c|c|c}
         &  Standard indirect & Standard direct & control Lagrangian\\ 
         \hline
         scheme choice \michael{for}
         & $q,v,\lambda_q,\lambda_v$&$q,v,u$ &$q,\kappa\equiv \lambda_v,(u) $\\
         \hline
         induced scheme \michael{for} &--&$\lambda_q,\lambda_v$&$v\equiv p_\kappa,\lambda_q\equiv -p_q$\\
         \hline
         symplecticity on OCP level &choice& yes& yes\\
    \end{tabular}
    \caption{Differences between the discretisations of the discrete approaches for SODE OCP. 
    }
    \label{tab:SODE_OCP}
\end{table}

\rodrigo{In analogy with the continuous OCP, we can define the concept of algebraic regularity in the discrete setting as follows:}
    \rodrigo{
    \begin{definition}
    \label{def:singular_L}
        We say that
        \begin{itemize}
            \item $\newL_{d,k}^{\mathcal{E},e}$ is algebraically regular if \sigch{$\forall X, Y \in T_{u_{k,k+1}} C^1([0,T],\mathcal{N})$} the bilinear form
            \begin{equation*}
                D_{3,3} \newL_{d}^{\mathcal{E},e}(y_{k},y_{k+1},u_{k,k+1},h)[X,Y] = \int_{0}^h D_{3,3} \newL^{\mathcal{E}}(y_{k,k+1}(t),\dot{y}_{k,k+1}(t),u_{k,k+1}(t)) (X(t), Y(t)) \, dt,
            \end{equation*}
            is non-singular on its domain of definition. 
            \item $\newL_{d,k}^\mathcal{E}$ is algebraically regular if the bilinear form whose associated matrix is the block matrix with blocks
        \begin{equation*}
            \partial_{U_k^j}\partial_{U_k^{\ell}} \newL_{d}^{\mathcal{E}}(y_{k},y_{k+1},\left\{U_k^i\right\}\sigch{_{i=1}^s}), \qquad j, \ell = 1, ..., s
        \end{equation*}
        is regular on its domain of definition.
        \end{itemize}
    \end{definition}
    }
    \rodrigo{This concept is not merely relegated to the discrete Lagrangian approach and extends naturally to standard direct approaches, \sigch{where if $\tilde{J}_\text{dir} := K + \nu^\top \phi + \sum_{k=0}^{N-1}\tilde{J}_{\text{dir},k}$ is the corresponding discrete augmented objective, $\tilde{J}_{\text{dir},k}$ plays a similar role to that of $\newL_{d,k}^\mathcal{E}$, and thus one asks for regularity of $\partial_{U_k^j} \partial_{U_k^\ell}\tilde{J}_{\text{dir},k}$.
    }}
    
    \rodrigo{
    \begin{remark}
        Do note that algebraic regularity of $\newL_{d}^{\mathcal{E},e}$ and $\newL_{d}^\mathcal{E}$ is independent of and complementary to the standard concepts of \emph{regularity} and \emph{hyperregularity} \cite{marsden2001discrete} of a discrete Lagrangian, which of course applies to $\newL_{d}^{\mathcal{E},e}$, $\newL_{d}^\mathcal{E}$, $\newL_{d}^e$ and $\newL_{d}$. In fact, since both $\newL$ and $\newL^{\mathcal{E}}$ are hyperregular \cite{sato2025}, any consistent discretisation of these, $\newL_d(y_0,y_1)$ and $\newL_d^{\mathcal{E}}(y_0,y_1,\{U^j\})$ is automatically hyperregular for sufficiently small $h$ and sufficiently close $y_{0}$ and $y_{1}$.
    \end{remark}
    }
    
    \michael{As a consequence of this definition, for the exact discrete CD control Lagrangian the following Theorem about its algebraic regularity can be stated if the continuous OCP is itself algebraically regular.}
    \rodrigo{\begin{theorem}
    \label{thm:algebraic_reg_exact}
        Assume the continuous OCP \eqref{eq:OCP_SODE} is $C^2$ in the controls and algebraically regular. Then, its exact discrete Lagrangian is also algebraically regular in its domain of definition.
    \end{theorem}
    \begin{proof}
        Let us fix $\mathcal{U}$, $\mathcal{F}([0,h],\mathcal{N})$ and a neighbourhood $\mathcal{I}$ of $0$,
        such that $\newL_d^{\mathcal{E},e}: \mathcal{U} \times \mathcal{F}([0,h],\mathcal{N}) \times \mathcal{I} \to \mathbb{R}$ is well-defined. Let $(y_0,y_1) \in \mathcal{U}$ and assume $\mathcal{I} = [0,h]$. Further, let us assume for simplicity that $\mathcal{F} = C^1$ and $u_{k,k+1} \in \mathcal{C}^1([0,h],\mathcal{N})$.\\
        In order to prove non-singularity of the bilinear form $D_{3,3} \newL_d^{\mathcal{E},e}$, we need to show that the induced maps
        \begin{equation*}
            \begin{array}{rcccc}
                 \flat_1^u, \flat_2^u &: &T_{u_{k,k+1}} C^1([0,T],\mathcal{N}) &\to &T_{u_{k,k+1}}' C^1([0,T],\mathcal{N})\\
                & & X &\mapsto &\flat_1(X) = D_{3,3} \newL_d^{\mathcal{E},e}(y_{k},y_{k+1},u_{k,k+1},h)[X,\cdot]\\
                & & Y &\mapsto &\flat_2(Y) = D_{3,3} \newL_d^{\mathcal{E},e}(y_{k},y_{k+1},u_{k,k+1},h)[\cdot,Y]
            \end{array}
        \end{equation*}
        are isomorphisms. Here $T_{u_{k,k+1}}' C^1([0,T],\mathcal{N})$ denotes the continuous dual of $T_{u_{k,k+1}} C^1([0,T],\mathcal{N})$. Since $C^1([0,T],\mathcal{N}) \subset L^p([0,T],\mathcal{N})$, we can assume $T_{u_{k,k+1}} C^1([0,T],\mathcal{N}) \cong L^p([0,T],\mathcal{N})$ for some $2 \leq p < \infty$. By the Riesz representation theorem we can identify $T'_{u_{k,k+1}} C^1([0,T],\mathcal{N})$ with $L^q([0,T],\mathcal{N}^*)$ with $1/q + 1/p = 1$. Further, we may assume for simplicity $p = q = 2$. Moreover, due to the symmetry of $D_{3,3} \newL^{\mathcal{E}}$, we can identify $\flat_1^u = \flat_2^u =: \flat^u$.
        Let us denote the Hilbert-Riesz's isomorphism $\Psi: L^2([0,T],\mathcal{N}^*) \to (L^2([0,T],\mathcal{N}))'$, $\Psi(f)(g) = \left\langle f, g\right\rangle_{L^2([0,T],\mathcal{N})}= \int_{0}^T \left\langle f(t), g(t)\right\rangle_{\mathcal{N}} \mathrm{d}t$, $\forall g \in L^2([0,T],\mathcal{N})$. Then, we have that
        \begin{align*}
            \flat^u(X)(Y) &= \int_0^h D_{3,3} \newL^{\mathcal{E}}(y_{k,k+1}(t),\dot{y}_{k,k+1}(t),u_{k,k+1}(t)) \, (X(t),Y(t)) \, dt\\
            &= \int_0^h \left\langle D_{3,3} \newL^{\mathcal{E}}(y_{k,k+1}(t),\dot{y}_{k,k+1}(t),u_{k,k+1}(t)) \, X(t),\, Y(t) \right\rangle_{\mathcal{N}} \, dt\\
            &= \Psi(D_{3,3} \newL^{\mathcal{E}} X)(Y) ,\quad \forall Y \in L^2([0,T],\mathcal{N}).
        \end{align*}
        In the second line $D_{3,3}\newL^{\mathcal{E}}$ is understood as the matrix associated to a map $\mathcal{N} \to \mathcal{N}^*$. Since this matrix is regular, the map is a linear isomorphism. Thus, $\flat^u$ is the composition of isomorphisms and is, therefore, itself an isomorphism.
    \end{proof}}
    \rodrigo{This algebraic regularity carries over, to a certain extent, to its approximations.
    \begin{theorem}
        \label{thm:algebraic_reg_approx}
        Any discrete CD control Lagrangian parametrised by stage controls, $\newL_{d,k}^\mathcal{E}: T^*\mathcal{Q} \times T^*\mathcal{Q} \times \mathcal{N}^s \times \mathbb{R} \to \mathbb{R}$, with distinct associated coefficients $\{c_i\}_{i = 1}^s$ and $s \geq 1$, consistent with an algebraically regular $\newL_d^{\mathcal{E},e}$ is itself algebraically regular in some neighbourhood of the diagonal of $T^*\mathcal{Q} \times T^*\mathcal{Q}$ and a neighbourhood of $h = 0$.
    \end{theorem}
    \begin{proof}
        Consistency together stage control parametrisation allow us to state that $\newL_{d}^{\mathcal{E}} = \newL_{d,\mathcal{F}_d}^{\mathcal{E},e} + \mathcal{O}(h^2)$ as defined in \eqref{eq:exact_CD_constrained}. From this, a simple estimate using numerical quadrature shows that 
        \begin{equation*}
            \lim_{h \to 0} \frac{1}{h}\partial_{U^j}\newL_d^{\mathcal{E}}(y_{0,1}(0),y_{0,1}(h),\{U^i = u_{0,1}(c_i h)\},h) \propto D_3 \newL^{\mathcal{E}}(y_0,0,u_0),
        \end{equation*}
        where $(y_{0,1},u_{0,1})$ are curves satisfying \eqref{cont_costate} and \eqref{cont_state} 
        as in the definition of $\newL_d^{\mathcal{E},e}$.
        Thus, by the algebraic regularity of $\newL^{\mathcal{E}}$ sufficient for the algebraic regularity of $\newL_{d}^{\mathcal{E},e}$, the matrix
        \begin{equation*}
            \lim_{h\to 0} \frac{1}{h}\partial_{U^i} \partial_{U^j}\newL_d^{\mathcal{E}}(y_{0,1}(0),y_{0,1}(h),\{U^i = u_{0,1}(c_i h)\},h), \quad i, j = 1,\dots,s,
        \end{equation*}
        is regular. 
        The result follows from continuity.
    \end{proof}
    \sigch{Even if the control discretisation is parametrised differently, it follows trivially that:}
    \begin{corollary}
        Any consistent discrete CD control Lagrangian whose control parameters can be mapped bijectively to stage controls is algebraically regular.
    \end{corollary}
    }
    
    \michaelz{\michael{While \rodrigo{$\newL_d^{\mathcal{E},e}$ and $\newL_d^{\mathcal{E}}$} 
    are equivalent 
    to 
    each other by construction, \rodrigo{\emph{a priori}} this \rodrigo{need} 
    not follow for their approximations.}} \rodrigo{However, below we offer some results on equivalence in the approximate case.} 
\michael{\begin{proposition}[\sigch{From CD to CI}]
    For every \rodrigo{algebraically regular} discrete CD control Lagrangian $\newL_{d}^\mathcal{E}(y_0,y_{1},\{U^i\}\sigch{_{i=1}^s})$ 
    there always exists an equivalent discrete CI control Lagrangian $\newL_{d}(y_0,y_{1})$.
\label{prop:equivalence_CD_CI}
\end{proposition}}
\begin{proof}
    \rodrigo{Consider} 
    \michaelz{
    the following function} 
    \begin{align*}
        S(y_0,y_{1}) &:= \newL_{d}^\mathcal{E}(y_0,y_{1},\{U^i\}_{\michael{i=1}}^{\michael{s}})\\
        \text{subject to}& \quad \partial_{U^{\michael{j}}} \newL_{d}^\mathcal{E}(y_0,y_{1},\{U^i\}_{\michael{i=1}}^{\michael{s}})=0\qquad \forall \michael{j}\sigch{=1,\dots,s}.
    \end{align*}
    \rodrigo{Algebraic regularity ensures the uniqueness of solutions $U^i = \hat{U}^i(y_{0},y_{1})$ obtained from the discrete stationarity condition, showing that this function is well-defined.}
    \michaelz{\rodrigo{$S$ can be thought of as} 
    a generating function of the first kind for \rodrigo{a symplectomorphism} 
    on $T^*T^*\mathcal{Q}$, thus, one may interpret it as a discrete CI control Lagrangian and write $\newL_d = S$. 
    \rodrigo{Similarly to Lemma~\ref{lem:discrete_CD_CI_Lag_as_gen_fun}, i}t follows \rodrigo{by construction that}, at \rodrigo{local optima}, $\newL_d^{\mathcal{E}}$ and $\tilde{\mathcal{L}}_d$ possess the same Hamiltonian flows \rodrigo{since, for $j = 1, 2$,} 
    \begin{align*}
        D_j \tilde{\mathcal{L}}_d(y_k,y_{k+1}) &= D_{j}\newL_{d}^\mathcal{E}(y_k, y_{k+1},\{\hat{U}_k^i\}_{i=1}^s) + \michael{\sum_{n=1}^s}\partial_{U_k^{\michael{n}}}\newL_{d}^\mathcal{E}(y_k, y_{k+1},\{\hat{U}_k^i\}_{i=1}^s) \, D_{j} \hat{U}_k^{\michael{n}}\\
        &=D_{j}\newL_{d}^\mathcal{E}(y_k, y_{k+1},\{\hat{U}_k^i\}_{i=1}^s).\qedhere
    \end{align*}
    }
\end{proof}

\michaelz{\rodrigo{Thus, stationarity of} 
any algebraically regular discrete CD control Lagrangian 
\rodrigo{provides control parameters} $\{U_k^i\}_{i=1}^s$ as functions of $y_k, y_{k+1}$\rodrigo{. Substituting these back we obtain} 
a discrete CI control Lagrangian.} 

\michaelz{\michael{Conversely,} while every algebraically regular discrete CD control Lagrangian possesses an equivalent CI one, it is also the case that every discrete CI control Lagrangian possesses an equivalent algebraically regular discrete CD control Lagrangian.} \rodrigo{In order to show this, let us first state and prove the following general result:
\begin{lemma}
    \label{lem:f_as_extremal}
    For every $f: X \subseteq \mathbb{R}^n \to \mathbb{R}$ there exist $g: X \times \Theta \to \mathbb{R}$ with $\Theta \subseteq \mathbb{R}^m$ such that:
    \begin{enumerate}
        \item \label{itm:f_as_extremal_reg} $D_{22} \, g(x,\theta)$ regular $\forall x \in X$, $\forall \theta \in \Theta$,
        \item \label{itm:f_as_extremal_stationarity} $f(x) = g(x,\hat{\theta}(x))$, where $\hat{\theta}: X \to \Theta$ such that
        $D_2 \,g(x,\hat{\theta}(x)) = 0$.
    \end{enumerate}
    Moreover, if a function $\hat{\theta}$ is prescribed, it is always possible to find a $g$ such that the previous conditions are fulfilled. 
\end{lemma}
\begin{proof}
    Let
    \begin{equation*}
        g(x,\theta) = f(x) + \tilde{g}(x)(\theta,\theta)
    \end{equation*}
    with $\tilde{g}(x): \Theta \times \Theta \mapsto \mathbb{R}$ a definite bilinear form for all $x$.
    Then \ref{itm:f_as_extremal_reg} is trivially satisfied. With it, it is clear that
    \begin{equation*}
        D_2 \,g(x,\theta) = \tilde{g}(x) \,\theta = 0,
    \end{equation*}
    admits the unique solution $\hat{\theta}(x) = 0$ and thus, \ref{itm:f_as_extremal_stationarity} is satisfied. To prove the last point, we can trivially modify our construction to
    \begin{equation*}
        g(x,\theta) = f(x) + \tilde{g}(x)(\theta - \hat{\theta}(x),\theta-\hat{\theta}(x)),
    \end{equation*}
    so that
    \begin{equation*}
        D_2 \,g(x,\theta) = \tilde{g}(x) (\theta - \hat{\theta}(x)) = 0.\qedhere
    \end{equation*}
\end{proof}
Using this, we can prove the following
\begin{proposition}[\sigch{From CI to CD}]
    \label{prop:CI_from_CD}
    \sigch{Every discrete CI control Lagrangian admits an infinite number of equivalent algebraically regular CD control Lagrangians.}
\end{proposition}
\begin{proof}
    This results from applying Lemma \ref{lem:f_as_extremal} to $f = \newL_d$ and $g = \newL_d^{\mathcal{E}}$, with $x = (y_0,y_1)$ and $\theta = (U^1,\dots,U^s)$. \sigch{The free choice of the bilinear form $\tilde{g}$ and number of parameters $\{U^1,\dots, U^s\}$ \rodrigo{shows the non-uniqueness of $\newL_d^{\mathcal{E}}$}. 
    }
\end{proof}
}
\rodrigo{The previous result only tells us that every discrete CI control Lagrangian admits an algebraically regular discrete CD control Lagrangian. However, this latter one may have little to do with $\newL_d^{\mathcal{E},e}$. We can actually do better.
\begin{theorem}[\sigch{From consistent CI to CD}]
    Every discrete CI control Lagrangian $\newL_d$ consistent to order $r$ with $\newL_d^{e}$ admits an equivalent algebraically regular discrete CD control Lagrangian $\newL_d^{\mathcal{E}}$, also consistent to order $r$ with $\newL_d^{\mathcal{E},e}$.
\end{theorem}
\begin{proof}
    Consider any discrete CD control Lagrangian $\newL_d^{\mathcal{E},\mathrm{aux}}$, parametrised with stage controls for simplicity, that is consistent to order $r$ with $\newL_d^{\mathcal{E},e}$. Then, by definition
    \begin{equation*}
        \newL_d^{\mathcal{E},\mathrm{aux}}(y_{0,1}(0),y_{0,1}(h),\left\{U^i = u_{0,1}(c_i h)\right\},h) = \newL_d^{\mathcal{E},e}(y_{0,1}(0),y_{0,1}(h),u_{0,1},h) + \mathcal{O}(h^{r+1}).
    \end{equation*}
    Moreover, by Theorem~\ref{thm:algebraic_reg_approx}, we know that it is algebraically regular at least on some subdomain, to which we can restrict. Since consistency to order $r$ holds for any control, in particular, it must hold for the solution of the exact stationarity condition, $\hat{u}(y_{0,1},\dot{y}_{0,1})$, so
    \begin{equation}
        \newL_d^{\mathcal{E},\mathrm{aux}}(y_{0,1}(0),y_{0,1}(h),\left\{U^i = \hat{u}(y_{0,1}(c_i h),\dot{y}_{0,1}(c_i h)) \right\},h) = \newL_d^{e}(y_{0,1}(0),y_{0,1}(h),h) + \mathcal{O}(h^{r+1}).
        \label{eq:r_consistency_CD_aux}
    \end{equation}
    Consider its equivalent discrete CI control Lagrangian, $\newL_d^{\mathrm{aux}}$, defined as in the proof of Proposition \ref{prop:equivalence_CD_CI}. Then, it must be true that
    \begin{equation}
        \newL_d^{\mathrm{aux}} = \newL_d + \mathcal{O}(h^{r+1}).
        \label{eq:r_consistency_CI_aux}
    \end{equation}
    Thus, the discrete CD control Lagrangian
    \begin{equation*}
        \newL_d^{\mathcal{E}} = (\newL_d - \newL_d^{\mathrm{aux}}) + \newL_d^{\mathcal{E},\mathrm{aux}}
    \end{equation*}
    proves the theorem. Indeed, from Eqs.~\eqref{eq:r_consistency_CD_aux} and \eqref{eq:r_consistency_CI_aux}, $\newL_d^{\mathcal{E}}$ is also consistent to order $r$, and its 
    stationarity condition coincides 
    with that of $\newL_d^{\mathcal{E},\mathrm{aux}}$, leading to $\newL_d^{\mathcal{E}}(y_0,y_1,\{\hat{U}^j\},h) = \newL_d(y_0,y_1,h)$. 
    Further modifications to $\newL_d^{\mathcal{E}}$ similar to those of Proposition \ref{prop:CI_from_CD} may also be applied so long as the bilinear forms attached are $\mathcal{O}(h^{r+1})$.
\end{proof}
}

\michael{From the above, it follows that algebraically regular discrete CD/CI control Lagrangians \sigch{constitute the same class of} numerical problems and can be used in the following to derive the equivalence between direct and indirect approaches.}

\michael{
\begin{remark}
\label{rmk:weak_strong_Lag_OCP_comparison}
\rodrigo{Algebraically singular discrete CD control Lagrangians can also be put into correspondence with discrete CI control Lagrangians after the introduction of additional conditions to fix the controls. However, we have shown that the latter always admit an algebraically regular one. \sigch{Thus, we will disregard the algebraically singular case, and use the following assumption}.
}
\end{remark}
\sigch{\begin{assumption}
    The considered discrete CD control Lagrangians are algebraically regular.
\end{assumption}}
}
    \rodrigo{The next result}
    will be important when constructing direct approaches using the discrete control Lagrangian formalism. 
    \rodrigo{In order to state it we will need the following}
    \begin{definition}\hphantom{.}
        \begin{itemize}
            \item We denote the discrete Hamiltonian map on $T^*T^*\mathcal{Q}$ induced by $\newL^{\mathcal{E}}_{d,k}$ for fixed values of the control parameters $\left\{ U_k^i \in \mathcal{A}\michael{_i}\right\}_{i = 1}^{s}$, as $\tilde{F}_{\newL_d^{\mathcal{E}}}^{\{U_k^i\}} : T^*T^*\mathcal{Q} \to T^*T^*\mathcal{Q}$.
            \item Using Tulczyjew's diffeomorphisms $\alpha: TT^*\mathcal{Q} \to T^*T\mathcal{Q}$ and $\beta: TT^*\mathcal{Q} \to T^*T^*\mathcal{Q}$ \cite{sato2025}, we can \rodrigo{define}
            the discrete Hamiltonian map $F_{\newL_d^{\mathcal{E}}}^{\{U_k^i\}} = \alpha \circ \beta^{-1} \circ \tilde{F}_{\newL_d^{\mathcal{E}}}^{\{U_k^i\}} \michael{\circ\beta \circ \alpha^{-1}} : T^*T\mathcal{Q} \to T^*T\mathcal{Q}$.
        \end{itemize}
    \end{definition}
    \begin{lemma}
        \label{lem:newL_bundle_morphism}
        Assume $\newL_{d,k}^{\mathcal{E}}$ is regular for the fixed set of parameters $\{U_k^i\}$. Then, there exists $\varphi_{\newL_d^{\mathcal{E}}}^{\{U_k^i\}}: T\mathcal{Q} \to T\mathcal{Q}$ such that $(F_{\newL_d^{\mathcal{E}}}^{\{U_k^i\}},\varphi_{\newL_d^{\mathcal{E}}}^{\{U_k^i\}})$ is a bundle morphism, i.e.~$\varphi_{\newL_d^{\mathcal{E}}}^{\{U_k^i\}} \circ \pi_{T\mathcal{Q}} = \pi_{T\mathcal{Q}} \circ F_{\newL_d^{\mathcal{E}}}^{\{U_k^i\}}$, if and only if $\newL_{d,k}^{\mathcal{E}}$ is linear w.r.t.~the fibres \rodrigo{over $\pi_{\mathcal{Q}}(y_k)$ and $\pi_{\mathcal{Q}}(y_{k+1})$} in vector bundle coordinates\rodrigo{, i.e. $\kappa_{k}$ and $\kappa_{k+1}$}.
    \end{lemma}
    \begin{proof}
        \rodrigo{First, let us discuss the invariance with respect to vector bundle coordinates.} Given the vector bundle structure of $T^*\mathcal{Q}$, it always admits vector bundle coordinates, i.e.~coordinates linear in the fibres. Note that if $(q^i,\kappa_{i})$ and $(\hat{q}^i,\hat{\kappa}_i)$ are any pair of such coordinates \rodrigo{on an overlapping patch}, then $\hat{\kappa}_i = A(q)_{i}^j\, \kappa_j$ with $A(q)$ a base-point dependent matrix. Obviously if a function is linear in $\kappa$, so is it w.r.t.~$\hat{\kappa}$. \rodrigo{Note, that if $A(q)_i^j \neq \delta_i^j$, this amounts to a change of pairing between vectors and covectors, namely $\left\langle \kappa,v\right\rangle_{\mathcal{Q}} = \kappa_i v^i = (A(q)^{-1})_i^j \tilde{\kappa}_j v^i =: \left\langle\!\left\langle \tilde{\kappa},v\right\rangle\!\right\rangle$. This modifies the relation \eqref{Legendre_trafo} with $p_{\tilde{\kappa}}^i = (A(q)^{-1})_j^i v^j$ and consequently \eqref{eq:discrete_velocities}}. Thus, let us assume we work in such vector bundle coordinate system.\\ 
        \rodrigo{Let us now prove the reverse implication. Consider the system of equations}
        \begin{align*}
            p_{\kappa,k}\rodrigo{(q_k,v_k)}^{\michael{\top}} &= - D_2 \newL_{d}^{\mathcal{E}}(q_{k},\kappa_{k},q_{k+1},\kappa_{k+1},\{U_k^i\},h),\\
            p_{\kappa,k+1}\rodrigo{(q_{k+1},v_{k+1})}^{\michael{\top}} &= \hphantom{-}D_4 \newL_{d}^{\mathcal{E}}(q_{k},\kappa_{k},q_{k+1},\kappa_{k+1},\{U_k^i\},h),
        \end{align*}
        \rodrigo{that define $(q_{k+1}, v_{k+1})$ implicitly.}
        Clearly, if $\newL_{d,k}^{\mathcal{E}}$ is linear in $\kappa_{k}$ and $\kappa_{k+1}$, then, any solution of the system cannot depend on these variables. Moreover, since $\newL_{d,k}^{\mathcal{E}}$ is regular, a solution of the system in terms of $x_k = (q_k,v_{k})$ and fixed control parameters must exist.\\
        \rodrigo{Now, to prove the direct implication,} let us write such a solution $\varphi_{\newL_d^{\mathcal{E}}}^{\{U_k^i\}}(x_k) = x_{k+1}$ as
        \begin{align*}
            q_{k+1} &= q_{k+1}(q_{k},v_{k},\{U_k^i\},h),\\
            v_{k+1} &= v_{k+1}(q_{k},v_{k},\{U_k^i\},h).
        \end{align*}
        Substituting 
        we obtain
        \begin{align*}
            \rodrigo{p_{\kappa,k}(q_k,v_{k})}^{\michael{\top}} &= - D_2 \newL_{d}^{\mathcal{E}}(q_{k},\kappa_{k},q_{k+1}(q_{k},v_{k},\{U_k^i\},h),\kappa_{k+1},\{U_k^i\},h),\\
            \rodrigo{p_{\kappa,k+1}(q_{k+1}(q_{k},v_{k},\{U_k^i\},h),v_{k+1}(q_{k},v_{k},\{U_k^i\},h))}^{\michael{\top}} &= \hphantom{-}D_4 \newL_{d}^{\mathcal{E}}(q_{k},\kappa_{k},q_{k+1}(q_{k},v_{k},\{U_k^i\},h),\kappa_{k+1},\{U_k^i\},h).
        \end{align*}
        It follows that this system \rodrigo{can be satisfied} 
        only if
        \begin{equation*}
            0 = \partial_{\kappa_k} \partial_{\kappa_k} \newL_{d}^{\mathcal{E}}, \qquad 0 = \partial_{\kappa_{k+1}} \partial_{\kappa_k} \newL_{d}^{\mathcal{E}} = \partial_{\kappa_{k}} \partial_{\kappa_{k+1}} \newL_{d}^{\mathcal{E}}, \qquad
            0 = \partial_{\kappa_{k+1}} \partial_{\kappa_{k+1}} \newL_{d}^{\mathcal{E}}. \qedhere
        \end{equation*}
    \end{proof}

    \michael{In the following, this bundle morphism property for the discrete CD control Lagrangian will be used in particular for Corollary \ref{cor:direct_construction_SODE}. }
    
\subsubsection{Equivalence between standard indirect approaches and discrete CI control Lagrangians}
\label{sec:indirect_SODE}
From Definition \ref{Standard_definition}  of the standard approaches, it should become apparent that discrete CI control Lagrangians, $\newL_{d,k}^e$, are connected to \rodrigo{standard} indirect approaches. This is indeed the case, as the necessary optimality conditions obtained from approximations of the exact discrete CI control Lagrangians can be reinterpreted as a symplectic indirect approach. If an indirect approach is symplectic, then it has an associated generating function, which in our SODE context means that there exists a family of equivalent discrete CI control Lagrangians \rodrigo{playing the role of said generating function.} 
In the following, we work in the opposite direction to prove this. 
\begin{proposition}[Standard indirect approach for SODE OCPs]
\label{equiv_indirect_CI_control_L_proposition}
    Given a consistent approximation of the exact discrete CI control Lagrangian for the OCP \eqref{eq:OCP_SODE}, there exists \michael{an} equivalent indirect approach.
\end{proposition}
\begin{proof}
    We prove this 
    by constructing the corresponding equivalent indirect approach from 
    $\newL_{d,k}\approx \newL_{d,k}^e$, as follows:
     \begin{enumerate}
           \item  $\newL_{d,k}\sigch{(y_k, y_{k+1})}$ is a generating function,  therefore it holds that for all $k = 0,...,N-1$,
            \begin{equation}
                  d\newL_{d,k} = \underbrace{\frac{\partial \newL_{d,k}}{\partial y_k}}_{\sigch{=}-p_{y,k}} dy_k +  \underbrace{\frac{\partial \newL_{d,k}}{\partial y_{k+1}}}_{\sigch{=}p_{y,k+1}} dy_{k+1},
                  \label{eq:gen_func_differential}
            \end{equation}
            inducing a discrete Hamiltonian flow, $(y_k,p_{y,k}) \mapsto (y_{k+1},p_{y,k+1})$, on $T^*T^*\mathcal{Q}$. \sigch{The discrete Euler-Lagrange equations \eqref{eq:discrete_DEL_SODE} can then be interpreted as the necessary optimality conditions being a matching of these momenta between two adjacent time-intervals on $T^*T^* \mathcal{Q}$}.
    \item \sigch{Rewriting the eqs.~obtained from \eqref{eq:gen_func_differential}} in terms of the variables $q,v,\lambda_q,\lambda_v$ using \eqref{momenta_relation} yield\sigch{s}
     \begin{equation}
        \lambda_{q,k} =   \left.\frac{\partial \newL_{d,k}}{\partial q_k}\right|_{\kappa=\lambda_v},\quad
        \sigch{-}\lambda_{q,k+1} =  \left. \frac{\partial \newL_{d,k}}{\partial q_{k+1}}\right|_{\kappa=\lambda_v},\quad
          -v_{k} =  \left. \frac{\partial \newL_{d,k}}{\partial \kappa_k}\right|_{\kappa=\lambda_v},\quad
        v_{k+1} =   \left.\frac{\partial \newL_{d,k}}{\partial \kappa_{k+1}}\right|_{\kappa=\lambda_v}.
    \label{indirectTrafoMomenta}
    \end{equation}
    \sigch{As is the case for standard discrete Lagrangians (\cite{marsden2001discrete}),} these equations \sigch{correspond to} a 
    discretisation of the state-adjoint equations, (\ref{eq:OCP_SODE_dynamics_q}-\ref{eq:OCP_SODE_dynamics_v}) and (\ref{eq:PMP_adjoint_dyn_SODE_lq}-\ref{eq:PMP_adjoint_dyn_SODE_lv}), inducing a discrete Hamiltonian flow on $T^*T\mathcal{Q}$ \sigch{from $t_k$ to $t_{k+1}$}. \sigch{Different linear combinations of \eqref{indirectTrafoMomenta} allows to reformulate them into a more standard form of finite differences, e.g. $\Delta v_k = \partial \newL_{d,k}/\partial \lambda_{v,k} + \partial \newL_{d,k}/\partial \lambda_{v,k+1} $ for the discretisation of \eqref{eq:OCP_SODE_dynamics_v}, $\dot v = f(q,v,u)$.} 
    \item 
    \michael{The boundary conditions obtained variationally from $\tilde{J}_{3,d}$ with the approximate control Lagrangian $\newL_{d,k}$ further yield the transversality conditions. The $\kappa_0$, $\kappa_N$ \michael{derivatives} vanish, due to $\partial_{\kappa_N} \tilde{J}_{3,d}= \dot{q}_N - \partial_{\kappa_N} \newL_{d,k} = 0$ and analogously for $\kappa_0$. As such, $\kappa_0$, $\kappa_N$ are not \rodrigo{directly obtained as part of the solution of the discrete system of necessary conditions. Instead, these are obtained by applying a CMP on $T\mathcal{Q}$, namely from variation w.r.t.~$v_0$, $v_N$, leading to}
    $D_2 K(q_N,v_N) = -\lambda_{v,N}^\top = -\kappa_N^{\top}$ and $\nu^\top D_2 \phi(q_0,v_0) = \lambda_{v,0}^\top = \kappa_{0}^{\top}$. 
    Variation w.r.t.~$q_0$, $q_N$ 
    yield the conditions $D_1 K(q_N,v_N)=-\lambda_{q,N}^\top$ and $\nu^\top D_1 \phi(q_0,v_0) = \lambda_{q,0}^\top$.}
    In conjunction with the initial constraint $\phi(q(0),\dot q(0))$ \michael{obtained from the $\nu$ variation, Eqs.~\eqref{indirectTrafoMomenta}}
    completely define a standard indirect approach for the approximation of Eqs.~\sigch{\eqref{eq:OCP_SODE_dynamics_q},\eqref{eq:OCP_SODE_dynamics_v} and} \eqref{PMP_SODE} \michael{from a given consistent $\newL_{d,k}$}.  
    \qedhere
        \end{enumerate}
\end{proof}
\begin{remark}
    \michaelz{Analogously to the notion of strong equivalence from \cite{marsden2001discrete},} any \michael{two} equivalent discrete CI control Lagrangians provide the same Hamiltonian flow on \michael{$T^*T\mathcal{Q}$}.
    Consequently\sigch{,} the resulting indirect approach is uniquely defined up to such a family of equivalent discrete control Lagrangians.
\end{remark}
An immediate consequence of this relation between the discrete CI control Lagrangians and indirect approaches is given by the following
\begin{theorem}
\label{indirect_symplectic_definition_theorem}
    The class of variational integrators derived from all consistent approximations of the exact discrete CI control Lagrangian defines the class of symplectic indirect approaches preserving the symplectic form $\omega_{T^*T\mathcal{Q}}$ of the state-adjoint flow. 
\end{theorem}
\begin{proof}
    By virtue of Poincare's lemma \sigch{(\cite{hairergeometric,leok2011variational,marsden2001discrete})}, the class of variational integrators is equivalent to the class of symplectic integrators on cotangent bundles.
    Thus, the variational integrators derived from the CI control Lagrangian framework are equivalent to the class of symplectic integrators and consequently from Proposition \ref{equiv_indirect_CI_control_L_proposition} it follows that the class of symplectic indirect approaches is defined by the discrete CI control Lagrangians.
\end{proof}
     \michael{Examples for the indirect approach using}  discretisations in the form of a family of $s$-stage \rodrigo{RK}
     schemes \michaelz{\sigch{and in particular the midpoint rule}} are shown in Section \ref{sec:example}.
    
    \subsubsection{Equivalence between standard direct and discrete CD control Lagrangians}
\michael{We now focus on} the construction of standard direct approaches. Since they depend explicitly on a control approximation, the CD control Lagrangian $\newL_d^{\mathcal{E},e}$ may be used to construct them.
While Proposition \ref{equiv_indirect_CI_control_L_proposition} \rodrigo{proves} 
that all consistent discrete CI control Lagrangians possess an equivalent symplectic indirect approach, this general relation does not hold between \emph{standard} direct approaches and consistent discrete CD control Lagrangians. This is \rodrigo{mainly} due to the fact, that the \rodrigo{latter, being} 
approximations of the exact discrete CD control Lagrangian \eqref{exact_disc_CD_SODE_Lagrangian_definition}{, codify the augmented objective in full generality while the former restricts us to a very particular form of augmented objective. As a consequence, discrete CD control Lagrangians} 
allow for the definition of the full class of symplectic integrators of the OCP\rodrigo{, while standard approaches only cover part of it}. 
In what follows, we show \rodrigo{this} 
by \michael{proving that 
standard direct approaches} provide equivalent methods to a subset of those generated by discrete CD control Lagrangians.

To prove this, it is \michael{more advantageous} to work with approximations of the generalised exact discrete control Lagrangian $\newL_{d,k}^{\mathcal{E},\psi}\approx \newL_{d,k}^{\mathcal{E},\psi,e}$ which utilises $\newL^{\mathcal{E},\psi}$ in \eqref{eq:abnormal_control_L}. All results then follow for the discrete control Lagrangians by virtue of $\newL_{d,k}^{\mathcal{E}}=\left.\newL_{d,k}^{\mathcal{E},\psi}\right|_{\psi = -1}$.
\sigch{Intuitively, the goal is to extract the discrete state equations and cost function from the discrete CD control Lagrangian, defining a direct approach. This can be straightforwardly accomplished by taking derivatives of $\newL_{d,k}^{\mathcal{E},\psi}$ w.r.t.\ $\psi,\kappa_k,\kappa_{k+1}$. However, doing so will only result in a standard direct approach iff a certain subset of discrete CD control Lagrangians is considered. For that purpose, we construct another, linearised, discrete CD control Lagrangian from any given one which always produces equivalent standard direct approaches and find the condition for when these Lagrangians coincide.}
\sigch{Therefore,} let us begin with the following
\begin{definition}
\label{def:reconstructibility}
    Given a discrete generalised CD control Lagrangian $\newL_{d,k}^{\mathcal{E},\psi}$, we define its \emph{costate linearisation} as
    \begin{equation}
        \newL_{d,k}^{\mathcal{E},\psi,\star} := \psi \, \left[\partial_{\psi} \newL_{d,k}^{\mathcal{E},\psi}\right]_{\substack{\psi = 0\\ \kappa_{k} = 0\\ \kappa_{k+1} = 0}} + \kappa_{k+1}^\top \left[\partial_{\kappa_{k+1}}\newL_{d,k}^{\mathcal{E},\psi}\right]_{\substack{\psi = 0\\ \kappa_{k} = 0\\ \kappa_{k+1} = 0}} + \kappa_{k}^\top \left[ \partial_{\kappa_k}\newL_{d,k}^{\mathcal{E},\psi}\right]_{\substack{\psi = 0\\ \kappa_{k} = 0\\ \kappa_{k+1} = 0}}.
    \label{def:costate_linearisation}
    \end{equation}
    \michael{Whenever $\newL_{d,k}^{\mathcal{E},\psi}$ and $ \newL_{d,k}^{\mathcal{E},\psi,\star}$ differ only by a function of the time-step, we say \sigch{$\newL_{d,k}^{\mathcal{E},\psi}$} is reconstructible from its costate linearisation \rodrigo{or simply \emph{reconstructible}}.}
\end{definition}

This definition results in the following property for the corresponding exact discrete Lagrangian.
\begin{theorem}
    \label{thm:exact_CD_strongly_rec}
    $\newL_{d,k}^{\mathcal{E},\psi,e}$ \sigch{of \eqref{eq:abnormal_control_L}} is always reconstructible. 
\end{theorem}
\begin{proof}
    \rodrigo{Let $y_{k,k+1} = (q_{k,k+1},\kappa_{k,k+1})$, $C_{k,k+1} = C(q_{k,k_1},\dot{q}_{k,k+1},u_{k,k+1})$ and $f_{k,k+1} = f(q_{k,k_1},\dot{q}_{k,k+1},u_{k,k+1})$. Using integration by parts as in Section \ref{sec:construction_topic_SODE}, one has that
        \begin{align*}
            \newL_{d,k}^{\mathcal{E},\psi,e} &= \int_{0}^h \left[\psi \, C_{k,k+1} + \dot{\kappa}_{k,k+1}^\top \dot{q}_{k,k+1} + \kappa_{k,k+1}^{\top} f_{k,k+1}\right]\,dt \nonumber\\
            &= \int_{0}^h \left[ \psi \, C_{k,k+1} -\kappa_{k,k+1}^{\top} \left( \ddot{q}_{k,k+1} - f_{k,k+1}\right)\right]dt\nonumber + \left[ \kappa_{k,k+1}^\top \dot{q}_{k,k+1} \right]_0^h\\
            &= \int_{0}^h \psi \, C_{k,k+1} \, dt\nonumber + \kappa_{k+1}^\top \, \dot{q}_{k,k+1}(h) - \kappa_{k}^\top \, \dot{q}_{k,k+1}(0),
        \end{align*}
     where in the third line we have used the fact that $\ddot q_{k,k+1} = f_{k,k+1}$ by the definition of the exact discrete CD control Lagrangian and that $\kappa_{k,k+1}(0) = \kappa_k$ and $\kappa_{k,k+1}(h) = \kappa_{k+1}$. Now, since $\psi$, $\kappa_k$, $\kappa_{k+1}$ and $u_{k,k+1}$ are independent parameters and the curve $q_{k,k+1}$ is independent of the first three, it follows immediately that the last line of the previous computation is $\newL_{d,k}^{\mathcal{E},\psi,e,\star}$, proving our claim.}
\end{proof}
Reconstructibility of a consistent discrete CD control Lagrangian yields the following

\begin{theorem}
\label{thm:equiv_reconstruction}
$\newL_{d,k}^{\mathcal{E},\psi}$ and its costate linearisation  $\newL_{d,k}^{\mathcal{E},\psi,\star}$ provide 
equivalent methods in the OCP sense if and only if $\newL_{d,k}^{\mathcal{E},\psi}$ is 
reconstructible.
\end{theorem}
\begin{proof}
    \michael{This is trivially true, since reconstructibility implies that the discrete control Lagrangian and its costate linearisation are equivalent in the discrete Lagrangian sense, and thus\sigch{, following arguments in Remark \ref{remark:on_equivalence_notions}} also in the OCP sense.}
\end{proof}
\michaelz{Note that the 
 costate linearisation \eqref{def:costate_linearisation} always defines a standard direct approach for the discrete minimization problem with cost function
\begin{equation*}
    K(q_N, v_N) + \sum_{k=0}^{N-1} \partial_\psi \newL_{d,k}^{\mathcal{E},\psi,\star}
\end{equation*}
and state equations \sigch{(the latter two in \eqref{indirectTrafoMomenta}),}
\begin{align*}
    v_k &= -\partial_{\kappa_k} \newL_{d,k}^{\mathcal{E},\psi,\star} \\
    v_{k+1} &= \hphantom{-}\partial_{\kappa_{k+1}} \newL_{d,k}^{\mathcal{E},\psi,\star},
\end{align*}
\rodrigo{together with the} initial state constraint $\phi(q_0, v_0) = 0$. The augmented objective of this optimisation problem, or what is commonly referred to in optimisation as ``\emph{Lagrangian function}'', takes the form}

\begin{equation}
    K(q_N, v_N) + \nu \phi(q_0, \michael{v_0}) + \sum_{k=0}^{N-1} \left[ \partial_{\psi} \newL_{d,k}^{\mathcal{E},\psi,\star} + \tau_{k}^{\top}(v_{k+1} - \partial_{\kappa_{k+1}} \newL_{d,k}^{\mathcal{E},\psi,\star}) + \rho_{k}^{\top}(v_k + \partial_{\kappa_k} \newL_{d,k}^{\mathcal{E},\psi,\star})\right].\label{eq:KKTLagrangian_Ld}
\end{equation} 
\michaelz{Using the identifications $\tau_{k-1} = \kappa_{k} =-\rho_{k}$, one finds that this augmented objective \sigch{\eqref{eq:KKTLagrangian_Ld}} is precisely \rodrigo{that of $\newL_{d}^{\mathcal{E},\psi,\star}$ by substitution in} \eqref{eq:augmented_SODE_exact_CD_obj}. 
Indeed, using the telescopic series, we obtain 
\begin{align*}
    &\kappa_N^{\top} v_N - \kappa_0^{\top} v_0 - \sum_{k=0}^{N-1} \left.\newL_{d,k}^{\mathcal{E},\psi,\star} \right\vert_{\psi = -1}\\
    &= \sum_{k = 0}^{N-1} \left[ \kappa_{k+1}^{\top} v_{k+1} - \kappa_{k}^{\top} v_k \right] - \sum_{k=0}^{N-1} \left[\psi\,\left[\partial_{\psi} \newL_{d,k}^{\mathcal{E},\psi}\right]_{\substack{\psi=0\\\kappa_k=0\\\kappa_{k+1}=0}} + \kappa_{k+1}^{\top} \left[\partial_{\kappa_{k+1}} \newL_{d,k}^{\mathcal{E},\psi}\right]_{\substack{\psi=0\\\kappa_k=0\\\kappa_{k+1}=0}} + \kappa_{k}^{\top} \left[\partial_{\kappa_k} \newL_{d,k}^{\mathcal{E},\psi} \right]_{\substack{\psi=0\\\kappa_k=0\\\kappa_{k+1}=0}}\right]_{\psi=-1} \\
    &=  \sum_{k = 0}^{N-1} \left[ \partial_{\psi} \newL_{d,k}^{\mathcal{E},\psi,\star} + \kappa_{k+1}^{\top}(v_{k+1} - \partial_{\kappa_{k+1}} \newL_{d,k}^{\mathcal{E},\psi,\star}) - \kappa_{k}^{\top}(v_k + \partial_{\kappa_k} \newL_{d,k}^{\mathcal{E},\psi,\star}) \right].
\end{align*}
}

From these previous considerations, 
we can formulate the following
\begin{corollary}[Standard direct approach for SODE OCPs]
\label{cor:direct_construction_SODE}
Consider the OCP \eqref{eq:OCP_SODE} and assume $\newL_{d,k}^{\mathcal{E},\psi}$ is reconstructible and \michael{ a consistent approximation of} $\newL_{d,k}^{\mathcal{E},\psi,e}$. Then, $\left.\newL_{d,k}^{\mathcal{E},\psi}\right\vert_{\psi = -1}$ provides an equivalent method for the OCP to the standard direct approach constructed as        
         \begin{subequations}
            \begin{align}
                J_\text{dir}^{\newL^{\mathcal{E}}}[q_d,v_d,\{U_d^i\}_i]&=K(q_N, v_N) + \sum_{k=0}^{N-1} \partial_{\psi} \newL_{d,k}^{\mathcal{E},\psi}(y_{k},y_{k+1},\{U_k^{i}\}_i,h) \label{running_cost_for_dir}\\
                \text{subject to}\quad& v_k = - \partial_{\kappa_k} \newL_{d,k}^{\mathcal{E},\psi}(y_{k},y_{k+1},\{U_k^{i}\}_i,h), && k=0,\dots,N-1 \label{eq:state_eq_for_dir_1} \\
                & v_{k+1} =  \partial_{\kappa_{k+1}} \newL_{d,k}^{\mathcal{E},\psi}(y_{k},y_{k+1},\{U_k^{i}\}_i,h), && k=0,\dots,N-1 \label{eq:state_eq_for_dir_2} \\
                &  \phi(q_0,v_0)=0.
            \end{align}
            \label{eq:direct_from_control_SODE}
            \end{subequations}
           \michael{Moreover, all such standard direct approaches constructed from the family of reconstructible discrete CD control Lagrangians constitute the class of standard direct approaches.}
\end{corollary}
\begin{proof}
  \michael{
  To prove that this construction yields the class of standard direct approaches, it \michaelz{is more straightforward} to construct from any given consistent standard direct approach a reconstructible discrete CD control Lagrangian. 
  \michaelz{\rodrigo{Consider} 
  a standard direct approach 
  \rodrigo{with} discrete cost function 
  $J_\text{dir}= K(q_N,v_N)+\sum_{k=0}^s C_{d,k}(q_k,v_k, \{U_k^i\}_{i=1}^s)$ where within one time-interval $[t_k, t_{k+1}]$ $C_{d,k}$ denotes the discretisation of the running cost integral, subject to the discrete state equations $G_k(q_k,v_k, \{U_k^i\}_{i=1}^s)=0$  and the initial state constraint \eqref{eq:OCP_SODE_initial_cond}; e.g.~for a midpoint evaluation one obtains $C_{d,k} = h C(\overline{q}_k,\overline{v}_k,\{U_k\}_{i=1}^s)$, $G_k= [(\overline{v}_k-\Delta q_k,f(\overline{q}_k,\overline{v}_k,\{U_k\}_{i=1}^s)-\Delta v_k)]$. } 
  Since the class of consistent discrete CD control Lagrangians constitutes the class of symplectic integrators of the state-adjoint flow of the OCP, there always exist discrete control Lagrangians that \rodrigo{generate} 
  a bundle morphism \rodrigo{over} 
  the same discrete state dynamics as \rodrigo{the previous standard direct approach.} 
  Consequently, the state dynamics $G_k=0$ can always be equivalently described by 
  discrete state equations 
  \rodrigo{of the form}
  $v_k = g_1(q_k, q_{k+1},\{U_k^i\}_{i=1}^s), v_{k+1} = g_2(q_k, q_{k+1},\{U_k^i\}_{i=1}^s)$ \rodrigo{for} 
  some functions $g_i$. This allows the cost function to be rewritten solely as a function of the configuration variable\rodrigo{, e.g.
  \begin{equation*}
      C_{d,k}'(q_k,q_{k+1},\{U_k^i\}_{i=1}^s) \equiv C_{d,k}(q_k,v_k(q_k, q_{k+1},\{U_k^i\}_{i=1}^s), \{U_k^i\}_{i=1}^s).
  \end{equation*}
  } 
   Thus one can construct the discrete control Lagrangian
  \begin{equation*}
      \newL_{d,k}^{\mathcal{E},\psi} = \psi C_{d,k}'(q_k, q_{k+1}, \{U_k^i\}_{i=1}^s)  - \kappa_k^\top  g_1(q_k, q_{k+1}, \{U_k^i\}_{i=1}^s) + \kappa_{k+1}^\top  g_2(q_k, q_{k+1}, \{U_k^i\}_{i=1}^s)
  \end{equation*}
  which clearly is its own costate linearisation $\newL_{d,k}^{\mathcal{E},\psi}=\newL_{d,k}^{\mathcal{E},\psi,\star}$ and a consistent approximation of the exact discrete control Lagrangian, since it is equivalent to the consistent standard direct approach \sigch{\eqref{eq:KKTLagrangian_Ld}}. As this holds for any standard direct approach, the full class of standard direct approaches can be constructed from reconstructible discrete CD control Lagrangians.
  }
\end{proof}
\begin{remark}
Note that while $y_{k}, y_{k+1}$ seemingly appear in Eqs.~\eqref{eq:direct_from_control_SODE}, under our hypotheses, they only depend 
on the nodal values of the configuration $q_k, q_{k+1}$. This also serves to highlight what is shown in 
Table \ref{tab:SODE_OCP}: 
the discrete control Lagrangian is discretised  \michael{based on} 
explicit choices for $y\equiv(q,\lambda_v)$ while $p_y\equiv(v,-\lambda_q)$ are fixed via the generating function property. \sigch{This is in contrast} to standard direct approaches where \rodrigo{discretisations for the pair} $(q,v)$ \rodrigo{are} chosen, while the discretisations \michael{for} $(\lambda_q, \lambda_v)$ follow from CMP.
\label{direct_SODE_observation_remark}
\end{remark}

A further consequence of this relation found via Corollary \ref{cor:direct_construction_SODE} affords us 
the following general CMP for them.

\begin{theorem}[CMP for standard direct approaches of SODE OCPs]
        \label{thm:CMP_direct_SODE}
Consider the standard direct approach of Corollary \ref{cor:direct_construction_SODE} with augmented objective as \eqref{eq:KKTLagrangian_Ld}. Then, the nodal values of $(\lambda_q,\lambda_v)$ on each interval are
\begin{subequations}
        \begin{alignat}{2}
            \lambda_{v,k} &= - \rho_{k}\,, \qquad & \lambda_{q,k}^\top  &= -\partial_{q_k} \left[ \partial_\psi \newL_{d,k}^{\mathcal{E},\psi} - \tau_k^{\top} \partial_{\kappa_{k+1}} \newL_{d,k}^{\mathcal{E},\psi} + \rho_k^{\top} \partial_{\kappa_k} \newL_{d,k}^{\mathcal{E},\psi} \right],\\
            \lambda_{v,k+1} &= \tau_{k}\,, \qquad & \lambda_{q,k+1}^\top&= \partial_{q_{k+1}} \left[ \partial_\psi \newL_{d,k}^{\mathcal{E},\psi} - \tau_k^{\top} \partial_{\kappa_{k+1}} \newL_{d,k}^{\mathcal{E},\psi} + \rho_k^{\top} \partial_{\kappa_k} \newL_{d,k}^{\mathcal{E},\psi} \right].
        \end{alignat}

    \end{subequations}

\begin{proof}
    \rodrigo{As in Lemma \ref{lem:discrete_CD_CI_Lag_as_gen_fun}, i}t suffices to realise  that for fixed control parameters, each term of the sum in \eqref{eq:KKTLagrangian_Ld} behaves as a generating function of the first kind in $T\mathcal{Q}$, \rodrigo{which leads to a symplectomorphism on $T^*TQ$ for locally optimal controls.} 
    More explicitly, \rodrigo{for fixed control parameters $\{U^i_k\}_{i=1}^s$,}
    \begin{equation*}
        S^1_{\rodrigo{\{U^i_k\}}}(q_k,v_k,q_{k+1},v_{k+1}) = \partial_{\psi} \newL_{d,k}^{\mathcal{E},\psi} + \tau_{k}^{\top}(v_{k+1} - \partial_{\kappa_{k+1}} \newL_{d,k}^{\mathcal{E},\psi}) + \rho_{k}^{\top}(v_k + \partial_{\kappa_k} \newL_{d,k}^{\mathcal{E},\psi}),
    \end{equation*}
    then
    \begin{equation*}
       d S^1_{\rodrigo{\{U^i_k\}}}(q_k,v_k,q_{k+1},v_{k+1}) = - \lambda_{q,k}^{\top} \,dq_k - \lambda_{v,k}^{\top} \,dv_k + \lambda_{q,k+1}^{\top} \,dq_{k+1} + \lambda_{v,k+1}^{\top} \,dv_{k+1}.\qedhere
    \end{equation*}
\end{proof}
\label{thm:CMP_definition_SODE}
    \end{theorem}

\rodrigo{It should be remarked that, while the previous constructions utilised the particular form of the discrete state dynamics provided by a discrete CD control Lagrangian, this does not represent a limitation. In general, the discrete state dynamics imposed in a standard direct approach can be written as a one-step recurrence relation in state space, locally expressible as $x_{k+1} = \Phi_{h}(x_k,\{U_k^i\})$. Nevertheless, since no assumption has been made on $\newL^{\mathcal{E}}_{d,k}$ in terms of its state dependence, it should be clear that one can find a particular discrete CD control Lagrangian whose recurrence relation \eqref{eq:state_eq_for_dir_1} and \eqref{eq:state_eq_for_dir_2} provides an equivalent discretisation of the state dynamics.\\
Now, the particular form of the recurrence relation imposed may differ, and so will the KKT multipliers associated to it too, accordingly. This will only change the particular CMP, i.e.~the specific relation between these multipliers and the costates. However, the procedure to obtain the CMP still applies, and the methods will be equivalent in the corresponding category.}\\

%
%
    \rodrigo{To summarise, 
        %
we can see that 
the family of reconstructible discrete CD control Lagrangians is equivalent to the class of standard direct approaches. Thus, every standard direct approach consequently furnishes a symplectic method in state-adjoint space.}

    \subsubsection{Equivalence between standard direct and indirect approaches}
    \label{sec:dir_indir_SODE_relation}
    The prior results have proven that the discrete CI control Lagrangians define the class of symplectic standard indirect approaches, while the family of reconstructible discrete CD control Lagrangians are equivalent to the class of standard direct approaches.

\michael{The results of  Propositions \ref{prop:equivalence_CD_CI},\ref{prop:CI_from_CD} prove that discrete CD/CI control Lagrangians always possess an equivalent CI/CD one.}

\michael{An important consequence of \michaelz{these results} is, that it allows for the proof of}
the general equivalence relation between \michaelz{standard} direct and indirect approaches. 


\begin{theorem}[Equivalence of direct and indirect approaches for SODE OCPs]

    \michael{
    The class of \michael{all pairs of} equivalent standard direct and indirect approaches is constructed by the family of reconstructible discrete CD control Lagrangians. This class constitutes a subset of the class of symplectic integrators of the state-adjoint flow.
    }
    \label{equivalence_direct_indirect_theorem}
\end{theorem}
\begin{proof}

    Th\michael{e first part of this} theorem directly follows from \sigch{the construction of all standard direct approaches by reconstructible CD control Lagrangians,} Corollary \ref{cor:direct_construction_SODE}, in conjunction with \sigch{the fact that any discrete CD control Lagrangian possesses a CI one, }Proposition\michael{ \ref{prop:equivalence_CD_CI}, and \sigch{that any discrete CI control Lagrangian possesses an equivalent indirect approach, Proposition } \ref{equiv_indirect_CI_control_L_proposition}}.
    \michaelz{The fact that it is only a subset is proven by giving an example, see e.g.~the non-reconstructible example \eqref{nonreconstructible_example}, which is a consistent approximation of the OCP, yet possesses state equations that depend also on the costate variables and thus no standard direct approach exists.}
\end{proof}
Theorem \ref{equivalence_direct_indirect_theorem} proves that \michael{the class of all pairs of}  equivalent direct and indirect approaches are fully given by a subset of the class of symplectic integrators.

\begin{figure}[!ht]
\centering
\includegraphics[width=0.9\textwidth]{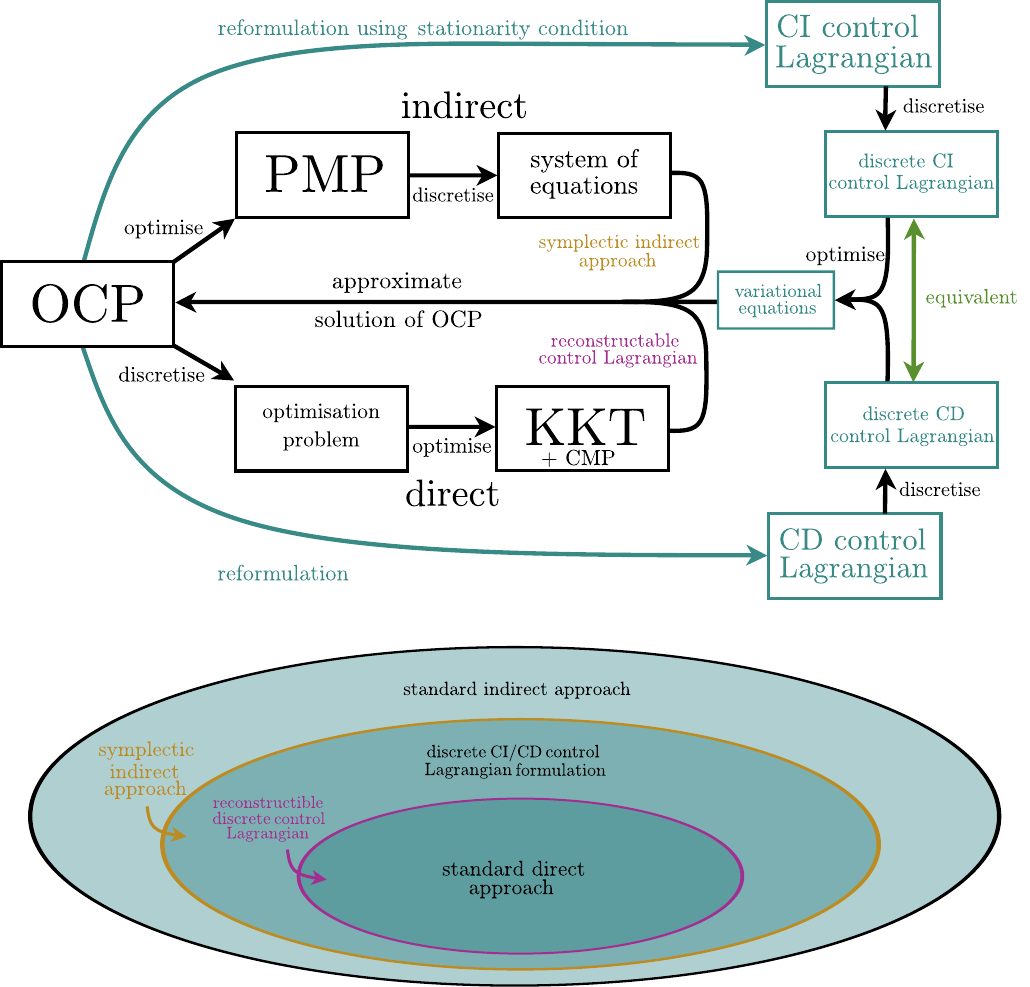}
\caption{\sigch{(top) Relation of \michaelz{consistent} \michael{standard} direct and indirect approaches (according to Definition \ref{Standard_definition}) \michael{between} each other and the original OCP using the constructed class \michael{of equivalent pairs, Theorem \ref{equivalence_direct_indirect_theorem},} from the control Lagrangian framework. 
\sigch{(bottom)} Exhibition of the different scopes of numerical schemes that can be derived from the corresponding approaches.}
}
\label{fig:fig1}
\end{figure}    


    \begin{remark}
        The above discussions hold in principle also in the more broad definition of an indirect approach as mentioned in Remark \ref{more_general_indirect_remark} \michael{that} explicitly takes into account the control dependence. If the controls are explicitly taken into account, though, both direct and indirect \michael{approaches are then} related to the discrete CD control Lagrangians. \michael{Still, Theorem \ref{equivalence_direct_indirect_theorem} holds.}
        \label{general_indirect_conclusions_remark}
        \end{remark}

        To summarise, for the SODE OCPs it was shown that the discrete control Lagrangian framework is able to construct both the full class of standard direct approaches 
        and the class of symplectic indirect approaches.
    In particular, it follows \michael{from the prior results} that the discrete CD control Lagrangians \michael{are more closely} related to standard direct approaches,
    while  \michael{the discrete CI control Lagrangians more closely \sigch{related} to standard indirect approaches.}
    The resulting relation between the \michael{standard OCP formulation}, direct/indirect approaches and the control Lagrangian framework are visualised in Fig.\ref{fig:fig1}.

\subsection{Equivalences in the FCEL OCP case}
\label{sec:construction_topic_FCEL}

\rodrigo{Let us now assume that the state dynamics of our control system are in the form of force-controlled Euler-Lagrange equations (FCEL), i.e.
\begin{equation}
    \frac{d}{dt} D_2 L(q(t),\dot{q}(t)) = D_1 L(q(t),\dot{q}(t)) + f_L(q,\dot{q},u).
    \label{eq:EL_dynamics}
\end{equation}
Here, $L \in C^2(T\mathcal{Q},\mathbb{R})$ denotes the Lagrangian of the \sigch{mechanical} system and $f_L \in C^1( T\mathcal{Q}\oplus_\mathcal{Q} \mathcal{E}, T^*\mathcal{Q})$ is a control-dependent Lagrangian force. Whenever $L$ is regular \cite{AbrahamMarsden}, the state dynamics may be recast into SODE form,
}
 \begin{subequations}
 \begin{align}
       \dot q &=v \\
       \dot v &= (D_{22} L)^{-1} [D_1 L + f_L- v^\top D_{12}L]^{\top}. \label{velocity_SODE_FCEL}
    \end{align}
            \label{eq:EL_SODE_form}%
    \end{subequations}
    and thus the SODE OCP form Eq.\ \eqref{eq:OCP_SODE} may be used, with \eqref{velocity_SODE_FCEL} defining $f$.
    \michael{Thus it is possible to} use the same theory with the same smoothness assumptions for $q,v,C,\phi$ as developed in Section \ref{sec:construction_topic_SODE}.

However, \rodrigo{the Euler-Lagrange equations encapsulate a very rich geometric structure \cite{AbrahamMarsden}. While it is true that forcing generally destroys part of it,} 
it \sigch{has} \rodrigo{numerical advantages to work on the} 
OCP using a form \rodrigo{adapted to} 
this geometric structure\sigch{. In particular, it allows to more straightforwardly derive numerical schemes respecting said structure}.\\
\sigch{When investigating  OCPs described by FCEL it will quickly become apparent that these are more directly related to OCPs whose dynamics are described by force-controlled Hamilton’s equations (FCHE) not SODE. \rodrigo{This is particularly obvious when inspecting the formulation itself, since it is built with the dynamics on the cotangent bundle, $T^*\mathcal{Q}$, simply written in terms of variables on the tangent bundle, $T\mathcal{Q}$ via the fibre derivative of the underlying Lagrangian. Moreover,} 
the following definition of the FCEL control Lagrangian, and in particular its control Hamiltonian will be shown to be the negative of the Pontryagin's Hamiltonian of the FCHE description. Also the direct and indirect approaches created by the discrete FCEL control Lagrangians will be defined w.r.t.\ the cotangent bundle.
\rodrigo{For all of this}, let us first focus on the definition of FCHE OCPs and relate it to the FCEL OCP formulation. 
}


\rodrigo{Given a} 
\rodrigo{hyper}regular Lagrangian, 
\rodrigo{the system may be equivalently described using the Hamiltonian formalism via the Legendre transform. Namely, one has $\mathbb{F}L : T\mathcal{Q} \to T^*\mathcal{Q}$, $(q,v) \mapsto (q,p = D_2 L(q,v)^{\top})$, with $T^*\mathcal{Q}$ as state space of the Hamiltonian system, and the Hamiltonian function
\begin{equation*}
    H(q,p) = p^\top v(q,p) - L(q,v(q,p)).
\end{equation*}
The associated force-controlled Hamilton's equations (FCHE) are
\begin{subequations}
\begin{align}
    \dot{q} &= \hphantom{-} D_2 H(q,p)^{\top} \label{eq:FCHE_q}\\
    \dot{p} &= - D_1 H(q,p)^{\top} + f_H(q,p,u), \label{eq:FCHE_p}
\end{align}
\label{eq:FCHEs}%
\end{subequations}
with the Hamiltonian control force $f_H:\mathcal{F}\rightarrow T^*\mathcal{Q}$, $f_H(q,p,u) = f_L(q,v(q,p),u)$, where $\mathcal{F}$ denotes the Hamiltonian control bundle, the pullback bundle of $\mathcal{E}$ by $\mathbb{F}L^{-1}$ \cite{sato2025}.\\
The cotangent bundle comes equipped with a symplectic form $\omega_{\mathcal{Q}}$, locally $dq^i \wedge d p_i$, which can be pulled back via $\mathbb{F}L$ into the tangent bundle. It is well known that the unforced or free Hamiltonian dynamics conserves this symplectic form, making the associated flow a symplectomorphism. With the inclusion of external forces, such as the control forces we are interested in, this is no longer true. Nevertheless, if one expects external forces to be small or altogether absent for relatively long periods of time, being mindful of this structure seems advisable.
}\\

One may restate the OCP \eqref{eq:OCP_SODE} into the form
\begin{equation}
        \min \; \tilde{J}_1^{H} [q,p,u] = K_H(q(T),p(T)) + \int_{0}^{T}C_H(q,p,u) dt
    \label{standard_force_controlled_Hamiltonian_objective}
\end{equation}
    \rodrigo{subject to the initial state constraint $\phi_H(q_0,p_0) = 0$ and the dynamics \eqref{eq:FCHEs}. Here}
     $C_H(q,p,u) = C(q,v(q,p),u)$ 
    and $K_H(q,p)=K(q,v(q,p))$, $\phi_H(q,p)=\phi(q,v(q,p))$. Using 
    Pontryagin's Hamiltonian $\mathcal{H}_{\rodrigo{H}}: T^*T^*\mathcal{Q}\oplus_{T^*\mathcal{Q}}\mathcal{F}\rightarrow \mathbb{R}$
    \begin{equation}
    \mathcal{H}_{\rodrigo{H}}(q,p,\sigma_q,\sigma_p,u) =\sigma_q^\top D_2 H - [D_1 H - f_H]\sigma_p - C_H,
    \label{Pontry_H_for_H_side}
    \end{equation}
with the state-adjoint variables $(q,p,\sigma_q,\sigma_p)\in T^*T^*\mathcal{Q}$, 
PMP then yields the following necessary optimality conditions, with the initial state constraint, 
\begin{subequations}
    \begin{alignat}{2}
        \mathrm{adjoint}&\quad & \michaelz{\dot\sigma_q^\top} &= \michaelz{D_1 C_H - \sigma_q^\top  (D_{12}H)^\top  + \sigma_p^\top [D_{11}H-(D_1 f_H)^\top] }\label{eq:PMP_FCEL_adjoint_q}\\
        && \michaelz{\dot\sigma_p} &= \michaelz{D_2 C_H -  D_{22} H \sigma_q +  (D_{21}H - D_2 f_H)\sigma_p}\label{eq:PMP_FCEL_adjoint_p}\\
        \mathrm{state}&\quad& \dot q &= D_2 H,\\
        && \michaelz{\dot p^\top} &= - D_1 H + f_H \label{PMP_FCEL_state}\\
        \mathrm{stationarity}&\quad & D_3 C_H &= \michaelz{ (D_3 f_H) \sigma_p } \label{eq:PMP_FCEL_stationarity}\\
        \mathrm{transversality}&\quad & D_1 \michael{K_H} &=- \sigma_q(T)^\top  \label{FCEL_PMP_trans1}\\
        && \michael{D_2 K_H} &= \michael{-\sigma_p(T)}\label{FCEL_PMP_trans2}\\
        && \nu^\top D_1 \phi_H &=-\sigma_q(0)^\top\\
        && \nu^\top D_2 \phi_H &=-\sigma_p(0).       \label{FCEL_PMP_trans4}
    \end{alignat}
    \label{PMP_forced_H_necc_opt}
    \end{subequations}

The relation between the SODE and FCHE variables may be \sigch{derived} by comparison of the SODE Pontryagin's Hamiltonian \eqref{Pontry_H_SODE}, with the corresponding \sigch{velocity vector field defined by \eqref{velocity_SODE_FCEL}, } 
and the FCHE Pontryagin's Hamiltonian \eqref{Pontry_H_for_H_side} (see also \cite{sato2025}), yielding 
 \begin{subequations}
    \begin{align}
        \michaelz{p^\top}&= D_2L(q,v),\\
        \michaelz{\lambda_q} &= \michaelz{\sigma_q} +  D_{12}L(q,v)\sigma_p,\\
        \michaelz{\lambda_v} &=  D_{22}L(q,v) \sigma_p\,.
    \end{align}
    \end{subequations}

In \cite{sato2025}, 
the control Lagrangian framework \rodrigo{was reformulated for the case of Lagrangian} 
systems, by directly augmenting the FCEL \eqref{eq:EL_dynamics} to the objective function, resulting in
    \begin{align}
    \tilde{J}_4^\mathcal{E}[z,u,\nu] &= K(q(T),\dot q(T)) + \nu \phi(q(0),\dot q(0)) \nonumber\\
    &+ D_2 L(q(T),\dot q(T))\xi (T) - D_2 L(q(0),\dot q(0))\xi (0)-\int_0^T \newL_L^{\mathcal{E}
}(z,\dot z,u) dt
    \label{newforce_controlled_objective}
\end{align}
with $z = (q,\xi)\in T\mathcal{{Q}}$ and the FCEL control Lagrangian $\newL_L^{\mathcal{E}
}(z,\dot z,u): TT\mathcal{Q}\oplus_{T\mathcal{Q}}^{\kappa,L} \mathcal{E}\rightarrow \mathbb{R}$ (see  \cite{sato2025} for definition of $\oplus_{T\mathcal{Q}}^{\kappa,L}$), 
\begin{equation}
    \newL_L^{\mathcal{E}
}(z,\dot{z},u) = D_2 L(q,\dot{q})\dot{\xi} + [D_1 L(q,\dot{q}) + f_L(q,\dot{q},u)]\xi - C(q,\dot{q},u).
\end{equation}
As in the SODE case, one can define a generalised CD control Lagrangian $\newL_L^{\mathcal{E}
,\psi}=D_2 L \dot \xi + [D_1 L + f_L]\xi+ \psi C$ with $\left.\newL_L^{\mathcal{E}
,\psi}\right|_{\psi = -1}=\newL_L^{\mathcal{E}
}$.
 The necessary optimality conditions for this formulation then take the form 
\begin{subequations}
    \begin{alignat}{2}
        \mathrm{adjoint}&& \frac{d}{dt}(D_{22}L\dot \xi - D_2 C^\top) &= D_{12} L \dot \xi - D_1 C^\top + (D_{11}L + D_1 f_L)\xi - \frac{d}{dt}[ (D_{21}L + D_2 f_L) \xi]\label{FCEL_control_L_adjoint}\\
        \mathrm{state}&& \frac{d}{dt} (D_2 L) &= D_1 L + f_L \label{FCEL_control_L_state}\\
        \mathrm{stationarity}&& (D_3 C)^\top &= D_3 f_L \xi  \label{forcedEL3}\\
        \mathrm{transversality}&&\sigch{0} &= \sigch{\phi(q_0(0),\dot q(0))}\\
        &&  \michael{D_{22}L(q(0),\dot q(0)) \xi(0)} &= \michael{-\nu D_2 \phi}\label{transversality3_FCEL}\\
        && \michael{D_{22} L(q(0),\dot q(0)) \dot{\xi}(0)} &= \michael{\nu D_1 \michael{\phi} + D_2 C(q(0),\dot q(0),u(0)) - \xi(0)D_2 f_L(q(0),\dot q(0),u(0))}\\
        &&  D_{22}L(q(T),\dot q(T)) \xi(T) &= -D_2 \michael{K}\label{transversality1_FCEL}\\
        &&  D_{22} L(q(T),\dot q(T)) \dot{\xi}(T) &= D_1 \michael{K} + D_2 C(q(T),\dot q(T),u(T)) - \xi(T)D_2 f_L(q(T),\dot q(T),u(T)). \label{transversality2_FCEL}
    \end{alignat}
    \label{forcedEL_necc_opt}
\end{subequations}
These give the \michael{same solution as} \eqref{PMP_forced_H_necc_opt} \cite{sato2025}.
 As in the SODE case, 
 one can define the 
 Hamiltonian \rodrigo{version of this theory using the fibre derivatives} 
 \begin{subequations}
 \begin{align}
     \varpi_q^\top&= D_3 \newL_L^{\mathcal{E}
}= \dot \xi ^\top\michaelz{D_{22}L  +\xi^\top [D_{12}L + (D_2 f_L)^\top] - D_2 C}\\
     \varpi_\xi^\top&=D_4 \newL_L^{\mathcal{E}
} = D_2 L.
 \end{align}
 \label{L_Legendre_transform}
 \end{subequations}
 \rodrigo{Applying the Legendre transform, one obtains the control Hamiltonian $\tilde{\mathcal{H}}_L^{\mathcal{E}
}(q,\xi,\varpi_q,\varpi_{\xi},u):T^* T\mathcal{Q}\oplus_{T\mathcal{Q}}^{\alpha,L}\mathcal{E}\rightarrow \mathbb{R}$ \rodrigo{associated to} 
$\newL_L^{\mathcal{E}
}(q,\xi, v_q,v_\xi,u)$ (see \cite{sato2025} for definition of $\oplus_{T\mathcal{Q}}^{\alpha,L}$)}
 $$\tilde{\mathcal{H}}_L^{\mathcal{E}} = \varpi_q^\top v(q,\varpi_\xi)- [D_1 L(q,v(q,\varpi_\xi)+f_L (q,v(q,\varpi_\xi),u)]\xi + C(q,v(q,\varpi_\xi),u).$$ \rodrigo{Tulczyjew's isomorphisms allow us to go back and forth from $T^*T\mathcal{Q}$ to $T^*T^*\mathcal{Q}$ with the transformation} 
\begin{align}
    (q,\xi,\varpi_q,\varpi_\xi)\mapsto (q,p,\sigma_q,\sigma_p):&\qquad
     \xi\equiv\sigma_p, \varpi_\xi\equiv p, \varpi_q \equiv - \sigma_q, \label{lagrangian_control_lagrangian_trafo}
\end{align}
\rodrigo{with which we see that $\tilde{\mathcal{H}}_L^{\mathcal{E}
} \equiv - \mathcal{H}_{\rodrigo{H}}$.}


    Analogously to the SODE case\rodrigo{, cf.} 
    Eqs.~\eqref{exact_SODE_Lagrangians_definition}-\eqref{exact_SODE_Objectives_definition}, 
    the following exact (semi-)discrete  objectives will be defined
    \begin{subequations}
        \begin{align}
            \tilde{J}_{4,d}^\mathcal{E} &= \michael{K(q_N,\dot{q}_N)+\nu^\top \phi(q_0, \dot q_0)} + D_2 L(q_N,\dot q_N)\xi_N - D_2 L(q_0,\dot q_0) \xi_0 \nonumber\\
            &- \sum_{k=0}^{N-1}\newL_{L,d,k}^{\mathcal{E},e}(z_k, z_{k+1},u_{k,k+1},h)
            \label{lagrangian_new_exact_semidisc_obj}\\
            \tilde{J}_{4,d} &= \michael{K(q_N,\dot{q}_N)+\nu^\top \phi(q_0, \dot q_0)}+ D_2 L(q_N,\dot q_N)\xi_N - D_2 L(q_0,\dot q_0) \xi_0 - \sum_{k=0}^{N-1}\newL_{L,d,k}^{e}(z_k, z_{k+1},h)\label{lagrangian_new_exact_obj}
        \end{align}
    \end{subequations}
    with the exact discrete FCEL CD and CI control Lagrangians
    \begin{subequations}
        \begin{align}
            \newL_{L,d}^{\mathcal{E},e}(z_k, z_{k+1},u_{k,k+1},h) &= \int_{0}^{h} \newL_{L}^{\mathcal{E}}(z_{k,k+1}(t), \dot{z}_{k,k+1}(t),u_{k,k+1}(t))dt \label{exact_FCEL_CD_Lagrangian}\\
            \newL_{L,d}^{e}(z_k, z_{k+1},h) &= \int_{0}^{h} \newL_{L}(z_{k,k+1}(t), \dot{z}_{k,k+1}(t))dt\label{exact_FCEL_CI_Lagrangian}
        \end{align}
        \label{exact_FCEL_control_Lagrangians}
    \end{subequations}
    where
    $\newL_L(z,\dot z) = \newL_L^\mathcal{E}(z,\dot z, \rodrigo{\hat{u}}(z,\rodrigo{\dot{z}}))$, \rodrigo{ with $\rodrigo{\hat{u}}(z,\dot{z})$, or more precisely $\hat{u}(q,\xi,\dot{q})$,} defined by the stationarity condition \eqref{forcedEL3}. 
    \sigch{The exact discrete Lagrangians} $\newL_{L,d}^{\mathcal{E},e}$, $\newL_{L,d}^{e}$ are well defined for sufficiently small $h$ and close $z_k, z_{k+1}$ and \rodrigo{they define the discrete fibre derivatives 
    \begin{subequations}
        \begin{alignat}{2}
        \sigma_{q,k}^{\top} = -\varpi_{q,k}^{\top} &= -\partial_{q_k} \newL^{\mathcal{E},e}_{L,d,k}, \qquad &\sigma_{q,k+1}^{\top}=-\varpi_{q,k+1}^{\top} &= \partial_{q_{k+1}} \newL^{\mathcal{E},e}_{L,d,k},\\
        p_{k}^{\top} = \varpi_{\xi,k}^{\top} &= -\partial_{\xi_k} \newL^{\mathcal{E},e}_{L,d,k}, \qquad & p_{k+1}^{\top} = \varpi_{\xi,k+1}^{\top} &=\partial_{\xi_{k+1}} \newL^{\mathcal{E},e}_{L,d,k}, \label{eq:FCEL_discrete_velocities}
        \end{alignat}
        \label{eq:FCEL_discrete_fibre_derivatives}
    \end{subequations}
    }
    \sigch{highlighting that the FCEL formulation is indeed more directly related to the FCHE formulation, giving state eqs.\ in terms of $p$, not $v$.}
    \rodrigo{Once more, approximating these exact objects we can derive}
    \michael{numerical schemes} 
    for the FCEL OCPs 
    (\rodrigo{refer to} 
    \cite{konopik2026variational} for more details on this construction).\\
    \rodrigo{While working with \sigch{either} $\newL_{L,d}^{\mathcal{E}}$, $\newL_{L,d}$ \sigch{or} the equivalent SODE versions, $\newL_d^{\mathcal{E}}$, $\newL_d$ is \emph{a priori} equivalent since \michael{both create the full class of symplectic integrators} \sigch{(}as we will show in the examples of Section \ref{sec:example}\sigch{)} direct discretisation of the FCEL objects makes it easier to respect the geometric structure of the state space mentioned earlier, achieving what we call \emph{double symplecticity}.}
    
\rodrigo{
\begin{definition}[Double symplecticity]
\label{def:double_symplecticity}
Consider a one-step numerical method for the state-adjoint dynamics \eqref{eq:PMP_FCEL_adjoint_q}, \eqref{eq:PMP_FCEL_adjoint_p} and \eqref{PMP_FCEL_state}, $\Phi_{h}^{\{U^i\}}: T^*T^*\mathcal{Q} \to T^*T^*\mathcal{Q}$, for a suitable set of control parameters, $\{U_k^i\}_{i=1}^s$. We say the method is doubly symplectic \michael{if} all of the following are satisfied:
\begin{enumerate}
    \item $\Phi_{h}^{\{U^i\}}$ reduces to a symplectomorphism, i.e. $\left(\Phi_h^{\{U^i\}}\right)^*\omega_{T^*\mathcal{Q}} = \omega_{T^*\mathcal{Q}}$, whenever the control parameters satisfy the corresponding discrete counterpart to \eqref{eq:PMP_FCEL_stationarity}.
    \item There exists $\varphi_h^{\{U^i\}}: T^*\mathcal{Q} \to T^*\mathcal{Q}$ integrating \eqref{PMP_FCEL_state} such that $(\Phi_{h}^{\{U^i\}},\varphi_{h}^{\{U^i\}})$ is a bundle morphism.
    \item $\varphi_h^{\{U^i\}}$ reduces to a symplectomorphism, i.e. $\left(\varphi_h^{\{U^i\}}\right)^*\omega_{\mathcal{Q}} = \omega_{\mathcal{Q}}$, whenever $f_H$ attains the value zero for the entire interval $[0,h]$. \label{itm:forced_symplectic}
\end{enumerate}
\end{definition}
Integrators for Lagrangian and Hamiltonian systems satisfying \ref{itm:forced_symplectic} of the previous definition are called forced symplectic integrators \michael{\cite{lew2004variational,de2018variational,limebeer2020variational,galley2013classical,limebeer2023symplectic,,konopik2026variational}}.}

\rodrigo{
Before proceeding to investigate the corresponding equivalences, let us offer here some interesting results. First, one can state the FCEL equivalent of Definition \ref{def:reconstructibility}:
\begin{definition} Given a discrete generalised FCEL CD control Lagrangian $\newL_{L,d,k}^{\mathcal{E},\psi}$ we define its \emph{costate linearisation} as
    \michael{
    \begin{equation}
        \newL_{L,d,k}^{\mathcal{E},\psi,\star} := \psi \, \left[\partial_{\psi} \newL_{L,d,k}^{\mathcal{E},\psi}\right]_{\substack{\psi = 0\\ \xi_{k} = 0\\ \xi_{k+1} = 0}} +  \left[\partial_{\xi_{k+1}}\newL_{L,d,k}^{\mathcal{E},\psi}\right]_{\substack{\psi = 0\\ \xi_{k} = 0\\ \xi_{k+1} = 0}} \xi_{k+1} +  \left[ \partial_{\xi_k}\newL_{L,d,k}^{\mathcal{E},\psi}\right]_{\substack{\psi = 0\\ \xi_{k} = 0\\ \xi_{k+1} = 0}} \xi_{k}.
    \label{def:costate_linearisation_FCEL}
    \end{equation}
    }
\end{definition}
Then, we can state the counterpart of Theorem \ref{thm:exact_CD_strongly_rec} for which we omit the proof since the steps to follow are the same.
\begin{theorem}
    \label{thm:exact_FCEL_CD_strongly_rec}
    $\newL_{L,d,k}^{\mathcal{E},\psi}$ is always reconstructible.
\end{theorem}
With this, we can state
\begin{proposition}
    Assume the underlying Lagrangian $L$ and control force $f_L$ admit exact forced discrete Lagrangian $L_d^e$, and exact discrete forces $f_{L,d}^{-,e}$ and $f_{L,d}^{+,e}$ \cite[Eqs.~(3.2.7)]{marsden2001discrete}. Then, the generalised exact discrete FCEL CD control Lagrangian can be written as
    \begin{align*}
        &\newL_{L,d}^{\mathcal{E},\psi,e}(z_k,z_{k+1},u_{k,k+1}) = \psi \int_{0}^h C(q_{k,k+1}(t),\dot{q}_{k,k+1}(t),u_{k,k+1}(t)) \, dt\\ 
        &+ \left(D_1 L_d^e(q_k,q_{k+1}) + f_{L,d}^{-,e}(q_k,q_{k+1},u_{k,k+1})\right) \xi_{k} + \left(D_2 L_d^e(q_k,q_{k+1}) + f_{L,d}^{+,e}(q_k,q_{k+1},u_{k,k+1})\right) \xi_{k+1}
    \end{align*}
\end{proposition}
\begin{proof}
    From Theorem \ref{thm:exact_FCEL_CD_strongly_rec} we know that
    \begin{align*}
        &\newL_{L,d}^{\mathcal{E},\psi,e}(z_k,z_{k+1},u_{k,k+1}) = \psi \int_{0}^h C(q_{k,k+1}(t),\dot{q}_{k,k+1}(t),u_{k,k+1}(t)) \, dt\\ 
        &+ D_2 L(q_{k,k+1}(h),\dot{q}_{k,k+1}(h)) \xi_{k+1} - D_2 L(q_{k,k+1}(0),\dot{q}_{k,k+1}(0)) \xi_{k}.
    \end{align*}
    Then, the result follows trivially from the definitions of the exact forced discrete Lagrangian, exact discrete forces and the definition of the forced discrete fibre derivatives \cite[Eqs.\ (3.2.4)]{marsden2001discrete}.
\end{proof}
}

\michael{Shifting the focus now
to the} construction of standard direct and indirect approaches via the control Lagrangian framework for FCEL OCPs\michael{, note that the derivation is effectively the same as \sigch{in} the SODE case discussed in Section \ref{sec:construction_topic_SODE}, only the variables and spaces involved change}. 
\michael{As such, we will solely re-state the main results for the FCEL case and defer to the SODE case for their proofs.}


\sigch{Structurally, obtaining numerical schemes via these FCEL control Lagrangians allows for the explicit choice of discretisation of $q,\xi\equiv\sigma_p$, while $\varpi_q\equiv -\sigma_q,\varpi_\xi\equiv p$ \sigch{are} fixed by the corresponding adjoint method \sigch{(see Theorem \ref{thm:adjoint_method})}\sigch{.} In contrast, the standard direct approach would discretise $q,p$ while obtaining $\sigma_q,\sigma_p$ from the CMP. A standard indirect approach allows to discretise all variables. These differences are collated in Table \ref{tab:FCEL_OCP} for the FCEL case.} 
\begin{table}[h]
    \centering
    \begin{tabular}{c|c|c|c}
         &  Standard indirect & Standard direct & control Lagrangian\\ 
         \hline
         scheme choice for& $q,p,\sigma_q,\sigma_p$&$q,p,u$ &$q,\xi\equiv \sigma_p,(u) $\\
         \hline
         induced scheme for &--&$\sigma_q,\sigma_p$&$p\equiv \varpi_\xi,\sigma_q\equiv -\varpi_q$\\
         \hline
         symplecticity on OCP level &choice& yes& yes\\
    \end{tabular}
    \caption{Differences between the discretisations of the discrete approaches for FCEL OCP.}
    \label{tab:FCEL_OCP}
\end{table}

\michael{Standard indirect approaches possess the same relation in the FCEL case as for the SODE case, Proposition \ref{equiv_indirect_CI_control_L_proposition}.
\begin{proposition}[Standard indirect approach for FCEL OCPs]
\label{equiv_indirect_CI_control_L_proposition_FCEL}
    Given a consistent approximation of the exact discrete CI control Lagrangian \eqref{exact_FCEL_CI_Lagrangian} for the OCP \eqref{standard_force_controlled_Hamiltonian_objective}, there exists an equivalent indirect approach.
\end{proposition}
The proof is the same as for \sigch{Proposition} \ref{equiv_indirect_CI_control_L_proposition}, with the modifications that the consistent approximation $\newL_{L,d,k}\approx \newL_{L,d,k}^e$ induces a Hamiltonian flow, $(z_k, \varpi_{z,k})\mapsto (z_{k+1}, \varpi_{z,k+1})$ on $T^* T\mathcal{Q}$ or $(q_k,p_k, \sigma_{q,k},\sigma_{p,k})\mapsto (q_{k+1},p_{k+1}, \sigma_{q,k+1},\sigma_{p,k+1})$ on $T^*T^*\mathcal{Q}$ instead \sigch{of $(y_k, p_{y,k} )\mapsto (y_{k+1}, p_{y,k+1})$ on $T^*T^*\mathcal{Q}$ or $(x_k,\lambda_{x,k})\mapsto (x_{k+1}, \lambda_{x,k+1})$ on $T^*T\mathcal{Q}$} and that the boundary conditions can be obtained from $p_0,p_N$ variations. The resulting form \sigch{of} the standard indirect approach is given by the state-adjoint \sigch{equations} $-\sigma_{q,k} = \partial_{q_k} \newL_{L,d,k}|_{\xi=\sigma_p}, \sigma_{q,k+1} = \partial_{q_{k+1}}\newL_{L,d,k}|_{\xi=\sigma_p}, -p_k = \partial_{\xi_k}\newL_{L,d,k}|_{\xi=\sigma_p}, p_{k+1} = \partial_{\xi_{k+1}}\newL_{L,d,k}|_{\xi=\sigma_p}$ and the transversality  conditions  \eqref{FCEL_PMP_trans1}-\eqref{FCEL_PMP_trans4}.}

\michael{
    \rodrigo{Analogously to} Theorem \ref{thm:equiv_reconstruction}, \rodrigo{we can state the following} 
    \begin{theorem}
\label{thm:equiv_reconstruction_FCEL}
$\newL_{L,d,k}^{\mathcal{E},\psi}$ and its costate linearisation  $\newL_{L,d,k}^{\mathcal{E},\psi,\star}$ provide 
equivalent methods in the OCP sense if and only if $\newL_{L,d,k}^{\mathcal{E},\psi}$ is 
reconstructible.
\end{theorem}
    This \rodrigo{allows us to state} 
    the following FCEL version of Corollary \ref{cor:direct_construction_SODE},
\begin{corollary}[Standard direct approach for FCEL OCPs]
\label{cor:direct_construction_FCEL}
Consider the OCP \eqref{standard_force_controlled_Hamiltonian_objective} and assume $\newL_{L,d,k}^{\mathcal{E},\psi}$ is \michael{ a consistent approximation of} $\newL_{L,d,k}^{\mathcal{E},\psi,e}$, \eqref{exact_FCEL_CD_Lagrangian}, and reconstructible. Then, $\left.\newL_{L,d,k}^{\mathcal{E},\psi}\right\vert_{\psi = -1}$ provides an equivalent method for the OCP to the standard direct approach constructed as        
         \begin{subequations}
            \begin{align}
                J_\text{dir}^{\newL_L^{\mathcal{E}}}[q_d,p_d,\{U_d^i\}_i]&=K_H(q_N, p_N) + \sum_{k=0}^{N-1} \partial_{\psi} \newL_{L,d,k}^{\mathcal{E},\psi}(z_{k},z_{k+1},\{U_k^{i}\}_i,h) \label{running_cost_FCEL_for_dir}\\
                \text{subject to}\quad& p_k^{\michael{\top}} = - \partial_{\xi_k} \newL_{L,d,k}^{\mathcal{E},\psi}(z_{k},z_{k+1},\{U_k^{i}\}_i,h), && k=0,\dots,N-1 \label{eq:state_eq_for_dir_FCEL_1} \\
                & p_{k+1}^{\michael{\top}} =  \partial_{\xi_{k+1}} \newL_{L,d,k}^{\mathcal{E},\psi}(z_{k},z_{k+1},\{U_k^{i}\}_i,h), && k=0,\dots,N-1 \label{eq:state_eq_for_dir_FCEL_2} \\
                &  \phi_H(q_0,p_0)=0.
            \end{align}
            \label{eq:direct_from_control_FCEL}%
            \end{subequations}
            \michael{Moreover, all such standard direct approaches constructed from the family of reconstructible discrete CD control Lagrangians constitute the class of standard direct approaches.}
\end{corollary}
Using the augmented objective $\tilde{J}_\text{dir}^{\newL_L^{\mathcal{E}}}= K_H + \nu^{\michael{\top}} \phi_H + \sum_{k=0}^{N-1}[ \partial_{\psi} \newL_{L,d,k}^{\mathcal{E},\psi} + (p_{k+1}^{\michael{\top}} - \partial_{\xi_{k+1}} \newL_{L,d,k}^{\mathcal{E},\psi})\tau_k+ (p_k^{\michael{\top}} + \partial_{\xi_k} \newL_{L,d,k}^{\mathcal{E},\psi}) \rho_k ]$, one obtains the FCEL version of CMP, Theorem \ref{thm:CMP_definition_SODE},
\begin{theorem}[CMP for standard direct approaches of FCEL OCPs]
\label{thm:CMP_definition_FCEL}
Consider the standard direct approach of Corollary \ref{cor:direct_construction_FCEL} with augmented objective $\tilde{J}_\text{dir}^{\newL_L^{\mathcal{E}}}$. Then, the nodal values of $(\sigma_q,\sigma_p)$ on each interval are
\begin{subequations}
        \begin{alignat}{2}
            \sigma_{p,k} &= - \rho_{k}\,, \qquad & \sigma_{q,k}^\top  &= -\partial_{q_k} \left[ \partial_\psi \newL_{L,d,k}^{\mathcal{E},\psi} -  \partial_{\xi_{k+1}} \newL_{L,d,k}^{\mathcal{E},\psi} \tau_k +  \partial_{\xi_k} \newL_{L,d,k}^{\mathcal{E},\psi}\rho_k \right],\\
            \sigma_{p,k+1} &= \tau_{k}\,, \qquad & \sigma_{q,k+1}^\top&= \partial_{q_{k+1}} \left[ \partial_\psi \newL_{L,d,k}^{\mathcal{E},\psi} -  \partial_{\xi_{k+1}} \newL_{L,d,k}^{\mathcal{E},\psi} \tau_k +  \partial_{\xi_k} \newL_{L,d,k}^{\mathcal{E},\psi} \rho_k \right].
        \end{alignat}
        \label{thm:CMP_direct_FCEL}
    \end{subequations}
    \end{theorem}
For \rodrigo{the} standard direct and indirect approaches in the FCEL formulation \rodrigo{derived in} Corollary \ref{cor:direct_construction_FCEL} and Proposition \ref{equiv_indirect_CI_control_L_proposition_FCEL}, one also obtains \rodrigo{an analogous result to}
the equivalence between standard direct and indirect approaches constructed from reconstructible discrete CD control Lagrangians \rodrigo{in the SODE case}, Theorem \ref{equivalence_direct_indirect_theorem}.
\begin{theorem}[Equivalence of direct and indirect approaches for FCEL OCPs]
    \michael{
    The class of all pairs of equivalent standard direct and indirect approaches is constructed by the family of reconstructible discrete CD control Lagrangians. This class constitutes a subset of the class of symplectic integrators of the state-adjoint flow.
    }
    \label{equivalence_direct_indirect_theorem_FCEL}
\end{theorem}
}

\section{Examples}
\label{sec:example}
\sigch{The goal of this section is to show explicitly how to compute all quantities defined in this work, to illustrate concepts like costate linearisation, reconstructibility and give examples for the investigated equivalent direct and indirect approaches.}
\subsection{Example for the SODE OCPs} 
\subparagraph{RK discrete CD control Lagrangians.}
\michael{
\sigch{Here we define}
a RK family \rodrigo{of} 
discrete CD control Lagrangians \rodrigo{assuming $\mathcal{Q}$ is a vector space}. 
\rodrigo{W}e 
\rodrigo{also particularise to the case of the} implicit midpoint method \rodrigo{to obtain some concrete simplified expressions}.}
\rodrigo{Let us partition our joint state-adjoint variable vector $y=(q,\kappa)$ into its $q$ and $\kappa$ parts and apply a different $s$-stage RK method to each, defined by the sets of coefficients $(a_{ij}^{(1)},b_i^{(1)})$, $(a_{ij}^{(2)},b_i^{(2)})$. We assume throughout that $b_i^{(1)} = b_i^{(2)} =: b_i$ and introduce} 
\michael{stage variables $Y_k^i=(Q_k^i, \mathrm{K}_k^i)$, $ V_{y,k}^i=(V_{q,k}^i,V_{\kappa,k}^i)$, $U_k^i\in \mathcal{N}$.} 
\rodrigo{As in \cite{marsden2001discrete}, one can produce discrete Lagrangians based on said RK methods as follows. Let us define the discrete functional}
\michaelz{
\begin{subequations}
    \begin{align}
         J_{d}^\mathcal{E,\psi}[y_k,y_{k+1},\{Y_k^i\}_{i=1}^s, \{V_{y,k}\}_{i=1}^s,\{U_k^i\}_{i=1}^s] &=  h \sum_{i=1}^s b_i \newL^{\mathcal{E},\psi}(Y_k^i, V_{y,k}^i,U_k^i) \label{RK_SODE_CD_control_Lagrangian_start_1}\\
        \text{subject to}&\quad y_{k+1} = y_k + h \sum_{i=1}^s b_i V_{y,k}^i, &&\label{RK_SODE_CD_control_Lagrangian_start_2}\\
        &\quad Q_k^i= q_k + h\sum_{j=1}^s a_{ij}^{(1)}V_{q,k}^j,\label{RK_SODE_CD_control_Lagrangian_start_3}\\ &\quad \mathrm{K}_k^i= \kappa_k + h\sum_{j=1}^s a_{ij}^{(2)} V_{\kappa,k}^j.
        \label{RK_SODE_CD_control_Lagrangian_start_4}
    \end{align}
    \label{RK_SODE_CD_control_Lagrangian_start}
\end{subequations}}
\michaelz{Partial extremisation w.r.t.\ $\{Y_k^i\}_{i=1}^s, \{V_{y,k}\}_{i=1}^s$ yields the following \rodrigo{set of equations}
}
\begin{subequations}
    \begin{alignat}{2}
y_{k+1} &= y_k + h \sum_{i=1}^s b_i V_{y,k}^i, &\qquad p_{y,k+1} &= p_{y,k} + h \sum_{i=1}^s b_i V_{p_y,k}^i,\label{RK_SODE_CD_control_Lagrangian_generalised_2}\\
        Q_k^i &= q_k + h\sum_{j=1}^s a_{ij}^{(1)}V_{q,k}^j, & P_{q,k}^i &=p_{q,k} + h \sum_{j=1}^s \tilde{a}_{ij}^{(1)} V_{p_q,k}^j,\\
        \mathrm{K}_k^i &= \kappa_k + h\sum_{j=1}^s a_{ij}^{(2)} V_{\kappa,k}^j, & P_{\kappa,k}^i&= p_{\kappa,k} + h \sum_{j=1}^s \tilde{a}_{ij}^{(2)} V_{p_\kappa,k}^j,\\
        (P_{y,k}^i)^{\top} &= D_2 \newL^{\mathcal{E},\psi}(Y_k^i, V_{y,k}^i,U_k^i),& (V_{p_y,k}^i)^{\top} &= D_1 \newL^{\mathcal{E},\psi}(Y_k^i, V_{y,k}^i,U_k^i) ,\label{RK_SODE_CD_control_Lagrangian_generalised_end}
    \end{alignat}
    \label{RK_SODE_CD_control_Lagrangian_generalised}
\end{subequations}
\michaelz{\rodrigo{where} 
$\tilde{a}_{ij}^{(\ell)} b_i = b_i b_j - b_j a_{ji}^{(\ell)},\ell=1,2$\rodrigo{, and the variables $p_{y,k} = (p_{q,k},p_{\kappa,k})$ have been introduced.}}
\rodrigo{This system implicitly defines the discrete CD control Lagrangian
\begin{equation}
    \newL_{d}^\mathcal{E,\psi}(y_k,y_{k+1},\{U_k^i\}_{i=1}^s) =  h \sum_{i=1}^s b_i \newL^{\mathcal{E},\psi}(Y_k^i, V_{y,k}^i,U_k^i) \label{RK_SODE_CD_control_Lagrangian_generalised_1}
\end{equation}
such that
\begin{equation*}
    p_{y,k}^{\michael{\top}} = -D_1 \newL_{d,k}^{\mathcal{E},\psi},\qquad p_{y,k+1}^{\michael{\top}} = D_2 \newL_{d,k}^{\mathcal{E},\psi}.
\end{equation*}
The discrete CD augmented objective can be formulated analogously as \eqref{eq:augmented_SODE_exact_CD_obj}, with} $p_{\kappa,k} = \dot{q}_k$, $p_{\kappa,k+1} = \dot{q}_{k+1}$, \rodrigo{according to Eqs.~\eqref{eq:discrete_velocities}.
} As discussed in Table \ref{tab:SODE_OCP}, \rodrigo{this} 
defines the OCP fully as a function of nodal values $y_d$ and stage controls $U_d^i$, the velocity scheme is fixed by this choice.\\

\rodrigo{For instance, t}he implicit midpoint method is obtained for $s=1$ 
with $b_1 = 1, a_{11}=1/2$, yielding 
\begin{equation}
    \newL_{d,k}^{\mathcal{E},\psi}= h \newL^{\mathcal{E},\psi} (\overline{y}_k, \Delta y_k, U_k) = h [\psi C_k + \Delta \kappa_k^\top \Delta q_k + \overline{\kappa}_k f_k],
\end{equation}
with the shorthands 
$\overline{y}_k = (y_{k+1}+ y_k)/2$, $\Delta y_k = (y_{k+1}-y_k)/h$, $C_k = C(\overline{q}_k, \Delta q_k, U_k)$ \michael{and analogously for $q,\kappa,f$}.
\rodrigo{In the case of} 
the midpoint \rodrigo{rule,} 
one obtains 
the momenta
\begin{align}
    p_{y,k} = \left(\begin{matrix} [- \frac{h}{2}(D_1  f_k + \psi D_1 C_k) + D_2 f_k  + \psi D_2 C_k + \Delta \kappa_k]^\top\\
    -\frac{h}{2}f_k + \Delta q_k
    \end{matrix}\right)\\
    p_{y,k+1} = \left(\begin{matrix}  [\frac{h}{2}(D_1  f_k + \psi D_1 C_k) +D_2 f_k  + \psi D_2 C_k + \Delta \kappa_k]^\top\\
    \frac{h}{2}f_k + \Delta q_k
    \end{matrix}\right).
\end{align}
\subparagraph{Construction of the equivalent direct approach.}
\rodrigo{The} costate linearisation \eqref{def:costate_linearisation} \rodrigo{of \eqref{RK_SODE_CD_control_Lagrangian_generalised_1}} is given by
\begin{equation}
    \newL_{d}^{\mathcal{E},\psi,\star}(y_k,y_{k+1}, \{U_k^i\}_{i=1}^s)=\psi h \sum_{i=1}^s b_i C_k^i + \kappa_{k+1}^\top \dot{q}_{k+1} - \kappa_{k}^\top \dot{q}_{k}.
    \label{eq:RK_CD_Lagrangian_linearisation}
\end{equation}
\begin{theorem}
    \label{thm:RK_CD_Lag_reconstructible}
    The discrete CD control Lagrangian \eqref{RK_SODE_CD_control_Lagrangian_generalised_1} is reconstructible.
\end{theorem}
\begin{proof}
    Let us focus on the term $\kappa_{k+1}^{\top} \dot{q}_{k+1} - \kappa_{k}^{\top} \dot{q}_{k}$ in \eqref{eq:RK_CD_Lagrangian_linearisation}. Substituting into it the expressions for \michael{$\kappa_{k+1}$} and $\dot{q}_{k+1} = p_{\kappa,k+1}$ from \eqref{RK_SODE_CD_control_Lagrangian_generalised} we obtain
    \begin{align*}
        &\left( \kappa_k + h \sum_{i = 1}^s b_i V_{\kappa,k}^i \right)^{\top} \left( p_{\kappa,k} + h \sum_{j = 1}^{s} b_j V_{p_{\kappa},k}^j \right) - \kappa_k^{\top} p_{\kappa,k} \\
        &=
        \left( \kappa_k + h \sum_{i = 1}^s b_i V_{\kappa,k}^i \right)^{\top} \left( \dot{q}_{k} + h \sum_{j = 1}^{s} b_j f(Q_k^j, V_{q,k}^j,U_{k}^j) \right) - \kappa_k^{\top} \dot{q}_{k}\\
        &= h \sum_{j = 1}^{s} b_j \kappa_k^{\top} f(Q_k^j, V_{q,k}^j,U_{k}^j) + h \sum_{i = 1}^s b_i (V_{\kappa,k}^i)^{\top} \dot{q}_k + h^2 \sum_{i = 1}^s \sum_{j = 1}^{s} b_i b_j (V_{\kappa,k}^i)^{\top} f(Q_k^j, V_{q,k}^j,U_{k}^j)
    \end{align*}
    Further, performing the substitutions $\kappa_k = \text{K}_k^j - h \sum_{i = 1}^s a_{j i}^{(2)} V_{\kappa,k}^i$ and $\dot{q}_{k} = V_{q,k}^i - h \sum_{j = 1}^s \tilde{a}_{i j}^{(2)} f(Q_k^j,V_{q,k}^j,U_{k}^j)$,
    we get\rodrigo{, after some manipulations,} that
    \begin{align*}
        h \sum_{i = 1}^{s} b_i \left[  (\text{K}_k^i)^{\top} f(Q_k^i, V_{q,k}^i,U_{k}^i) + (V_{\kappa,k}^i)^{\top} V_{q,k}^i\right] + h^2 \sum_{i = 1}^s \sum_{j = 1}^{s} \left( b_i b_j - b_j a_{j i}^{(2)} - b_i \tilde{a}_{i j}^{(2)}\right) (V_{\kappa,k}^i)^{\top} f(Q_k^j, V_{q,k}^j,U_{k}^j)
    \end{align*}
    but the quadratic term in $h$ vanishes due to the relations satisfied by the coefficients $a_{ij}^{(2)}$ and $\tilde{a}_{ij}^{(2)}$. Plugging the remaining terms back into \eqref{eq:RK_CD_Lagrangian_linearisation} we recuperate \eqref{RK_SODE_CD_control_Lagrangian_generalised_1} which is what we set to prove.
\end{proof}
\rodrigo{In the case of t}he midpoint 
\rodrigo{rule we have that} $\newL_{d,k}^{\mathcal{E},\psi,\star} = h \psi C_k + \kappa_{k+1}^{\michael{\top}} [\Delta q_k + h f_k/2] + \kappa_k^\top [-\Delta q_k + h f_k /2]$
\rodrigo{and we can check for} 
reconstructibility \rodrigo{by mere inspection}.

Following Corollary \ref{cor:direct_construction_SODE}, the equivalent standard direct approach \sigch{for the RK family} \rodrigo{takes the form} 
\begin{subequations}
\label{direct_RK_example}
    \begin{align}
     J_\text{dir}^{\newL^\mathcal{E}}[x_d, \{U_d^i\}_{i=1}^s] &= K (q_N, \dot{q}_N) + h\sum_{k=0}^{N-1}   b_i C(Q_k^i,V_{q,k}^i,U_k^i)
    \end{align}\\[-1.1cm]
    \begin{align*}
    \text{subject to}&\quad \phi(q_0, v_0) = 0\\
    &\quad q_{k+1} = q_k + h \sum_{i=1}^s b_i V_{q,k}^i&& \dot{q}_{k+1} = \dot{q}_k +h \sum_{i=1}^s b_i f_k^i \\
    &\quad  Q_k^i = q_k + h \sum_{j=1}^s a_{ij}^{(1)} V_{q,k}^j && V_{q,k}^i= \dot{q}_k + h \sum_{j=1}^s \tilde{a}_{ij}^{(2)} f_k^j.
    \end{align*}
    \label{RK_constructed_typical_form_direct_approach}%
\end{subequations}
 When restricted to  $\tilde{a}_{ij}^{(2)} = a_{ij}^{(1)}$, this general family of RK direct approaches reproduces the 
 family of RK direct approaches \eqref{RK_example_direct}, of the schemes given in \cite{hager00}, when applying the general CMP, Theorem \ref{thm:CMP_definition_SODE}.
 \michaelz{\sigch{For explicitly computing the CMP}, consider the augmented objective
 \begin{align*}
    {\tilde{J}_\text{dir}^{{\newL^{\mathcal{E}}}} } &= K +\nu \phi +\sum_{k=0}^{N-1}\left[h\sum_{i=1}^s b_i C_k^i + \rodrigo{\lambda_{q,k+1}^{\top}} 
    \left(q_{k+1}-q_k - h \sum_{i=1}^s b_i V_{q,k}^i\right) + \rodrigo{\lambda_{v,k+1}^{\top}} 
    \left(v_{k+1}-v_k - h \sum_{i=1}^s b f_k^i \right) \right.\\
    &+ \left.\sum_{i=1}^s \rodrigo{(\text{M}_{q,k}^{i})^{\top}}
    \left(Q_k^i - q_k - h \sum_{j=1}^s a_{ij}^{(1)} V_{q,k}^j \right) + \sum_{i=1}^s \rodrigo{(\text{M}_{v,k}^{i})^{\top}}
    \left( V_{q,k}^i- v_k - h \sum_{j=1}^s \tilde{a}_{ij}^{(2)} f_k^j\right)  \right]\\
    &= K + \nu \phi+ \sum_{k=0}^{N-1}  \rodrigo{\tilde{C}_{d,k}^{\mathcal{L}^\mathcal{E}}},
\end{align*}}%
\rodrigo{Each $\tilde{C}_{d,k}^{\mathcal{L}^\mathcal{E}}$ can be thought of as a generating function of the first kind for $x_k = (q_k,v_k)$ and $x_{k+1} = (q_{k+1},v_{k+1})$, leading to}
\michaelz{the following CMP
\begin{align*}
        &\quad \lambda_{q,k} = - \rodrigo{\partial_{q_k}} 
        \tilde{C}_{d,k}^{\mathcal{L}^\mathcal{E}}= \rodrigo{\lambda_{q,k+1}} 
        + \sum_{i=1}^s \rodrigo{\text{M}_{q,k}^{i}} 
        && \lambda_{q,k+1} =  \rodrigo{\partial_{q_{k+1}}} 
        \tilde{C}_{d,k}^{\mathcal{L}^\mathcal{E}} 
        \\
        &\quad \lambda_{v,k} = - \rodrigo{\partial_{v_k}} 
        \tilde{C}_{d,k}^{\mathcal{L}^\mathcal{E}} = \rodrigo{\lambda_{v,k+1}} 
        + \sum_{i=1}^s \rodrigo{\text{M}_{v,k}^{i}} 
        && \lambda_{v,k+1} =  \rodrigo{\partial_{v_{k+1}}} 
        \tilde{C}_{d,k}^{\mathcal{L}^\mathcal{E}}.
\end{align*}
Utilising this CMP, one finds that $\delta \tilde{J}_\text{dir}^{\newL^\mathcal{E}}=0$ indeed yields the same necessary optimality conditions as obtained from the discrete CD control Lagrangian \sigch{\eqref{RK_SODE_CD_control_Lagrangian_generalised_1}}.
}

In the case of the midpoint rule, using the augmented objective
$$\tilde{J}_{\text{dir},k}^{\newL^{\mathcal{E}}} = h C_k + \rodrigo{\rho_k^{\top}} (v_k + h f_k/2 - \Delta q_k)+\rodrigo{\tau_k^{\top}} (v_{k+1} - h f_k/2 - \Delta q_k),$$
the CMP takes the form
\begin{subequations}
\begin{align}
    \lambda_{v,k} &= - \rodrigo{\rho_k},\quad \lambda_{v,k+1} = \tau_k\label{eq:CMP_SODE_example}\\
    \lambda_{q,k}^{\top} &= - h \left(\frac{1}{2}D_1 C_k- \frac{1}{h}D_2 C_k\right)- \rodrigo{\rho_k^{\top}} \left[\frac{h}{4}D_1 f_k - \frac{1}{2} D_2 f_k + \frac{1}{h}\right] - \rodrigo{\tau_k^{\top}} \left[-\frac{h}{4}D_1 f_k + \frac{1}{2} D_2 f_k  + \frac{1}{h}\right]\\
    \lambda_{q,k+1}^{\top} &=  h \left(\frac{1}{2}D_1 C_k+ \frac{1}{h}D_2 C_k\right)+ \rodrigo{\rho_k^{\top}} \left[\frac{h}{4}D_1 f_k + \frac{1}{2} D_2 f_k - \frac{1}{h}\right] + \rodrigo{\tau_k^{\top}} \left[-\frac{h}{4}D_1 f_k - \frac{1}{2} D_2 f_k  - \frac{1}{h}\right].
\end{align}
\label{midpoint_CMP_ex}%
\end{subequations}
\sigch{This midpoint rule CMP may 
be compared to the one 
\rodrigo{found in Hager's example for a generic ODE towards} 
the end of Section \ref{sec:num_paradigms}. Whenever said ODE is a 
SODE \rodrigo{with $x = (q,v)$, its corresponding} 
CMP \rodrigo{reduces to $\mu_{k+1} = (\mu_{q,k+1},\mu_{v,k+1}) = (\lambda_{q,k+1},\lambda_{v,k+1})$,} 
while Eqs.~\eqref{midpoint_CMP_ex} yield a more complex relation\rodrigo{, particularly} for 
the $\lambda_{q}$ costate. 
This 
 highlights once more that the CMP depends on the precise \rodrigo{form} 
 of the 
 discretised state equation and may differ even if two \rodrigo{different equations whose solutions coincide, thus describing} the same state dynamics\rodrigo{, are considered}.}
 \subparagraph{Construction of the equivalent indirect approach.}
\rodrigo{Since the discrete stationarity conditions reduce to stage evaluations of the continuous one, the optimal control parameters correspond to $U_k^i = \hat{u}(Y_k^i, V_{y,k}^i)$. Thus,} \michael{the 
\rodrigo{discrete CD} control Lagrangian \eqref{RK_SODE_CD_control_Lagrangian_generalised_1} \rodrigo{has an} 
equivalent discrete CI control Lagrangian 
implicitly defined by the system \eqref{RK_SODE_CD_control_Lagrangian_start} \rodrigo{under the previous substitution of control parameters and} 
takes the form
\begin{equation}
    \newL_d(y_k,y_{k+1}) =  h \sum_{i=1}^s b_i \newL^{\mathcal{E}}(Y_k^i, V_{y,k}^i,\hat{u}(Y_k^i, V_{y,k}^i)) \label{eq:RK_SODE_CI_control_Lag}
\end{equation}}%
\rodrigo{which reduces to} 
$\newL_{d,k}= h \newL ^\mathcal{E}(\overline y_k, \Delta y_k, \hat u(\overline{y}_k, \Delta y_k))$ for the midpoint rule.
Following Proposition \ref{equiv_indirect_CI_control_L_proposition}, one can 
construct the equivalent indirect approach for these CD control Lagrangians.
Explicitly, by virtue of $\newL_{d,k}$ being a generating function, one obtains for the numerical solution of the OCP $p_{y,k}^{\top}\equiv- D_1 \newL_{d,k}$, $p_{y,k+1}^{\top}\equiv D_2 \newL_{d,k}$ 
and $p_{y,k}=(-\lambda_{q,k}, v_k)$, defining the nodal velocity and costate equations of the indirect approach. 
These nodal velocity and costate equations can be reformulated into the standard symplectic RK scheme for the state-adjoint flow \rodrigo{as} 
the following necessary optimality conditions, with $k=0,\dots N-1,$ \sigch{and $X_{k}^{\lambda_v,i}= X(Q_k^i, V_K^i, \hat{u}(Q_k^i, \Lambda_{v,k}^i, V_{q,k}^i,\Lambda_{q,k}^i)), X=f,C,$}
\begin{subequations}
\label{indirect_RK_example}
    \begin{alignat}{3}
        \text{state}&\quad &q_{k+1} &= q_{k} + h \sum_{i=1}^s b_i V_{q,k}^i, \quad  v_{{k}+1} = v_{k} + h\sum_{i=1}^s b_i f_{k}^{\lambda_v,i}, \nonumber\\
         && Q_{k}^i &= q_{k} + h  \sum_{j=1}^s a_{ij}^{(1)} V_{k}^j,
        \quad\;\, V_{k}^i = v_{k} + h\sum_{j=1}^s \tilde{a}_{ij}^{(2)} f_{k}^{\lambda_v,j},& i=1,\dots,s \label{state_RK_SODE}\\
          \text{adjoint}&& \lambda_{q,k+1}^\top &= \lambda_{q,k}^\top +h \sum_{i=1}^s b_i [D_1 C_k^{\lambda_v,i}- \Lambda_{v,k}^{i,\top} D_1 f_k^{\lambda_v,i}],\nonumber\\
          && \lambda_{v,k+1}^\top &= \lambda_{v,k}^\top + h\sum_{i=1}^s b_i [D_2 C_k^{\lambda_v,i}- \Lambda_{v,k}^{i,\top} D_2 f_k^{\lambda_v,i}-\Lambda_{q,k}^{i,\top}],\nonumber\\
        &&\Lambda_{q,k}^{i,\top}&=\lambda_{q,k}^\top + h\sum_{j=1}^s \tilde{a}_{ij}^{(1)}[D_1 C_k^{\lambda_v,j} - \Lambda_{v,k}^{j,\top} D_1 f_k^{\lambda_v,j}], & i=1,\dots,s,\nonumber\\
        && \Lambda_{v,k}^{i,\top} &=\lambda_{v,k}^\top + h\sum_{j=1}^s {a}_{ij}^{(2)}[D_2 C_k^{\lambda_v,j} - \Lambda_{v,k}^{j,\top} D_2 f_k^{\lambda_v,j}-\Lambda_{q,k}^{j,\top}],& i=1,\dots,s \label{costate_RK_SODE}\\
        \text{transversality}&&\lambda_{q,N}^\top &= -D_1 K(q_N,v_N),\quad \lambda_{v,N}^\top = -D_2 K(q_N,v_N),\quad \phi(q_0,v_0)=0
    \end{alignat}
    \label{indirect_RK_example_SODE}
\end{subequations}
 using the definitions $\Lambda_{q,k}^i:=-P_{q,k}^i,\Lambda_{v,k}^i:=\mathrm{K}_k^i $. 
 The midpoint rule's indirect approach takes the form
 \begin{alignat*}{4}
     \text{state}&\quad & \Delta q_k &= \overline{v}_k, &\Delta v_k &= h f_k^{\lambda_v},&& k=0,\dots,N-1\\
     \text{adjoint}&& \Delta \lambda_{q,k}^\top &= D_1 C_k^{\lambda_v}- \overline{\lambda}_{v,k}^\top D_1 f_k^{\lambda_v},\quad&\Delta \lambda_{v,k}^\top &=  D_2 C_k^{\lambda_v} - \overline{\lambda}_{v,k}^\top D_2 f_k^{\lambda_v} - \overline{\lambda}_{q,k}^\top, &\quad& k=0,\dots,N-1\\
     \text{transversality}&& \lambda_{q,N}^\top &= -D_1 K(q_N,v_N), &\lambda_{v,N}^\top &= -D_2 K(q_N,v_N).
 \end{alignat*}

\rodrigo{According to} 
Theorem \ref{equivalence_direct_indirect_theorem}, these 
direct and indirect approaches \sigch{Eqs.\ \eqref{direct_RK_example}, \eqref{indirect_RK_example}} for the family of RK \rodrigo{methods} 
constitute a subset of equivalent direct / indirect approaches.
\subparagraph{A non-reconstructible example}
\michael{\rodrigo{In general, c}onsistent approximations of the exact discrete CD control Lagrangian \rodrigo{need not be} 
reconstructible. For example, a modified midpoint discrete control Lagranigan of the form $\newL_{d,k}^{\mathcal{E}}:= h \newL^{\mathcal{E}}(\overline{q}_k + h \kappa_k, \overline{\kappa}_k ,\Delta y_k, U_k)$ is a consistent first order approximation. Compared to the standard midpoint discretisation, e.g.~the state-adjoint \sigch{equations} take the form 
\begin{subequations}
 \begin{align}
     \text{state}\quad & \Delta q_k = \overline{v}_{k}- h^2 \overline{\lambda}_{v,k}^\top D_1 \tilde{f}_k,\quad \Delta v_k = \tilde{f}_k + h^2 \overline{\lambda}_{v,k}^\top D_1 \tilde{f}_k
     \\
     \text{adjoint}\quad & \Delta \lambda_{q,k}^\top = D_1 \tilde{C}_k-  \overline{\lambda}_{v,k}^\top D_1 \tilde{f}_k, \quad   \Delta \lambda_{v,k}^\top=  D_2 \tilde{C}_k - \overline{\lambda}_{v,k} D_2 \tilde{f}_k - \overline{\lambda}_{q,k},
 \end{align}
 \label{nonreconstructible_example}
 \end{subequations}
 with $\tilde{X}_k := X(\overline{q}_k+ h \lambda_{v,k},\Delta q_k, U_k), X=C,f$. These state-adjoint equations \rodrigo{do not generate} 
 a bundle morphism, since the state equations depend on the costates. \sigch{Therefore, there does not exist an equivalent standard direct approach for this numerical scheme derived from the non-reconstructible discrete CD control Lagrangian.}
\rodrigo{Note that} computing its costate linearisation yields the same \rodrigo{method} as derived from the standard midpoint rule. 
}

\subsection{Example for the FCEL OCPs}
\michael{Employing the} $s$-stage \rodrigo{RK} 
family \michael{for the FCEL formulation} with $Z=(Q,\Xi)$, \rodrigo{we can define the discrete CD control Lagrangian} 
\begin{subequations}
    \begin{align}
         \newL_{L,d}^\mathcal{E,\psi}(z_k,z_{k+1},\{U_k^i\}_{i=1}^s) &=  \michael{\ext_{\{Z_k^i\}}}h \sum_{i=1}^s b_i \newL_L^{\mathcal{E},\psi}(Z_k^i, V_{z,k}^i,U_k^i) \label{RK_FCEL_CD_control_Lagrangian_1}\\
        \text{subject to}&\quad z_{k+1} = z_k + h \sum_{i=1}^s b_i V_{z,k}^i,\label{RK_FCEL_CD_control_Lagrangian_2}\\
        &\quad Q_k^i= q_k + h\sum_{j=1}^s a_{ij}^{(1)}V_{q,k}^j,\\
        &\quad \Xi_k^i= \xi_k + h\sum_{j=1}^s a_{ij}^{(2)} V_{\kappa,k}^j,
        \label{RK_FCEL_CD_control_Lagrangian_end}%
    \end{align}
    \label{RK_FCEL_CD_control_Lagrangian}
\end{subequations}
\sigch{where performing the extremisation w.r.t.\ $Z_k^i$ leads} to the set of equations 
\begin{subequations}
    \begin{alignat}{2}
        z_{k+1} &= z_k + h \sum_{i=1}^s b_i V_{z,k}^i, &\qquad \pi_{z,k+1} &=\pi_{z,k} + h \sum_{i=1}^s b_i V_{\pi_z,k}^i,\label{RK_FCEL_CD_control_Lagrangian_generalised_2}\\
        Q_k^i &= q_k + h\sum_{j=1}^s a_{ij}^{(1)}V_{q,k}^j,  &\qquad \Pi_{q,k}^i &=\pi_{q,k} + h \sum_{j=1}^s \tilde{a}_{ij}^{(1)} V_{\pi_q,k}^j,\\
        \Xi_k^i &= \xi_k + h\sum_{j=1}^s a_{ij}^{(2)} V_{\kappa,k}^j,  &\qquad \Pi_{\xi,k}^i &=\pi_{\xi,k} + h \sum_{j=1}^s \tilde{a}_{ij}^{(2)} V_{\pi_\xi,k}^j,\\
        (\Pi_{z,k}^{i})^{\top} &= D_2 \newL_L^{\mathcal{E},\psi}(Z_k^i, V_{z,k}^i,U_k^i),  &\qquad (V_{\pi_z,k}^{i})^{\top} &= D_1 \newL_L^{\mathcal{E},\psi}(Z_k^i, V_{z,k}^i,U_k^i) .\label{RK_FCEL_CD_control_Lagrangian_generalised_end}
    \end{alignat}
    \label{RK_FCEL_CD_control_Lagrangian_generalised}%
\end{subequations}
\rodrigo{Notice in particular that since $\partial_{v_{\xi}} \newL_{L}^{\mathcal{E},\psi} = D_2 L$ and $\partial_{\xi} \newL_{L}^{\mathcal{E},\psi} = D_1 L + f_L$, the discretisation of the state dynamics that we retrieve is
\begin{subequations}
\begin{align}
    q_{k+1} &= q_k + h \sum_{j = 1}^s b_{j} V_{q,k}^j,\\
    Q_k^i &= q_k + h \sum_{j = 1}^s a_{i j}^{(1)} V_{q,k}^j,\\
    D_2 L(q_{k+1},v_{k+1}) &= D_2 L(q_{k},v_{k}) + h \sum_{j = 1}^s b_{j} [ D_1 L(Q_k^j,V_{q,k}^j) + f_L(Q_k^j,V_{q,k}^j, U_k^j)],\\
    D_2 L(Q_k^i,V_{q,k}^i) &= D_2 L(q_{k},v_{k}) + h \sum_{j = 1}^s \tilde{a}_{i j}^{(2)} [ D_1 L(Q_k^j,V_{q,k}^j) + f_L(Q_k^j,V_{q,k}^j, U_k^j)].
\end{align}
\label{eq:RK_CD_Lag_state_dyn_Lag}%
\end{subequations}
If $a_{i j}^{(2)} = a_{i j}^{(1)}$, \sigch{in which case} $\tilde{a}_{i j}^{(2)} = \tilde{a}_{i j}^{(1)}$, \sigch{then we obtain} a standard variationally partitioned RK method for the underlying forced Lagrangian state dynamics, thus achieving double symplecticity (see Definition \ref{def:double_symplecticity}). 
Assuming $L$ is hyperregular, we can use the corresponding Hamiltonian to rewrite the previous state equations as
\begin{subequations}
\begin{alignat}{2}
    q_{k+1} &= q_k + h \sum_{j = 1}^s b_{j} D_2 H(Q_{k}^j,P_{k}^j), &\quad
    p_{k+1} &= p_{k} + h \sum_{j = 1}^s b_{j} [ - D_1 H(Q_k^j,P_{k}^j) + f_H(Q_k^j,P_{k}^j, U_k^j)],\\
    Q_k^i &= q_k + h \sum_{j = 1}^s a_{i j}^{(1)} D_2 H(Q_{k}^j,P_{k}^j),&\quad
    P_k^i &= p_k + h \sum_{j = 1}^s \tilde{a}_{i j}^{(2)} [ - D_1 H(Q_k^j,P_{k}^j) + f_H(Q_k^j,P_{k}^j, U_k^j)].
\end{alignat}
\label{eq:RK_CD_Lag_state_dyn_Ham}%
\end{subequations}
}
\rodrigo{It is rather trivial to adapt the proof of Theorem \ref{thm:RK_CD_Lag_reconstructible} to the FCEL case, with $\xi$ and $\pi_{\xi} = D_2 L$ in place of $\kappa$ and $p_{\kappa} = v_q$, which provides the following
\begin{corollary}
    The discrete FCEL CD control Lagrangian \eqref{RK_FCEL_CD_control_Lagrangian_1} is reconstructible.
\end{corollary}
}
\rodrigo{Thus, t}he standard direct approach may then be \rodrigo{formulated either as
\begin{equation}
    \min \,{J_\text{dir}^{\newL^\mathcal{E}_L}}[q_d,\rodrigo{v_d}, \{U_d^i\}_{i=1}^s] = K (q_N, \rodrigo{v_N}) + h\sum_{k=0}^{N-1}\sum_{i=1}^s   b_i C(Q_k^i, V_{q,k}^i,U_k^i)\label{RK_constructed_form_direct_approach_FCEL}
\end{equation}
subject to \eqref{eq:RK_CD_Lag_state_dyn_Lag} and $\phi(q_0,v_0) = 0$ or
\begin{equation}
    \min \,{J_\text{dir}^{\newL^\mathcal{E}_L}}[q_d,p_d, \{U_d^i\}_{i=1}^s] = K_H (q_N, p_N) + h\sum_{k=0}^{N-1} \sum_{i=1}^s   b_i C_H(Q_k^i, \rodrigo{P_{k}^i},U_k^i)\label{RK_constructed_form_more_typical_direct_approach_FCEL}
\end{equation}
subject to \eqref{eq:RK_CD_Lag_state_dyn_Ham} and $\phi_H(q_0,p_0) = 0$.
} 
\rodrigo{T}he corresponding equivalent discrete CI control Lagrangian is given by 
\begin{equation}
    \newL_{L,d,k}(z_k,z_{k+1}) = \ext_{\{Q_k^i\},\{\Xi_k^i\}}h \sum_{i=1}^s b_i \newL_L(Z_k^i,V_{z,k}^i) =  \ext_{\{Q_k^i\},\{\Xi_k^i\}} h \sum_{i=1}^s b_i \newL_L^\mathcal{E}(Z_k^i, V_{z,k}^i,\hat{u}(Z_k^i,V_{q,k}^i))
    \label{RK_FCEL_CI_control_Lagrangian}
\end{equation}
\michael{subject to \eqref{RK_FCEL_CD_control_Lagrangian_2}-\eqref{RK_FCEL_CD_control_Lagrangian_end}}
\michael{T}he standard indirect approach can be computed and reformulated to take the form,
with $k=0,\dots, N-1,$
\begin{subequations}
    \begin{align}
        \text{state}\quad &q_{k+1} = q_{k} + h \sum_{i=1}^s b_i D_2 H(Q_k^i, P_k^i),\\
        &p_{{k}+1} = p_{k} + h\sum_{i=1}^s b_i [-D_1 H(Q_k^i, P_k^i) + f_H(Q_k^i, P_k^i,\hat u_H(Z_k^i, P_k^i))] \nonumber\\
         \quad & Q_{k}^i = q_{k} + h  \sum_{j=1}^s a_{ij}^{(1)} D_2 H(Q_k^j, P_k^j),&i=1,\dots,s,\nonumber\\
        & P_{k}^i = p_{k} + h\sum_{j=1}^s \tilde{a}_{ij}^{(2)} [-D_1 H(Q_k^j, P_k^j) + f_H(Q_k^j, P_k^j,\hat u_H(Z_k^j, P_k^j))]& i=1,\dots,s \nonumber\\
          \text{adjoint}\quad & \sigma_{q,k+1} = \sigma_{q,k} +h \sum_{i=1}^s b_i \{ D_1 C_{H,k}^i - D_{21} H_k^i \Sigma_{q,k}^{i}  +  [D_{11} H_k^i - D_1 f_{H,k}^{i,\top} ] \Sigma_{p,k}^i\}\\
          &\sigma_{p,k+1} = \sigma_{p,k} +h \sum_{i=1}^s b_i \{ D_2 C_{H,k}^i - D_{22} H_k^i \Sigma_{q,k}^{i}  +  [D_{21} H_k^i - D_2 f_{H,k}^{i,\top} ] \Sigma_{p,k}^i\}\nonumber\\
        &\Sigma_{q,k}^{i}=\sigma_{q,k} + h\sum_{j=1}^s \tilde{a}_{ij}^{(1)}  \{D_1 C_{H,k}^j - D_{21} H_k^j \Sigma_{q,k}^{j}  +  [D_{11} H_k^j - D_1 f_{H,k}^{j,\top} ] \Sigma_{p,k}^j\}& i=1,\dots,s,\nonumber\\
        &\Sigma_{p,k}^{i}=\sigma_{p,k} + h\sum_{j=1}^s {a}_{ij}^{(2)}\{D_2 C_{H,k}^j - D_{22} H_k^j \Sigma_{q,k}^{j}  +  [D_{21} H_k^j - D_2 f_{H,k}^{j,\top} ] \Sigma_{p,k}^j\} & i=1,\dots,s,\nonumber\\
        \text{transversality}\quad&\sigma_{q,N}^\top = -D_1 K_H(q_N,p_N),\quad \sigma_{p,N}^\top = -D_2 K_H(q_N,p_N),\quad \phi_H(q_0,p_0)=0.
    \end{align}
    \label{indirect_RK_example_FCEL}
\end{subequations}
\begin{remark}\label{evaluationproblems_remark_example_section}
    Note that the approximations obtained \sigch{for} the FCEL's PMP equations \eqref{PMP_forced_H_necc_opt} via the discrete control Lagrangian \sigch{$\newL_L$} consist of explicit evaluations of \sigch{the FCEL functions} $f_L,L,C$, not \sigch{of the FCHE ones} $H,f_H,C_H$. In theory, there always exists, due to regularity of the mechanical Lagrangian/Hamiltonian, a corresponding strongly equivalent FCHE version of the OCP approximation formulated by any FCEL discrete Lagrangian. However, whether one is able to \rodrigo{easily} 
    rewrite the 
    direct and indirect approaches \rodrigo{so obtained} into this fully Hamiltonian formulation depends on the chosen discretisation. The RK example can be rewritten to solely use the Hamiltonian expressions, \sigch{as shown for the indirect approach \eqref{indirect_RK_example_FCEL} derived from the CI control Lagrangian \eqref{RK_FCEL_CI_control_Lagrangian}.} 
    However, this needs 
    a proper reinterpretation of the equations involved and such a rewriting does not follow trivially. For general discretisations such a reinterpretation may become rather involved. Only if the \rodrigo{fibre derivative} 
    $p^\top = D_2 L(q,v)$ can be explicitly inverted, \sigch{does it} always \sigch{become} possible to easily transform the equations. \rodrigo{The same is true} 
    for standard mechanical Lagrangians and Hamiltonians.
    \end{remark}

\section{Conclusion}
In this work, we \michael{\sigch{prove} the 
relation between standard direct and indirect approaches for unconstrained OCPs\rodrigo{. We do so}, by constructing the class of pairs of equivalent standard approaches}
using a control Lagrangian framework developed in \cite{leyendecker2024new,sato2025} for OCPs described via either SODE or FCEL equations as dynamical constraints. These constructions \rodrigo{allow us to use tools of} 
discrete mechanics \cite{marsden2001discrete} in the OCP context.
We have proven that the 
classes 
constructed are given for both types of OCPs by a subset of the class of symplectic integrators for the state-adjoint flow. 

Symplecticity is 
guaranteed by the \rodrigo{fact that our} discrete control Lagrangians \rodrigo{constitute} 
mixed generating functions of the first and fourth kind for the state-adjoint flow \rodrigo{at stationary points}.
This construction enables us to define a general CMP for the full class of standard direct approaches, by identifying \rodrigo{corresponding} 
generating functions. 
 Therefore, the so constructed direct approaches 
 yield complete methods \rodrigo{in the sense of} \cite{ross2002perspective}.

\michael{
\rodrigo{We introduce several definitions such as} equivalence in the OCP context, \michaelz{\rodrigo{the class of} standard direct and indirect approaches etc.}\ and \rodrigo{concepts} 
like \rodrigo{algebraic regularity,} costate linearisations, reconstructibility \rodrigo{of discrete control Lagrangians, as well as double symplecticity}}. 
 

\rodrigo{A variety of examples is provided to illustrate the theory that we have developed.}
\michael{
For 
equivalent pairs of standard approaches, we provide a general family of $s$-stage RK schemes \rodrigo{with the} 
implicit midpoint method \rodrigo{as particular worked example,} 
where the introduced concepts, \rodrigo{such as} 
costate-linearisation and reconstructibility are explicitly shown alongside the construction of 
standard approaches. While the SODE version of this RK family can be related to the RK family derived by \cite{hager00} for a specific choice of parameters, comparison of the SODE/FCEL versions shows that the FCEL version can indeed more easily yield doubly symplectic schemes. Further, also a non-reconstructible example is given.}


In a future work, 
we intend \sofya{to apply the presented methodology based on generating functions} \sigch{to determine the general relation between direct and indirect approaches for \sigch{more general classes of} OCPs. }
\michael{Another avenue to potentially explore is} \sofya{the solvability of the necessary optimality conditions derived for one of the numerical approaches \sigch{in dependence } 
on the used discretisation. In particular, discretisation may destroy the controllability properties of the continuous problem, which would be especially problematic for OCPs with fixed initial and terminal conditions. }


\section*{Acknowledgements}

The authors acknowledge the support of Deutsche Forschungsgemeinschaft (DFG) with the projects: LE 1841/12-1, AOBJ: 692092 and OB 368/5-1, AOBJ: 692093.

\section*{Declarations}
The authors declare no conflict of  interest.

\printbibliography

\end{document}